\documentclass[12pt,letterpaper]{amsart}
\usepackage[T1]{fontenc}
\usepackage[letterpaper,margin=1in]{geometry}
\usepackage{lmodern,amsmath,amssymb,amsthm,mathtools,mathrsfs,microtype}
\usepackage{bm}
\usepackage{tikz}
\usepackage[hidelinks,bookmarksnumbered,bookmarksdepth=3]{hyperref}
\hypersetup{pdftitle={The Favard Length of the Four-Corner Cantor Set},
  pdfauthor={Caleb Marshall and Ignacio Uriarte-Tuero},
  pdfsubject={Stopping times, Riesz products and orthogonal projections}}
\newtheorem{theorem}{Theorem}[section]
\newtheorem{lemma}[theorem]{Lemma}
\newtheorem{proposition}[theorem]{Proposition}

\theoremstyle{definition}
\newtheorem{definition}[theorem]{Definition}
\newtheorem{example}[theorem]{Example}
\theoremstyle{remark}
\newtheorem{remark}[theorem]{Remark}
\numberwithin{equation}{section}
\allowdisplaybreaks[2]
\DeclareMathOperator{\Fav}{Fav}

\DeclareMathOperator{\sinc}{sinc}
\newcommand{\R}{\mathbb R}
\newcommand{\Z}{\mathbb Z}
\newcommand{\E}{\mathbb E}
\newcommand{\ind}{\mathbf 1}

\title[The Favard Length of the Four-Corner Cantor Set]{The Favard Length of the Four-Corner Cantor Set}
\author[C.~Marshall]{Caleb Marshall}
\address[C.~Marshall]{Department of Mathematics \\ The University of Toronto, St. George Campus, Toronto, ON, Canada}
\email{caleb.marshall@utoronto.ca}
\author[I.~Uriarte-Tuero]{Ignacio Uriarte-Tuero}
\address[I.~Uriarte-Tuero]{Department of Mathematics \\ The University of Toronto, St. George Campus, Toronto, ON, Canada}
\email{ignacio.uriartetuero@utoronto.ca}
\date{January 3, 2027}

\begin{document}

\begin{abstract}
Let $\mathcal K_N\subset\mathbb R^2$ denote the $N$-th iterate in the
construction of the four-corner Cantor set. We prove that the Favard
length $\Fav(\mathcal K_N)$ of $\mathcal K_N$ (which is the average
length of its orthogonal projections onto lines) satisfies the estimate
\[
       \Fav(\mathcal K_N)\leq C\,\frac{\log(N+2)}{N},
                         \qquad N\geq 1,
\]
for some absolute constant $C>0$. In view of the lower bound of
Bateman and Volberg, this estimate is sharp, up to the value of $C$.

The combinatorial part of the proof has its genesis in the work
of Nazarov, Peres and Volberg. In computing the second moment
of the counting function we count the same pairs of squares twice,
first according to the generation at which they separate and
then according to the generation at which we stop either square.
Much of the Fourier
analytic part of the proof is devoted to comparing the integrals
of certain Riesz products over two annuli, one of which is an
arbitrarily large dilate of the other. Here it is important
that we be free to choose the first annulus depending on the
direction of projection.

In an extended appendix, the \hyperref[sec:diary]{Collaboration Diary}, we trace the development
of the argument, beginning with the first author's earlier $N^{-1/5+\varepsilon}$ estimate.
We describe, idea by idea, those contributions we brought to the problem, those suggested by
\textit{\textbf{GPT-6.3 Astra}}, and those we developed together with \textit{\textbf{GPT-6.3 Astra}}.
\end{abstract}

\maketitle

\section{Introduction}\label{sec:intro}

Project a square onto a line and do the same with its four corner
squares of one fourth the side-length. The \emph{sum} of the lengths
of the four intervals is precisely the length of the original
interval. How much of this interval remains if we take the
\emph{union}? We are interested in the average, over all directions,
of the length of this union after $N$ iterations.

For $\theta\in[0,\pi)$, let $\pi_\theta\colon\R^2\to\R$ be given by
\[
             \pi_\theta(x,y):=x\cos\theta+y\sin\theta.
\]
We identify $\pi_\theta$ with orthogonal projection onto the line
through the origin making an angle of $\theta$ with the positive
$x$-axis. The \emph{Favard length} of a compact or bounded open set $A\subset\R^2$ is
the quantity
\[
       \Fav(A):=\frac1\pi\int_0^\pi\mathcal H^1(\pi_\theta(A))\,d\theta.
\]
That is, $\Fav(A)$ is the average length of the orthogonal projections of
$A$ onto lines. The terminology goes back to the work of
Favard \cite{FAVARD1932} on integral geometry. We emphasize that a
point of $\pi_\theta(A)$ is counted only once, irrespective of the
number of points of $A$ projecting onto it.

Suppose that $A$ is compact and $0<\mathcal H^1(A)<\infty$. By the
projection theorem of Besicovitch \cite{BESICOVITCH1939} and
Federer \cite{FEDERER1947}
(see also Mattila \cite{MATTILA1995}), $\Fav(A)=0$ if
and only if $A$ is purely $1$-unrectifiable. In this case, letting
$\mathcal N_\delta(A)$ denote the open $\delta$-neighbourhood of $A$,
it follows by dominated convergence that
\[
             \lim_{\delta\to0^+}\Fav(\mathcal N_\delta(A))=0.
\]
Given such a set $A$, how quickly does $\Fav(\mathcal N_\delta(A))$ tend to zero?

In this paper, we consider this question for the \emph{four-corner
Cantor set}. Let $C_0:=[0,1/3]$ and, for $N\in\mathbb N$, let
\[
 C_N:=\frac14(C_{N-1}+\{0,1\})
     =\sum_{j=1}^N4^{-j}\{0,1\}+[0,4^{-N}/3].
\]
Here and throughout, addition of sets denotes Minkowski addition. We let
\[
 \mathcal K_N:=C_N\times C_N,\qquad
 \mathcal K:=\bigcap_{N=1}^\infty\mathcal K_N .
\]
At each stage we subdivide every square into $16$ congruent squares
and keep the four corner squares. Thus, $\mathcal K_N$ consists of
$4^N$ squares of side-length $4^{-N}/3$. Our choice of $C_0$ allows
us to work with the digit set $\{0,1\}$. Dilating $\mathcal K_N$ by a
factor of three gives the usual normalization. Since the four
similarities satisfy the strong separation condition and their fixed
points are not collinear, $\mathcal K$ is purely $1$-unrectifiable and
$0<\mathcal H^1(\mathcal K)<\infty$ (see Hutchinson \cite{HUTCHINSON1981}).

Our main result is the following.

\begin{theorem}\label{th:log}
There exists an absolute constant $C>0$ such that, for every
integer $N\ge1$, we have
\begin{equation}\label{eq:mainlog}
               \Fav(\mathcal K_N)\le C\frac{\log(N+2)}{N}.
\end{equation}
\end{theorem}

Our starting point is a difficulty which arose in the proof of the
$N^{-1/5+\varepsilon}$ estimate of Marshall \cite{MARSHALL2026b}.
Fix a direction and, at each point of the line, count the squares
of a given generation whose projections contain that point.
We call such a collection of squares a \emph{stack} and the
number of squares in the collection its \emph{height}.
Suppose that very few of the squares comprising $\mathcal K_N$
have an ancestor in a stack of large height. These few squares
may still account for a large portion of the $L^2$ norm of the
counting function. How much do we lose if, the first time a
square belongs to such a stack, we simply stop subdividing it?

As we will see in Section~\ref{subsec:frozen}, the resulting counting
function satisfies the desired $L^2$ estimate in every direction.
We now have a different problem. The squares at which we stopped
have different side-lengths, and we have lost the product formula
for the Fourier transform of the counting function. On the other
hand, we know \emph{exactly} how the counting function has changed
on each branch. Inside each square at which we stop, we have
replaced the projected mass of a rescaled four-corner Cantor iterate
by the same mass distributed uniformly over the projection of the
square.

Let us use this stopping time a little differently.
Suppose we have two squares of the same generation and that we
are to compute the length of the intersection of their projections.
At which generation should we stop? There are two quite natural
generations associated to this pair. One is the last generation
at which the two squares had a common ancestor. The other is the
first generation at which we would have stopped \emph{either}
square. Counting the same pairs in these two ways, we will be
able to estimate the average number of generations for which a
square goes unmarked (see Section~\ref{subsec:applystop}).

In the course of the proof we are led to a question concerning
Riesz products which may be of independent interest. Let us give
a special case. For $m\in\mathbb N$, let

\[
       R_m(x):=\prod_{j=0}^{m-1}\big(1+\cos(2\pi 4^j x)\big).
\]
Since $R_n$ has mean one, when can we replace $R_n(Stx)$ by $1$
in an integral against $R_m(Sx)\,dx$? For $t=1$ and $m=n$ we would
be replacing the square of a Riesz product by the product itself.
On averaging over $t$, however, we obtain
\[
 \int_E\left|\int_{\R}\eta(x)R_m(Sx)\big(R_n(Stx)-1\big)\,dx\right|dt
       \lesssim_\eta \frac{\log(2+S)}{S}
\]
for every $\eta\in C_c^\infty((0,\infty))$, every measurable set
$E\subset[1/4,1]$ and every $S=4^s$, $s\in\Z_{\ge0}$.
In particular, the estimate is independent of $m$ and $n$.
This follows from Proposition~\ref{prop:mix} by inserting a smooth
cutoff in $t$ which is identically one on $[1/4,1]$.

In the proof of Theorem~\ref{th:log} we will only need to
average products of $O(s)$ factors. There is, however, a
slight complication. We wish to leave the first $i$ factors
of each product alone, omit the next $s$ and average the
remaining factors. How large can we take $i$? Expanding
$R_i(x)R_i(tx)$ in exponentials costs us a factor of $4^i$.
On the other hand, the first frequency at which we are to
average is now $4^{i+s}$. As we will see in
Section~\ref{sec:angular}, there is no restriction on $i$.

\begin{remark}\label{rem:neighbourhood}
To see how Theorem~\ref{th:log} answers the question posed above,
let $4^{-N}\le\delta<4^{-N+1}$. Every component square of $\mathcal K_N$
contains a point of $\mathcal K$ and has diameter less than $4^{-N}$.
Hence
\[
 \mathcal K_N\subset\mathcal N_\delta(\mathcal K)
              \subset\mathcal N_\delta(\mathcal K_N).
\]
On the other hand, each connected component of $\pi_\theta(\mathcal K_N)$
is an interval of length at least $4^{-N}/3$. Enlarging each such
interval by $\delta$ at either end increases its length by at most an
absolute constant factor. Consequently,
$\Fav(\mathcal N_\delta(\mathcal K))\approx\Fav(\mathcal K_N)$.
Combining Theorem~\ref{th:log} with the lower bound of Bateman and
Volberg \cite{BV2010a}, we therefore have
\[
 \Fav(\mathcal N_\delta(\mathcal K))
    \approx\frac{\log\log(1/\delta)}{\log(1/\delta)}
                        \qquad(\delta\to0^+).
\]
\end{remark}

\subsection{The Favard length problem}\label{sec:lit}

What is the probability that a long needle, dropped at random in the
vicinity of $\mathcal K_N$, meets one of its component squares? This
formulation recalls the needle problem of Buffon \cite{BUFFON1777}.
To see the connection, suppose
that a compact set $F$ is contained in the disc $B(0,R)$. Choose
$\theta\in[0,\pi)$ and $u\in[-R,R]$ independently and uniformly.
The line $\pi_\theta^{-1}(u)$ meets $F$ precisely when
$u\in\pi_\theta(F)$. Consequently,
\[
 \mathbb P\big(\pi_\theta^{-1}(u)\cap F\ne\varnothing\big)
                    =\frac{\Fav(F)}{2R}.
\]
Of course, we may replace the line by its intersection with the disc.
We refer the reader to {\L}aba \cite{LABA2015} for an account of the
Favard length problem for planar Cantor sets, and to Taylor
\cite{TAYLOR2024} and D\k{a}browski \cite{DABROWSKI2026} for surveys of
related projection problems. The reader interested primarily in the
proof of Theorem~\ref{th:log} may proceed directly to
Section~\ref{subsec:two}.

\subsubsection*{Lower bounds}
Let us first ask how small we can expect $\Fav(\mathcal K_N)$ to be.
For a Borel probability measure $\mu$ supported on a compact set
$F\subset\R^2$, the estimate of Mattila \cite{MATTILA1990} gives
\[
       \Fav(F)\gtrsim\frac{1}{I_1(\mu)},\qquad
       I_1(\mu):=\iint\frac{d\mu(x)\,d\mu(y)}{|x-y|}.
\]
Indeed, if $I_1(\mu)<\infty$, the image of $\mu$ under $\pi_\theta$
has an $L^2$ density $f_\theta$ for almost every $\theta$, and
$\int_0^\pi\|f_\theta\|_2^2\,d\theta\approx I_1(\mu)$
by Plancherel's identity in polar coordinates (see Mattila
\cite{MATTILA2004}). The estimate follows by applying the
Cauchy--Schwarz inequality to
\[
             \pi=\int_0^\pi\int_{\pi_\theta(F)}f_\theta(x)\,dx\,d\theta .
\]

Take $\mu$ to be normalized Lebesgue measure on $\mathcal K_N$.
If $x\in\mathcal K_N$, the square of generation $j$ containing $x$
has $\mu$-measure $4^{-j}$. The points $y$ which belong to this square
and lie outside the square of generation $j+1$ containing $x$ satisfy
$|x-y|\approx4^{-j}$. Thus, each of the first $N$ generations
contributes $\lesssim1$ to the potential at $x$. The contribution of
the last square is also bounded, by rescaling. This gives
\[
                       \Fav(\mathcal K_N)\gtrsim 1/N .
\]
Can we do better by choosing a different measure? Bongers
\cite{BONGERS2026} showed that $I_1(\mu)\gtrsim N$ for
\emph{every} probability measure supported on $\mathcal K_N$.
In particular, optimizing Mattila's estimate over $\mu$ gives precisely
the order $1/N$. See also Bongers \cite{BONGERS2019} for geometric lower bounds
and the observation that $N\mapsto\mathcal H^1(\pi_\theta(\mathcal K_N))$
is convex for each $\theta$.

Nevertheless, Bateman and Volberg \cite{BV2010a} proved that
\[
                \Fav(\mathcal K_N)\gtrsim\frac{\log N}{N}.
\]
Where does the additional logarithm come from? There is a direction
$\theta_0=\arctan(1/2)$ for which the projections of the $4^N$ squares
partition an interval, up to their endpoints. We will return to this
observation in Example~\ref{ex:two}. Bateman and Volberg count pairs
of squares with overlapping projections, taking into account both
their separation in the plane and the separation of their projections
in the direction $\theta_0$. In this way they obtain a contribution
$\gtrsim1/N$ to the integral defining Favard length from \emph{each}
of $\approx\log N$ disjoint intervals of directions at geometrically
decreasing distances from $\theta_0$. Their argument draws on work of
Katz \cite{KATZ1996} and Bateman and Katz \cite{BK2008} on Kakeya sets
and maximal operators associated to Cantor sets of directions.

\subsubsection*{Upper bounds for the four-corner Cantor set}
Peres, Simon and Solomyak \cite{PSS2003} gave an elementary proof
that almost every projection of $\mathcal K$ has length zero.
Peres and Solomyak \cite{PS2002} asked for the rate of decay of
$\Fav(\mathcal K_N)$ and obtained the first explicit upper bound
\[
           \Fav(\mathcal K_N)\lesssim\exp(-c\log_*N).
\]
Here $\log_*N$ denotes the least number of times one must take the
logarithm of $N$ to obtain a number at most one. Their result applies
more generally to strongly separated planar self-similar $1$-sets
generated by homotheties, even when the contraction ratios differ.

A breakthrough was made by Nazarov, Peres and Volberg
\cite{NPV2010}, who proved that, for every $\varepsilon>0$,
\[
          \Fav(\mathcal K_N)\lesssim_\varepsilon N^{-1/6+\varepsilon}.
\]
Let us recall two ingredients of their proof. For a fixed direction,
count the squares of a given generation whose projections contain
$x$. The integral of this counting function is independent of the
generation. However, its $L^2$ norm can be large on account of a very
small portion of its support. How, then, can a lower bound on the
$L^2$ norm imply an upper bound on the length of the projection?

Nazarov, Peres and Volberg consider the \emph{maximum} of the counting
functions over a range of generations. If a sufficiently large set of
points belongs to a stack of a given height at some generation, the
self-similarity of the construction allows one to propagate this
information to subsequent generations. The Fourier analytic part of
the proof bounds the measure of the directions for which this argument
fails to give a short projection. Here one uses the product structure
of the Fourier transform of the counting function, together with the
trigonometric identities available for the four-corner set.

Marshall \cite{MARSHALL2026b} obtained
\[
          \Fav(\mathcal K_N)\lesssim_\varepsilon N^{-1/5+\varepsilon}
\]
by improving the propagation argument and using the Fourier analytic
estimate of Nazarov, Peres and Volberg \cite{NPV2010}.
Let us recall where a power of $K$ is lost
in this argument. Write $m_K$ for the length of the set on which
the maximum of the counting functions is at least $K$. The estimate
for the dyadic sum $\mathcal E_2$ controlling the square of the
$L^2$ norm of this maximum takes the form
\[
              \mathcal E_2\lesssim K+K^2m_K\mathcal E_2
\]
(see Marshall \cite{MARSHALL2026b}). The hypothesis $m_K\le K^{-\rho}$,
with $\rho>2$, allows us to absorb the second term for $K$ large,
since $K^2m_K\le K^{2-\rho}$.
In the complementary case the propagation argument uses
$\approx K^{\rho-1}\log(2+K)$ blocks of generations. Thus, even
as $\rho$ tends to two, we lose a full power of $K$ in the number
of generations available for the Fourier analytic argument.
We return to this point in Section~\ref{subsec:propagation}.

Subsequently, Lin \cite{LIN2026} obtained every exponent less
than $1/4$ by estimating a joint negative moment of the low
frequency factors. Combining a transfer operator estimate with
estimates near rational slopes, Lin obtained
$\Fav(\mathcal K_N)\lesssim N^{-1/4-\eta}$ for some $\eta>0$.
We refer the reader to \cite{LIN2026} for the Lean~4 formalization
and the accompanying account of the proof.

Combining Theorem~\ref{th:log} with the lower bound of Bateman and
Volberg \cite{BV2010a} gives
\[
             \Fav(\mathcal K_N)\approx \frac{\log N}{N}
                    \qquad(N\ge2).
\]
In particular, the supremum of the $p$ for which
$\Fav(\mathcal K_N)\lesssim_p N^{-p}$ is one, and the supremum is
not attained.

\subsubsection*{Other self-similar sets}
To what extent does the argument of Nazarov, Peres and Volberg depend
on the choice of the four squares? Let $q\ge 3$, and suppose that at
each step we retain $q$ translated copies of the preceding iterate,
each scaled by $1/q$. We denote the resulting iterates by $F_N$.
Bond and Volberg \cite{BV2010b,BV2012} proved a power law for the
one-dimensional Sierpi\'nski gasket, corresponding to the choice
$q=3$ and three non-collinear translations. For more general
non-collinear disc constructions, Bond and Volberg \cite{BV2012}
proved that
\[
                   \Fav(F_N)\lesssim\exp(-c\sqrt{\log N}).
\]
Bond, {\L}aba and Volberg \cite{BLV2014} obtained power
decay for four homotheties with non-collinear centres. In particular,
the centres need not be the vertices of a square. See also the
thesis of Bond \cite{BOND2011}
for the combinatorial and Fourier analytic arguments.

Another natural generalization is to retain the product structure
while allowing the digit sets to vary. Suppose that
$D_1,D_2\subset\{0,\ldots,q-1\}$, that $\#D_1\cdot\#D_2=q$, and that
both sets have at least two elements. Consider the set
\[
 F=\left\{\sum_{j=1}^\infty q^{-j}(a_j,b_j):
                    a_j\in D_1,\ b_j\in D_2\right\}.
\]
We call $F$ a \emph{rational product Cantor set}. In this setting
even a single projection of positive length imposes arithmetic
restrictions on the digits. Kenyon \cite{KENYON1997} related the
existence of such projections for the one-dimensional Sierpi\'nski
gasket to translational tilings of the line.

For $\mathcal K$ we can see this restriction directly from the
work of Lagarias and Wang \cite{LW1996}. Writing $C=\bigcap_N C_N$
and $T_t=C+tC$, we have
\[
                  4T_t=T_t+\{0,1,t,1+t\}.
\]
If $|T_t|>0$, the four digits on the right must be distinct, since
otherwise $4|T_t|\le3|T_t|$. We have a self-similar set of positive
length in base four with four digits. Since two of the digits are
$0$ and $1$, Lagarias and Wang's result implies that the other
two are rational. In particular, $t\in\mathbb Q$.
For a study of total self-similarity and the uniqueness of codings in
projections of four-corner sets, see Kong and Sun \cite{KS2025}.

Why should the existence of a \emph{single} projection of positive
length help us prove an upper bound on the average? In the presence
of such a projection, the tiling imposes arithmetic restrictions on
the digits. {\L}aba and Zhai \cite{LZ2010} used these restrictions
to obtain $\Fav(F_N)\lesssim N^{-c}$ for rational products with a
projection of positive length. In particular, they pass from a
tiling to an identity for the polynomials associated to the digits.
We will see an instance of this
connection in Remark~\ref{rem:complement}.

Even in the absence of a tiling hypothesis we can study the zeros
of these polynomials,
\[
                       P_i(X):=\sum_{a\in D_i}X^a,\qquad i=1,2.
\]
Up to normalization, the Fourier transform associated to the first
coordinate contains the factors $P_1(e^{2\pi i q^j x})$. Suppose
that $P_1(\zeta)=0$ and $\zeta=e^{2\pi i x}$ is a root of unity of
order relatively prime to $q$. Then $\zeta^{q^h}=\zeta$ for some
$h\ge1$. At this same $x$ every factor with $j$ a multiple of $h$
vanishes. Thus the \emph{multiplicity} of a zero in the product
can grow with the number of factors.

Bond, {\L}aba and Volberg \cite{BLV2014} proved, in particular, that
\[
         \Fav(F_N)\lesssim N^{-c/\log\log N}
               \qquad\text{if }\max(\#D_1,\#D_2)\le6.
\]
If, in addition, all the zeros of $P_1$ and $P_2$ on the unit circle
are roots of unity, the upper bound improves to $N^{-c}$. Bond,
{\L}aba and Volberg construct a set $\Gamma$ on whose difference
set $\Gamma-\Gamma$ the relevant factors are bounded from below.
The advantage of a difference set is that
$\ind_\Gamma*\ind_{-\Gamma}$ is supported there and has Fourier
transform $|\widehat{\ind_\Gamma}|^2$. This leaves us free to use
Salem's positivity argument on the restricted set of frequencies.

{\L}aba and Marshall \cite{LM2022} raised the cardinality bound
from six to ten. They also obtained the same estimates under an
arithmetic hypothesis. For each $i$, take the least common multiple
of the orders relatively prime to $q$ of the roots of unity at
which $P_i$ vanishes, with the empty least common multiple taken
to be one. It suffices that each resulting integer have at most
two distinct prime divisors. For $\zeta$ a root of unity, the
relation $P_i(\zeta)=0$ gives a vanishing sum of $\#D_i$ roots
of unity. The difficulty is to bound $\#D_i$ from below using
several such relations simultaneously. See Lam and Leung
\cite{LL2000}, {\L}aba and Marshall \cite{LM2022}, and
Kiss, {\L}aba, Marshall and Somlai \cite{KLMS2026}.

Marshall \cite{MARSHALL2026b} obtained estimates
of these two types for a class of rational product Cantor $1$-sets
in $\R^d$, for every $d\ge2$. The hypotheses on the digit sets may be
chosen separately in each coordinate. In particular, the work of
Kiss, {\L}aba, Marshall and Somlai \cite{KLMS2026} provides an additional
arithmetic criterion for applying this method.
The distinction between the two rates again depends on the presence
of zeros on the unit circle which are not roots of unity. We also
refer the reader to the dissertation of Marshall \cite{MARSHALL2026a}
for background on Favard length in the self-similar setting.

\subsubsection*{Random constructions}
One way of testing the role of the alignment of the squares is to
randomize their locations. For a random analogue of the four-corner set, Peres and
Solomyak \cite{PS2002} proved that $\E\Fav(F_N)\lesssim1/N$.
The reverse inequality follows from Mattila's energy estimate.
They also asked whether $\limsup_N N\Fav(F_N)<\infty$ almost surely.
In related work, Peres and Solomyak \cite{PS2005} used a random
construction adapted to a Hausdorff
gauge to determine when positivity of the corresponding Hausdorff
measure guarantees positive length projections in almost every
direction, for regularly varying gauges. Zhang \cite{ZHANG2020} and
Vardakis and Volberg \cite{VV2024} obtained the order $1/N$ in
expectation for two models involving randomly rotated configurations
of discs. In the former, the rotation is common to a generation, and
in the latter the rotations are independent from parent to parent.

It is instructive to compare two choices of the probability distribution
in the following construction of Chang, Shmerkin and Suomala
\cite{CSS2026}. Fix $q\ge2$. Subdivide a square into a $q\times q$ grid and retain
exactly $q$ squares. Assume that each square has probability $1/q$ of
being retained. Repeat the procedure independently in every retained
square, using the same distribution. There is no requirement that the
choices within a single grid be independent.

If, with probability one, there is exactly one retained square in each
column, the projection onto the horizontal axis is an interval at
every generation. The analogous observation holds for rows. Chang,
Shmerkin and Suomala \cite{CSS2026} proved that
\[
 \E\Fav(F_N)\approx
 \begin{cases}
    (\log N)/N &\text{if either of these two conditions holds},\\
    1/N        &\text{otherwise},
 \end{cases}
 \qquad N\ge2,
\]
and that $\Fav(F_N)/\E\Fav(F_N)$ tends to one almost surely.
In the second case, $N\Fav(F_N)$ converges almost surely to a positive
finite constant, answering the question of Peres and Solomyak.
Chang, Shmerkin and Suomala \cite{CSS2026} extend the
argument of Bateman and Volberg to explain the appearance of the
logarithm in the first case.

More recently, Chang, D\k{a}browski and Del Nin \cite{CDD2026} considered
non-homogeneous random disc constructions. If the radius at generation
$j$ is $r_j$, where $r_0=1$ and $r_{j+1}\le r_j/3$, the expected
Favard length in their models is comparable to
\[
                        \left(\sum_{j=0}^N\frac1{4^j r_j}\right)^{-1}.
\]
For $r_j=4^{-j}$ this recovers the order $1/N$. The sum also makes
apparent how changing the relative sizes of the discs affects the
contribution of each scale to the energy estimate.

\subsubsection*{Quantitative versions of the Besicovitch projection theorem}
What can one say if the set has no self-similarity properties
whatsoever? One cannot hope to obtain a rate of decay from pure
unrectifiability alone. Indeed, given any positive sequence
$a_N\downarrow0$, Wilson \cite{WILSON2017} constructed a purely
$1$-unrectifiable set $F\subset\R^2$ of unit length such that
\[
                \Fav(\mathcal N_{4^{-N}}(F))\gtrsim a_N.
\]
Tao \cite{TAO2009} obtained a quantitative version of the Besicovitch
projection theorem by imposing bounds on the length of the set and
on its rectifiability constants over a sequence of separated ranges
of scales. The number of such ranges and the number of generations
in a Cantor construction play quite different roles in these estimates.

There is a converse question. Suppose we are given a lower bound
on the Favard length of a set of finite length. How much of the set
can we cover by a single Lipschitz graph? For instance, among sets of
a given length, a line segment maximizes Favard length. Chang,
D\k{a}browski, Orponen and Villa \cite{CDOV2024} proved a stability
result for this assertion. If a set in the unit ball has Favard length
sufficiently close to that of a segment of the same length, all but
$\varepsilon$ of its length can be covered by a graph with Lipschitz
constant at most $\varepsilon$, after a rotation.

To replace near maximality by a fixed positive lower bound, it is
natural to work with $1$-Ahlfors regular sets, i.e., closed sets $F$ for which
\[
 \mathcal H^1(F\cap B(x,r))\approx r
           \qquad(x\in F,\ 0<r<\operatorname{diam}F).
\]
Here the implicit constants may depend on $F$. David and Semmes
\cite{DS1993a} asked whether a uniform lower bound of the form
$\Fav(F\cap B(x,r))\gtrsim r$ implies that $F$ is uniformly
rectifiable. In the plane one may also ask whether $F$ has big
pieces of Lipschitz graphs. That is, for each
$x,r$ as above, we require a Lipschitz graph $\Gamma_{x,r}$ such that
\[
         \mathcal H^1(F\cap B(x,r)\cap\Gamma_{x,r})\gtrsim r,
\]
with a uniform bound on the Lipschitz constants.

David and Semmes \cite{DS1993b} also posed the question under
the hypothesis that, in each ball, the good directions
contain an interval of uniformly positive length. The interval
may depend on the ball. Martikainen and Orponen \cite{MO2018}
obtained a criterion in terms of the $L^2$ norms of projected
measures averaged over an interval. Orponen \cite{ORPONEN2021}
then proved that the interval hypothesis alone suffices to give
big pieces of Lipschitz graphs. See also the earlier
work of Jones, Katz and Vargas \cite{JKV1997} and David
and Semmes \cite{DS1998} for boundaries of domains.

A lower bound on the average only gives a \emph{measurable set} of good
directions. D\k{a}browski \cite{DABROWSKI2025} first treated irregular sets
of directions under a bounded density hypothesis on the projected
measures. D\k{a}browski \cite{DABROWSKI2024} answered the original
question of David and Semmes in the plane. In fact, for a bounded $1$-Ahlfors regular set
$F$, the assumption $\Fav(F)\ge\kappa\mathcal H^1(F)$ suffices to
obtain a Lipschitz graph containing a positive proportion of $F$.
Both the proportion and the bound on the Lipschitz constant depend
only on $\kappa$ and the regularity constant. We refer the reader to
D\k{a}browski \cite{DABROWSKI2026} for a detailed account of these developments.

\subsubsection*{Analytic capacity}
The four-corner Cantor set has also played an important role in the
study of removable sets for bounded analytic functions. Recall that
the analytic capacity of a compact set $F\subset\mathbb C$ is
\[
 \gamma(F):=\sup\{|f'(\infty)|: f\text{ analytic on }\mathbb C\setminus F,\
                         \|f\|_\infty\le1\},
 \qquad f'(\infty):=\lim_{z\to\infty}z(f(z)-f(\infty)).
\]
By a theorem of Ahlfors \cite{AHLFORS1947}, $F$ is removable if and only
if $\gamma(F)=0$. Vitushkin \cite{VITUSHKIN1967} conjectured that this is
equivalent to $\Fav(F)=0$. For sets of finite length, the equivalence
follows from the work of Calder\'on \cite{CALDERON1977} and David
\cite{DAVID1998}, together with the Besicovitch projection theorem.
Nazarov, Treil and Volberg \cite{NTV2014} gave another proof that a
purely unrectifiable compact set of finite length is removable.
Tolsa \cite{TOLSA2003,TOLSA2014} extended the equivalence to sets of
$\sigma$-finite length and gave a general solution of Painlev\'e's problem.

For arbitrary compact sets, Mattila \cite{MATTILA1986} disproved the
equivalence. Jones and Murai \cite{JM1988} constructed a compact set
of positive analytic capacity and zero Favard length. See also
Joyce and M\"orters \cite{JM2000} and Chang, D\k{a}browski and
Del Nin \cite{CDD2026}. In the other
direction, one can ask whether
\[
                         \Fav(F)\lesssim\gamma(F)
\]
holds for every compact $F\subset\mathbb C$. The use of projected
measures in this question is particularly relevant here. Chang and
Tolsa \cite{CT2020} proved that, for a probability measure $\mu$ on $F$
whose projections have densities $f_\theta$ as above, one has
\[
             \gamma(F)\gtrsim_J
                 \left(\int_J\|f_\theta\|_2^2\,d\theta\right)^{-1}
\]
for any interval $J$ of directions of positive length, assuming the
integral is finite. Compare this with the argument giving Mattila's
lower bound for Favard length. D\k{a}browski and Villa \cite{DV2025}
obtained a quantitative lower bound on analytic capacity for compact
sets with plenty of big projections.

What do the two quantities look like for $\mathcal K_N$? The fact that
$\gamma(\mathcal K)=0$ was proved independently by Garnett
\cite{GARNETT1970} and Ivanov \cite{IVANOV1975}. The work of Mattila
\cite{MATTILA1996}, \'Eiderman \cite{EIDERMAN1998} and Mateu, Tolsa and
Verdera \cite{MTV2003} gives $\gamma(\mathcal K_N)\approx N^{-1/2}$.
Thus the lower bound of Bateman and Volberg \cite{BV2010a} and Theorem~\ref{th:log} give
\[
       \frac{\Fav(\mathcal K_N)}{\gamma(\mathcal K_N)^2}
              \approx\log N \qquad(N\ge2).
\]
In particular, for this family one has
$\Fav(\mathcal K_N)\lesssim_p\gamma(\mathcal K_N)^p$ for every
$0<p<2$, and the estimate fails for $p=2$. For each $1<p<2$,
a similar inequality for the $\delta$-neighbourhoods of a self-similar
set depending on $p$ was obtained by Jia, Mangiapanello, Marshall
and Risner \cite{JMMR2026}.

\subsubsection*{Visibility and nonlinear projections}
One may also fix a point $a\notin\mathcal K$ and ask for the length
of the radial projection
\[
               \left\{\frac{x-a}{|x-a|}:x\in\mathcal K_N\right\}
                         \subset\mathbb S^1
\]
for $N$ sufficiently large. Simon and Solomyak \cite{SS2006} proved
that purely unrectifiable self-similar $1$-sets in the plane satisfying
the open set condition are invisible from every point. Bond,
{\L}aba and Zahl \cite[Theorem~1.3]{BLZ2016} obtained a quantitative
version in the case of homotheties with equal contraction ratios.
In our setting their estimate bounds the length of the above set by
a constant times $\Fav(\mathcal K_{\lfloor c\log N\rfloor})^{1/2}$,
with constants allowed to depend on $a$. Thus Theorem~\ref{th:log}
gives the upper bound
\[
                 C_a\left(\frac{\log\log(N+2)}{\log(N+2)}\right)^{1/2}.
\]

Returning to the needle problem, suppose we drop a curve
$\mathcal C$ in place of the needle. Since $y+\mathcal C$ meets
$F$ if and only if $y\in F-\mathcal C$, we are led to estimate the
area of $F-\mathcal C$. Bond
\cite{BOND2010} and Bond and Volberg \cite{BV2011} considered circles
whose radii depend on the generation. For a fixed piecewise $C^1$
curve of finite length with piecewise bi-Lipschitz unit tangent,
Cladek, Davey and Taylor \cite{CDT2022} obtained
\[
 \frac1N\lesssim_{\mathcal C}\mathcal L^2(\mathcal K_N-\mathcal C)
           \lesssim_{\mathcal C,\varepsilon} N^{-1/6+\varepsilon}.
\]
Davey and Taylor \cite{DT2022} proved a nonlinear analogue of Tao's
multiscale theorem. Bongers and Taylor \cite{BT2023} established lower
bounds for transversal families of nonlinear projections, including
Favard curve and surface lengths.

For a class of nonlinear projections, the comparison theorem of
{\L}aba, McDonald and Taylor \cite{LMT2026} allows us to apply our
main result directly. Let
$\Fav_\Phi(F):=\int_I\mathcal L^1(\Phi_\alpha(F))\,d\alpha$ for a
$C^2$ family of real-valued maps on a neighbourhood of the unit square,
parametrized by a bounded open interval $I$. Suppose that, uniformly
in $x$ and $\alpha$, we have
\[
 |\nabla_x\Phi_\alpha(x)|\approx1,\qquad
 \|D_x^2\Phi_\alpha(x)\|\lesssim1,\qquad
 |\det(\nabla_x\Phi_\alpha(x),\partial_\alpha\nabla_x\Phi_\alpha(x))|
 \approx1.
\]
In particular, the direction of $\nabla_x\Phi_\alpha(x)$ varies
nondegenerately with $\alpha$.
The global comparison theorem of {\L}aba, McDonald and Taylor
\cite[Theorem~2.4]{LMT2026}, applied to
the four-corner construction in the unit square, gives
\[
 \frac1N\lesssim_\Phi\Fav_\Phi(3\mathcal K_N)
       \lesssim_\Phi\Fav(3\mathcal K_{\lfloor N/2\rfloor})
       \lesssim\frac{\log(N+2)}N,\qquad N\ge2,
\]
where the last inequality follows from Theorem~\ref{th:log}. Thus
the loss of half the generations in this comparison does not affect
the power of the logarithm. For the complementary question of how
many nonlinear projections suffice to guarantee a positive length
image of a rectifiable set of positive length, see Li and Taylor
\cite{LT2026}, Bongers, Bright, Marshall and Taylor \cite{BBMT2026},
and Marshall \cite{MARSHALL2026c}.

\subsubsection*{Averages and individual directions}
Finally, can one hope to prove an estimate of the order of
\eqref{eq:mainlog} uniformly in the direction of projection?
For each $0<\alpha<1$, Jia, Mangiapanello, Marshall
and Risner \cite{JMMR2026} constructed a deterministic self-similar
planar $1$-set $F_\alpha$ for which, for all sufficiently small $\delta>0$,
\[
 \sup_\theta\mathcal H^1(\pi_\theta(\mathcal N_\delta(F_\alpha)))
              \lesssim_\alpha(\log(1/\delta))^{-\alpha}.
\]
The set depends on $\alpha$, and the construction also gives examples
for projections onto $k$-planes in $\R^d$, $1\le k<d$. For
$\mathcal K$, even convergence to zero fails in certain directions.

\subsection{Two projections of the four-corner Cantor set}\label{subsec:two}
Let us compare two projections, one of which is an interval at
every stage of the construction, whereas the length of the other
tends to zero geometrically.
For $0\le t\le1$, we let $\pi^t(x,y):=x+ty$ and write
\[
 L_N(t):=\mathcal H^1(\pi^t(\mathcal K_N))=|C_N+tC_N|.
\]
If $t=\tan\theta$, then $\pi_\theta=\cos\theta\,\pi^t$.
In comparing lengths in the following example we use $\pi^t$.

\begin{example}\label{ex:two}
Let $t=1/2$. In this case,
\[
 \{0,1\}+\tfrac12\{0,1\}=\{0,\tfrac12,1,\tfrac32\}.
\]
Thus, the four squares comprising $\mathcal K_1$ project under
$\pi^{1/2}$ onto four intervals of length $1/8$ which, up to their
endpoints, partition $[0,1/2]$. By self-similarity, the same is true
of each subsequent subdivision of these intervals. In particular,
$L_N(1/2)=1/2$ for \emph{every} $N\in\mathbb N$.

Now, let $t=1$. Notice that the digits $(0,1)$ and $(1,0)$ have the
same image under $\pi^1$. In fact, the four squares comprising
$\mathcal K_1$ project onto only three distinct intervals, each of
length $1/6$, which are pairwise disjoint. Repeating this observation
inside each of the three intervals gives
\[
                  L_N(1)=\frac23\left(\frac34\right)^N.
\]
\end{example}

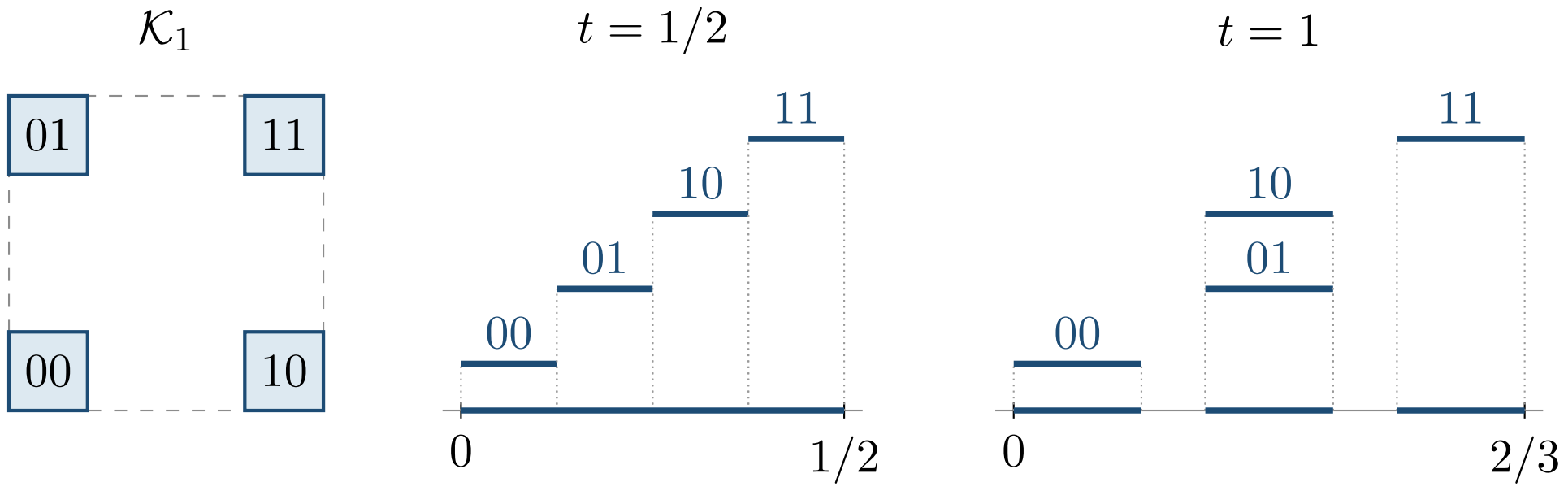
\begin{figure}[htbp]
\centering
\begin{tikzpicture}[x=1cm,y=1cm,font=\small]
 \definecolor{sqfill}{RGB}{221,233,241}
 \definecolor{seg}{RGB}{29,76,117}
 \draw[dashed,black!45] (0,0) rectangle (2.56,2.56);
 \foreach \i/\j/\lab in {0/0/00,0/1/01,1/0/10,1/1/11}{
  \draw[thick,draw=seg,fill=sqfill] (1.92*\i,1.92*\j) rectangle ++(.64,.64);
  \node at (1.92*\i+.32,1.92*\j+.32) {$\lab$};
 }
 \node at (1.28,3.09) {$\mathcal K_1$};
 \foreach \base/\slope/\len/\right in {3.68/{1/2}/.78/{1/2},8.18/1/1.04/{2/3}}{
  \begin{scope}[shift={(\base,0)}]
   \node at (2*\len,3.09) {$t=\slope$};
   \draw[thin,black!45] (-.15,0)--(4*\len+.15,0);
   \foreach \pos/\lab in {0/0,4/\right}{
    \draw (\pos*\len,.065)--(\pos*\len,-.065)
          node[below] {$\lab$};
   }
  \end{scope}
 }
 \foreach \id/\lab/\l/\r in {0/00/0/0,1/01/1/1.5,2/10/2/1.5,3/11/3/3}{
   \foreach \x/\len in {3.68+.78*\l/.78,8.18+1.04*\r/1.04}{
     \draw[densely dotted,black!40] (\x,0)--(\x,.38+.61*\id)
                  (\x+\len,0)--(\x+\len,.38+.61*\id);
     \draw[seg,line width=1.45pt] (\x,.38+.61*\id)--++(\len,0)
                  node[midway,above=-1pt] {$\lab$};
   }
 }
 \draw[seg,line width=1.4pt] (3.68,0)--++(3.12,0);
 \foreach \start in {0,1.56,3.12}{\draw[seg,line width=1.4pt]
    (8.18+\start,0)--++(1.04,0);}
\end{tikzpicture}
\caption{The projections under $\pi^t$ of the four squares indexed by
$\epsilon\eta$, where $(\epsilon,\eta)\in\{0,1\}^2$. We have separated
the intervals vertically to indicate their multiplicities. The union
of the intervals is drawn below each projection.}\label{fig:two}
\end{figure}

We remark that the lengths of the two projections in
Figure~\ref{fig:two} are the same. In fact,
\[
                       L_1(t)=\tfrac12\qquad(1/2\le t\le1).
\]
Indeed, the four intervals have length $(1+t)/12$ each, and
only the two middle ones can overlap in an interval of positive
length. The length of their intersection is
$(1+t)/12-(1-t)/4$. Thus at the first iterate we cannot
distinguish \emph{any} of these directions by looking at the
length of the projection. We can, however, distinguish them by
keeping track of multiplicities.

\subsection{A reduction to an interval of slopes}\label{subsec:reduction}
It suffices, in fact, to average over the very interval of slopes
on which we have just seen that $L_1$ is constant.
Let $J:=[1/4,1]$ and $J_+:=[1/2,1]$. We will prove the following
estimate.
\begin{proposition}\label{prop:chart}
For every $N\in\mathbb N$ we have
\begin{equation}\label{eq:chartaverage}
              \int_{J_+} L_N(t)\,dt\lesssim\frac{\log(N+2)}N.
\end{equation}
\end{proposition}

\begin{proof}[Proof of Theorem~\ref{th:log} assuming Proposition~\ref{prop:chart}]
By the symmetries of $\mathcal K_N$, it suffices to integrate over
$\theta\in[0,\pi/4]$. Making the change of variables $t=\tan\theta$, we obtain
\[
 \Fav(\mathcal K_N)=\frac4\pi\int_0^1
                \frac{L_N(t)}{(1+t^2)^{3/2}}\,dt .
\]
Here $L_N$ is measurable, since it is the length of a finite union of
intervals whose endpoints depend continuously upon $t$.

We first dispose of the directions $1/4\le t\le1/2$. Writing
$C_N$ as the union of two translates of $\tfrac14 C_{N-1}$ in the
first coordinate and using $C_N\subset C_{N-1}$ in the second, we have
\[
 L_N(t)\le2\big|\tfrac14 C_{N-1}+tC_{N-1}\big|
          =2tL_{N-1}\big(1/(4t)\big).
\]
Now $1/(4t)$ varies between $1/2$ and $1$ as $t$ varies between
$1/4$ and $1/2$. A change of variables therefore gives
\eqref{eq:chartaverage} with $J$ in place of $J_+$, upon increasing
the implicit constant to take care of $N=1$.

It remains to deal with the directions near the horizontal axis.
For $0\le h\le N$, write $C_N$ as the union of $2^h$ translates of
$4^{-h}C_{N-h}$. Recalling that $C_N\subset C_{N-h}$, we see that
\[
              L_N(4^{-h}t)\le 2^{-h}L_{N-h}(t).
\]
Hence, for $0\le h\le N/2$, the integral of $L_N$ over $4^{-h}J$
is at most $8^{-h}$ times the integral of $L_{N-h}$ over $J$.
Summing in $h$ and using the trivial bound $L_N\le1$ on the remaining
interval gives the desired estimate.
\end{proof}

\subsection{Outline of the proof}\label{subsec:outline}
Let us see how the overlap of the two middle intervals in
Figure~\ref{fig:two} enters the proof of Proposition~\ref{prop:chart}.
For $t\in J_+$ let $F_{j,t}(x)$ count the squares of generation
$j$ whose projections under $\pi^t$ contain $x$, and put
\[
       E_j(t):=\frac{1}{\ell_t}\int_\R F_{j,t}^2,\qquad
       D_j(t):=\frac{E_{j+1}(t)-E_j(t)}{2},\qquad
       \ell_t:=\frac{1+t}3 .
\]
The normalization is such that $E_0=1$. Let us go back to
Figure~\ref{fig:two} and denote by $I_{01}$ and $I_{10}$ the
projections of the two middle squares. In squaring $F_{1,t}$
we count the length of each of the four intervals once and
that of $I_{01}\cap I_{10}$ twice more. Consequently
\[
               D_0(t)=\frac{|I_{01}\cap I_{10}|}{\ell_t}
                     =\frac{t-1/2}{1+t}.
\]
Much the same thing happens at generation $j+1$. Indeed,
the pairs of squares contained in the \emph{same} square of
generation one contribute precisely $E_j$ to $E_{j+1}$, by
self-similarity. Thus, in computing $D_j$, we need only consider
pairs consisting of a descendant of $01$ and a descendant of $10$.

We will see in Section~\ref{sec:test} that $D_j$ has a limit
$D$ almost everywhere. Moreover, for some $r\approx\log(N+2)$,
\begin{equation}\label{eq:outline}
      N L_N(t)\lesssim 1+\frac{E_{r+1}(t)}{D(t)}+Z_N(t),
                     \qquad \int_{J_+}Z_N(t)\,dt\lesssim1 ,
\end{equation}
for almost every $t$ for which $D(t)>0$. In Section~\ref{sec:close}
we show that $D>0$ almost everywhere. Let us first see how
Proposition~\ref{prop:chart} follows, assuming that
\[
 \begin{split}
 \int_{1/2+b}^1\frac{E_{r+1}}D\,dt &\lesssim_b r+1,\\
 \int_{1/2+a}^{1/2+2a}\frac{E_{r+1}}D\,dt &\lesssim 1+(r+1)a
                            \qquad(0<2a\le b),
 \end{split}
\]
where $b>0$ is fixed and sufficiently small. Indeed, taking
$a=b/2,b/4,\ldots$ down to $a\approx1/N$, we obtain a total
of $O(\log N+r)$ for the sum of these integrals. On the
remaining interval we use $L_N\le1$.

How does the quotient in \eqref{eq:outline} arise?
Suppose that $2K$ squares of generation $j$ project onto
intervals containing $x$. At a later generation it may well
happen that \emph{none} of their descendants has a projection
containing $x$. Nevertheless, all of these projections are
contained in an interval about $x$ of length twice the length
of the projection of one of the original squares. This is
the observation of Nazarov, Peres and Volberg \cite{NPV2010}
which we use in Section~\ref{sec:stopnew}.

Suppose we follow a word until it first encounters such a stack,
or until generation $m$, whichever comes first. Let $S_j$ be
the proportion of the words which have yet to encounter a stack
by generation $j$. The average number of steps we take is
$S_0+\cdots+S_{m-1}$. What has this sum to do with $D$?

Fix $j<m$. In each square of generation $j$ which we have yet
to stop, count the pairs of descendants of generation $n$ which
go into \emph{different} children of this square. Their contribution
to $E_n$ is precisely $2S_jD_{n-j-1}$. Now sum over $j$. If $n$
is sufficiently large we expect to obtain approximately
$2D\sum_{j<m}S_j$. To estimate the very same sum from above, stop
each pair as soon as one of its members encounters a mark, or at
generation $m$. At this point we can count the neighbours of either
member of the pair, much as in the proof of Lemma~\ref{lem:frozen}.

There is one difficulty. A pair stopped at generation $i$ still
has $n-i$ generations of descendants. In Section~\ref{subsec:pairs}
we show that, after averaging the error in the direction of
projection, we can get by with just $r+1$ further generations,
irrespective of $i$. This accounts for the $E_{r+1}$ in
\eqref{eq:outline}. More precisely, when $Z_N\le N$ we obtain
\[
             D\sum_{j<m}S_j\lesssim K E_{r+1}.
\]
Thus by generation $m$ of order $K E_{r+1}/D$ at least three quarters
of the words have encountered a mark. We repeat the construction
in each of the remaining squares, halving $K$ each time. Since
the proportion of squares decreases at least fourfold, we can
sum the lengths of the coverings in a geometric progression.

If we fix $t$ for which $D(t)>0$, then
$E_{r+1}(t)/(2rD(t))\to1$ as $r\to\infty$. This tells us very little
about the \emph{integral} of the quotient.
For example, the $D_j(t)$ could be quite large initially and
very small thereafter. To deal with this possibility, let
\[
 B_i(t)=\int_\R\psi(x)R_i(x)R_i(tx)\,dx,\qquad
 B^*(t)=\sup_{i\ge0}B_i(t),
\]
where $\psi$ is a non-negative cutoff supported away from the
origin. The $B_i$ are the contributions to the second moment
from annuli of radii comparable to $4^i$. We show that $B_i$
has a limit $B_\infty\approx D$ almost everywhere and that
$E_{r+1}\lesssim(r+2)B^*$. Thus for $J_b:=[1/2+b,1]$ we are
led to prove that
\begin{equation}\label{eq:outline-ratio}
                    \int_{J_b}\frac{B^*}{B_\infty}\,dt<\infty .
\end{equation}

Choose $i$ so that $B_i(t)\ge B^*(t)/2$. Fixing a set $E$
of directions for which we have made the same choice of $i$,
we wish to compare the integrals of $B_i$ and $B_{i+s+k}$
over $E$. By the angular estimate of Section~\ref{sec:angular}
we can do this, for $k=O(s)$, if we omit the $s$ factors
immediately following the first $i$ in each coordinate. The
error in doing so is $O(k4^{-s})$.

The geometric mean of $1+\cos(2\pi x)$ is $1/2$. Since we have
omitted $2s$ such factors, this calculation suggests a cost of
$4^s$ in putting them back. We would have lost precisely the
power of four we had gained in averaging. In
Section~\ref{sec:logselect} we construct a set of frequencies
of sufficiently large mass on which we gain a factor of
$\exp(u\sqrt{s})$ over the geometric mean, for some $u>0$.
This gain allows us to sum over the choices of $i$ and $s$
in the proof of \eqref{eq:outline-ratio}.

What happens at $t=1/2$? The two products, taken together,
give a single product with successive frequencies in the
ratio two. After subtracting the mean, the sum of the
logarithms telescopes, by the double angle formula. For
directions close to $1/2$ we return in Section~\ref{sec:near}
to the calculation of $D_0$ at the beginning of this subsection.

\subsection*{Notation}
We let $\mathbb N:=\{1,2,\ldots\}$. We write $|A|$ for the Lebesgue measure of a measurable set $A\subset\R$,
and $\# A$ for the cardinality of a finite set $A$. We write
$X\lesssim Y$ whenever $X\le CY$ for an absolute constant $C>0$,
allowing dependence upon fixed cutoffs. We write $X\approx Y$ if
$X\lesssim Y$ and $Y\lesssim X$. All logarithms are natural unless
otherwise indicated. We write $X\lesssim_b Y$ when the implicit
constant is allowed to depend on $b$. We take $N$ sufficiently
large whenever necessary, increasing the absolute constant in
\eqref{eq:mainlog} to include the remaining values of $N$.

\subsection*{Acknowledgments}
The first author is supported by an \emph{Arts and Science Postdoctoral Fellowship}
at the University of Toronto as well as a \textit{Canadian Postdoctoral
Research Award} from the Natural Sciences and Engineering Research Council
of Canada.
The second author is partially supported by an \emph{NSERC Discovery Grant}
(Canada) and by grant PID2025-168349NB-I00, funded by
MICIU/AEI/10.13039/501100011033 and FEDER, UE (ERDF funds, EU).

\section*{AI Usage Disclosure}\label{sec:ai}
We used \textit{\textbf{GPT-6.3 Astra}} through ChatGPT and OpenAI
Codex to help develop the argument, carry out calculations, formalize
the proof in Lean, and write and revise the manuscript.
We take full responsibility for the mathematical content and
exposition of this paper. The Appendix, which we have called our
\hyperref[sec:diary]{\emph{Collaboration Diary}}, gives a detailed
account of how we worked together and how we used
\textit{\textbf{GPT-6.3 Astra}} throughout the project and in
preparing the manuscript.
In particular, ChatGPT and Codex assisted us with the argument
for pairs of words in Section~\ref{sec:test}, the choice of
frequencies in Section~\ref{sec:logselect}, the fourth moment
estimate in Lemma~\ref{lem:mom} and the proof of
Theorem~\ref{th:reciprocal}.

The ancillary files contain a Lean~4 proof of
Theorem~\ref{th:log} in the normalization used here. The
statement is given in \texttt{OneLog.Manuscript.main}. See also
\texttt{Paper.main} in \texttt{checks/Paper.lean}.
For Proposition~\ref{prop:stop} we
formalized an earlier argument. We explain how we came to the
one given here in the \hyperref[sec:history]{Version History}
and give the details of the correspondence in
\texttt{ProofHistory.md}. The arguments of
Sections~\ref{subsec:cells}, \ref{subsec:increment}--\ref{subsec:applystop}
and~\ref{sec:uniform} have not been formalized. The
\href{https://github.com/certainty-principle/favard-length-endpoint}{certificate}
accompanying \cite{MUfirst} pertains to the estimate proved there.

\section{The Counting Function and a Stopping Time}\label{sec:stopnew}

Fix an integer $2\le K\le N$ and $t\in J$. Suppose that we stop subdividing
a square as soon as it belongs to a stack of height at least $2K$.
What can we say about the counting function of the resulting
collection of squares? How much of the original construction have
we changed in doing so?

The first question has a particularly simple answer. Indeed,
the parent of any square at which we stop has yet to belong to a
stack of height at least $2K$. As we will see in
Section~\ref{subsec:frozen}, this observation alone gives us the
desired $L^2$ estimate. As for the second question, in
Section~\ref{subsec:propagation} we count the squares of a given
generation which have a marked ancestor. Inside each of the
remaining squares we have a smaller copy of the construction.
In Section~\ref{subsec:cells} we use this fact to lower the
height at which we stop from one block of generations to the next.

\subsection{The probability space, the stopping time and first marks}\label{subsec:firstmarks}
Let us begin by making precise the notion of a \emph{stack of squares}
in the direction $t$. We let $\ell_t:=(1+t)/3$ denote the length of
the projection of our initial square under the mapping $\pi^t$.

We index the squares comprising $\mathcal K_r$ by words
\[
      \bm{w}=(w_1,\ldots,w_r),\qquad
      w_i=(\epsilon_i,\eta_i)\in\{0,1\}^2,\quad 1\le i\le r.
\]
We write $|\bm{w}|=r$ for the length of $\bm{w}$. The image of the
square corresponding to $\bm{w}$ under $\pi^t$ is the interval
\[
 I_{\bm{w}}:=[y_{\bm{w}},y_{\bm{w}}+\ell_t4^{-r}],\qquad
 y_{\bm{w}}:=\sum_{i=1}^r4^{-i}(\epsilon_i+t\eta_i).
\]
If $\bm{w}'$ is an extension of $\bm{w}$, then $I_{\bm{w}'}\subset I_{\bm{w}}$. We remark
that the converse need not hold. Indeed, in Example~\ref{ex:two}
with $t=1$, two distinct squares at the same scale project onto the
same interval. For this reason, all references to parents and descendants
will be with respect to the words indexing the squares.

\begin{definition}\label{def:count}
The \emph{counting function} associated to $\mathcal K_r$ and $t$ is
\[
                  F_{r,t}(x):=\sum_{|\bm{w}|=r}\ind_{I_{\bm{w}}}(x).
\]
We also let
\[
          f_{r,t}:=\ell_t^{-1}F_{r,t},\qquad
          \mu_{r,t}:=4^{-r}\sum_{|\bm{w}|=r}\delta_{y_{\bm{w}}}.
\]
At generation zero the only word is the empty word. Thus
$f_{0,t}=\ell_t^{-1}\ind_{[0,\ell_t]}$ and $\mu_{0,t}=\delta_0$.
\end{definition}

Thus, $F_{r,t}(x)$ is the height of the stack of squares of generation
$r$ whose projections contain $x$. Observe that
\[
 \int_\R F_{r,t}(x)\,dx=4^r\ell_t4^{-r}=\ell_t,
 \qquad \int_\R f_{r,t}(x)\,dx=1.
\]
Since the support of $F_{r,t}$ has length $L_r(t)$, the average
height of a stack on this support is $\ell_t/L_r(t)$. This tells
us about a single generation. Suppose now that $L_N(t)>6/K$. What
proportion of the squares comprising $\mathcal K_N$ have an ancestor
which belonged to a stack of height at least $2K$ at \emph{some}
earlier generation?

Let us choose one of the $4^N$ squares comprising $\mathcal K_N$
uniformly at random. Identifying each square
with the word indexing it, we obtain the finite probability space
\[
       \Omega_N:=(\{0,1\}^2)^N,\qquad
       \mathbb P(A):=\frac{\# A}{4^N}\quad(A\subseteq\Omega_N).
\]
Equivalently, we choose the letters of $\bm{w}=(w_1,\ldots,w_N)$
independently and uniformly from $\{0,1\}^2$.

For any finite word $\bm{w}$ and $1\le r\le|\bm{w}|$, we write
$\bm{w}|_r:=(w_1,\ldots,w_r)$ for its initial subword of length $r$.
Since each word $\bm{v}$ of length $r\le N$ has exactly $4^{N-r}$
extensions of length $N$, we have
\[
       \mathbb P(\bm{w}|_r=\bm{v})=\frac{4^{N-r}}{4^N}=4^{-r}.
\]
For instance, given $x\in\R$, what is the probability that the
projection of the ancestor of our square at generation $r$ contains
$x$? By Definition~\ref{def:count}, we have
\[
       \mathbb P\big(x\in I_{\bm{w}|_r}\big)=4^{-r}F_{r,t}(x).
\]
Here two distinct squares projecting onto the same interval are
counted separately.

\begin{definition}\label{def:mark}
We say that a word $\bm{v}=(v_1,\ldots,v_r)$ of
length $r\ge1$ is \emph{marked} if
\[
             I_{\bm{v}}\cap\{x:F_{r,t}(x)\ge2K\}\ne\varnothing.
\]
By convention, the empty word is unmarked.

Given a finite word $\bm{w}$, we define the \emph{stopping time}
\[
 T_t(\bm{w}):=\min\{1\le r\le|\bm{w}|:\bm{w}|_r\text{ is marked}\},
\]
where we adopt the convention that $\min\varnothing=\infty$.

We let $\mathscr P_r$ denote the set of marked words of length $r$
none of whose proper initial subwords are marked. We refer to these
words as \emph{first marks} in the direction $t$.
\end{definition}

Returning to Example~\ref{ex:two}, at $t=1/2$ at most two intervals
of any given generation meet at a point, and hence no word is
marked. At $t=1$, the $2^r$ words of length $r$ formed using
only the letters $(0,1)$ and $(1,0)$ all project onto the same
interval. Along each such branch we encounter a mark as soon as
$2^r\geq2K$.

What is the probability that we encounter a mark for the first time
at generation $r$? Since $T_t(\bm{w})=r$ if and only if
$\bm{w}|_r\in\mathscr P_r$, we have
\[
          p_r(t):=\mathbb P(T_t=r)=4^{-r}\#\mathscr P_r
          \qquad (1\le r\le N).
\]
For the moment, let $1\le n\le N$ be arbitrary. We denote by $p(t)$
the probability that we encounter a mark within the first $n$
generations, suppressing the dependence on $n$. Thus,
\[
          p(t):=\mathbb P(T_t\le n)=\sum_{r=1}^n p_r(t).
\]

\subsection{The frozen counting function and its \texorpdfstring{$L^2$}{L2} estimate}\label{subsec:frozen}
Suppose that very few of the squares comprising $\mathcal K_n$ have
a marked ancestor. Can we conclude that $\int_\R f_{n,t}^2\lesssim K$?
The difficulty is that even a small proportion of the squares may
make a large contribution to this integral if their projections
overlap sufficiently often. Let us first see what happens if we
stop subdividing each square as soon as it is marked.

If a branch has yet to encounter a mark by generation $n$, we stop
at generation $n$. More precisely, we let
\[
 \mathscr P:=\left\{\bm{w}|_{\min\{T_t(\bm{w}),n\}}:
                                  |\bm{w}|=N\right\}.
\]
Every word of length $N$ begins with exactly one word in $\mathscr P$.
In particular, no two distinct words in $\mathscr P$ are extensions
of one another, and
\[
                 \sum_{\bm{w}\in\mathscr P}4^{-|\bm{w}|}=1.
\]

Consider now the following modification of $f_{n,t}$,
\begin{equation}\label{eq:frozendef}
                  g_t:=\ell_t^{-1}\sum_{\bm{w}\in\mathscr P}\ind_{I_{\bm{w}}}.
\end{equation}
For instance, if $\bm{w}\in\mathscr P_r$ with $1\le r\le n$, we have
replaced $4^{n-r}$ summands of $f_{n,t}$ by a single summand of $g_t$.
In doing so, we have preserved the mass $4^{-r}$ of this square.
In particular, $\int_\R g_t=1$. We refer to $g_t$ as the
\emph{frozen counting function}.

The choice of the squares in $\mathscr P$ is closely related to
the maximal marked squares of Nazarov, Peres and Volberg
\cite{NPV2010}, the marked discs of Bond and Volberg
\cite{BV2012} and the marked cylinders of
Marshall \cite{MARSHALL2026b}. What shall we do with the mass below
each such square? In the decomposition of Calder\'on and Zygmund
\cite{CZ1952}, one replaces the mass of a measure $\sigma$ on each
selected cube $Q$ by the measure
\[
                    \frac{\sigma(Q)}{|Q|}\ind_Q\,dx
\]
and keeps the difference, which has integral zero. See also the averaging operator of Hofmann and
Martell \cite{HM2010}.

In our case, the mass below $\bm{w}\in\mathscr P$ is $4^{-|\bm{w}|}$
and $|I_{\bm{w}}|=\ell_t4^{-|\bm{w}|}$. Their quotient is precisely
the coefficient $\ell_t^{-1}$ in \eqref{eq:frozendef}. There is
one important distinction. The cylinders are disjoint in $\Omega_N$,
but their projections may overlap. We must therefore average the
mass of the descendants of $\bm{w}$ on $I_{\bm{w}}$, even when
other squares project onto the very same interval. Indeed, if
we were to average the restriction of $f_{n,t}(x)\,dx$ to
$I_{\bm{w}}$, we would be averaging the contributions of these
other squares as well.

The point of stopping at the \emph{first} mark is that the parent
of every word in $\mathscr P$ is unmarked, even if we stopped
simply because we reached generation $n$.

\begin{lemma}\label{lem:frozen}
Let $\bm{w}$ be a word of length $r\ge1$ whose parent is unmarked. Then
\[
       \#\{\bm{w}':|\bm{w}'|=r,\ I_{\bm{w}'}\cap I_{\bm{w}}\ne\varnothing\}\le16K.
\]
Furthermore, $\|g_t\|_{L^2(\R)}^2\lesssim K$.
\end{lemma}
\begin{proof}
Any interval of length $|I_{\bm{w}}|$ intersecting $I_{\bm{w}}$ must contain at
least one of its endpoints. Since the parent of $\bm{w}$ is unmarked, at
each of these two endpoints there are fewer than $2K$ intervals of
generation $r-1$. Each has four children, giving the first assertion.

To prove the second assertion, we expand the square in
\eqref{eq:frozendef}. By symmetry, it suffices to consider those
pairs $(\bm{w},\bm{v})$ in $\mathscr P\times\mathscr P$ for which
$|\bm{w}|\le|\bm{v}|$. Fix $\bm{w}$ and write $r=|\bm{w}|$. If
$I_{\bm{v}}$ intersects $I_{\bm{w}}$, then so does $I_{\bm{v}|_r}$.
By the first assertion there are at most $16K$ choices for
$\bm{v}|_r$. For each such choice, the sum of
$|I_{\bm{v}}|$ over its extensions in $\mathscr P$ is at most $\ell_t4^{-r}$.
This last assertion follows by adding the probabilities of the
corresponding disjoint events. Thus,
\[
 \int_\R g_t(x)^2\,dx
 \le \frac{2}{\ell_t^2}\sum_{\bm{w}\in\mathscr P}16K|I_{\bm{w}}|
 =\frac{32K}{\ell_t}\lesssim K.\qedhere
\]
\end{proof}

\subsection{The propagation argument}\label{subsec:propagation}
How much have we changed $f_{n,t}$ in passing to $g_t$? If the first
mark occurs at generation $r\le n$, the contribution of the marked
square to each of the two functions has integral $4^{-r}$. On branches
which have yet to encounter a mark the two contributions agree.
Consequently,
\[
 \|f_{n,t}-g_t\|_{L^1(\R)}
 \le 2\sum_{r=1}^n 4^{-r}\#\mathscr P_r=2p(t).
\]
Let $E_{N,K}:=\{t\in J:L_N(t)>6/K\}$. We refer to $K$ as the
\emph{stacking parameter}. How large can $p(t)$ be when $t\in E_{N,K}$?

We apply the refinement of the propagation argument of Nazarov,
Peres and Volberg \cite{NPV2010} due to Marshall \cite{MARSHALL2026b}.
We give the argument here in terms of the first marks of
Definition~\ref{def:mark}. See also the argument with marked
cylinders in Lin \cite{LIN2026}.

\begin{lemma}\label{lem:markmass}
Suppose that $t\in E_{N,K}$. Then, for every $1\le n\le N$, we have
\[
                  p(t)\le\frac{2n\log K}{N}.
\]
\end{lemma}

\begin{proof}
Let $p:=p(t)$ and $a_0:=\lfloor N/n\rfloor$. If the probability of
encountering a mark in the first $n$ generations is $p$, what do we
gain by having $a_0$ opportunities to do so? Write
\[
 \bm{w}=(\bm{v}_1,\ldots,\bm{v}_{a_0},\bm{w}'),\qquad
 |\bm{v}_i|=n,\qquad |\bm{w}'|=N-a_0n.
\]
We apply Definition~\ref{def:mark} to each $\bm{v}_i$ as though we
were beginning the construction of the four-corner Cantor set anew.
Each $\bm{v}_i$ has the same distribution as $\bm{w}|_n$. Thus,
$\mathbb P(T_t(\bm{v}_i)\le n)=p$ for every $i$.

Let $\mathscr U$ denote the set of words for which we encounter no
mark in any of the $a_0$ subwords. That is, we let
\[
 \mathscr U:=\big\{\bm{w}\in\Omega_N:
    T_t(\bm{v}_i)>n\text{ for every }1\le i\le a_0\big\}.
\]
Since the $\bm{v}_i$ are independent,
\[
           4^{-N}\#\mathscr U=\mathbb P(\mathscr U)=(1-p)^{a_0}.
\]
Consequently,
\[
 \mathcal H^1\bigg(\bigcup_{\bm{w}\in\mathscr U}I_{\bm{w}}\bigg)
 \le\sum_{\bm{w}\in\mathscr U}|I_{\bm{w}}|
 =\ell_t(1-p)^{a_0}.
\]

Now suppose that $\bm{w}\notin\mathscr U$. Choose $1\le i\le a_0$
such that $h:=T_t(\bm{v}_i)\le n$. How does a mark encountered in
the $i$-th subword give rise to a mark along the original branch?

Here we use the self-similarity of $\mathcal K_N$. Let
$d:=(i-1)n$ and let $\bm{u}$ be the word consisting of the first $d$
letters of $\bm{w}$. For every word $\bm{v}$ of length $h$, we have
\[
            I_{\bm{u}\bm{v}}=y_{\bm{u}}+4^{-d}I_{\bm{v}},
\]
where $\bm{u}\bm{v}$ denotes concatenation and $y_{\bm{u}}=0$ if
$\bm{u}$ is empty. The interval $I_{\bm{v}_i|_h}$ belongs to a
stack of height at least $2K$. Since prepending $\bm{u}$ applies
the same affine map to every interval in this stack, we obtain
a stack of height at least $2K$ at generation $r:=d+h$ containing
$I_{\bm{w}|_r}$. In particular, $T_t(\bm{w})\le r$.

Let $x$ be a point common to these intervals. The interval $I$ centred
at $x$ of radius $\ell_t4^{-r}$ contains each of them and hence the
projections of all their descendants. Consequently,
\[
          \int_I f_{N,t}(y)\,dy\ge 2K4^{-r}=\frac{K}{\ell_t}|I|.
\]
Choosing one such interval for each $\bm{w}\notin\mathscr U$, we
obtain a finite cover of the portion of the projection which we
have yet to estimate. By the Vitali covering argument, we may
choose a disjoint subcollection whose threefold dilates cover the
original family. Indeed, it suffices to choose the intervals greedily
in order of non-increasing length (see Stein \cite{STEIN1970}).
Since $\int_\R f_{N,t}=1$, the sum of the lengths of the selected
intervals is at most $\ell_t/K$. Thus,
\begin{equation}\label{eq:blockprop}
            L_N(t)\le\frac{3\ell_t}{K}+\ell_t(1-p)^{a_0}.
\end{equation}
Recalling that $L_N(t)>6/K$ and $\ell_t\le2/3$, we obtain
\[
       \frac1K<(1-p)^{a_0}\le e^{-a_0p}.
\]
It follows that $p\le(\log K)/a_0\le 2n\log K/N$, as desired.
\end{proof}

How large can we take $n$ if we would like $p(t)$ to be
small, uniformly in $t\in E_{N,K}$? For instance, let
\begin{equation}\label{eq:spatialdepth}
 \xi:=\frac{1}{\log^2(N+2)},\qquad
 n:=\left\lfloor\frac{\xi N}{\log(2+K)}\right\rfloor
 \gtrsim\frac{N}{\log^3(N+2)}.
\end{equation}
By Lemma~\ref{lem:markmass}, we have
\[
       p(t)\le 2\xi,\qquad \|f_{n,t}-g_t\|_{L^1(\R)}\le4\xi
       \qquad(t\in E_{N,K}).
\]

Compare this choice of $n$ with that in Marshall \cite{MARSHALL2026b}.
We have used only $\approx\log^2(N+2)\log(2+K)$ blocks. The reason
we can do so is that the $L^2$ estimate for $g_t$ was proved before
we made any assumption on $p(t)$. On the other hand, $n/N$
still tends to zero. Even if we only ask that $p(t)\le1/2$,
the estimate of Lemma~\ref{lem:markmass} costs us a factor of
$\log K$. Where did we lose this logarithm?

\subsection{The contribution of the unmarked squares}\label{subsec:cells}
Let us go back to the proof of Lemma~\ref{lem:markmass}. Suppose
that three quarters of the words have encountered a mark. Why
should we insist upon finding a stack of the \emph{same} height
in each of the remaining squares?

We write $T_K$ for the stopping time of Definition~\ref{def:mark},
displaying the dependence upon $K$ and suppressing that upon $t$.
Put $S_j(K)=\mathbb P(T_K>j)$, so that $S_0(K)=1$.

\begin{lemma}\label{lem:rec}
Fix $t\in J_+$ and $H\ge1$. Suppose that for each integer
$2\le K\le N$ and $1\le m\le N$ we have
\begin{equation}\label{eq:rec}
        \E\min(T_K,m)=\sum_{j=0}^{m-1}S_j(K)\le KH.
\end{equation}
Then $NL_N(t)\lesssim H$.
\end{lemma}

\begin{proof}
Look for a stack of height at least $2K$ during the first
$m_K=\lceil4KH\rceil$ generations, provided $m_K\le N$.
Since $S_j(K)$ is decreasing, $S_{m_K}(K)\le1/4$. As in the
proof of Lemma~\ref{lem:markmass}, the projections of all
the words which have encountered a mark can be covered by
intervals of total length at most $3\ell_t/K$. This covers
the projections of all their descendants as well.

Take $q\ge0$ as large as possible subject to
$\sum_{i=1}^q m_{2^i}\le N$. Thus $N\lesssim 2^q H$, also
when $q=0$. If $q=0$, use $L_N(t)\le\ell_t$. Otherwise begin
with $K=2^q$ and, in each of the remaining
squares, repeat the argument with $K=2^{q-1}$, and so on down
to $K=2$. At the beginning of step $j+1$ the sum of the
side-lengths of the remaining squares is at most $4^{-j}$
times the side-length of the initial square. Each square is
treated as a new initial square. In particular, we need no
information about its neighbours in carrying out this step.
Rescaling the preceding coverings gives
\[
        L_N(t)\le 3\ell_t\sum_{j=0}^{q-1}4^{-j}2^{j-q}
                    +\ell_t4^{-q}\lesssim 2^{-q}.
\]
This proves the lemma.
\end{proof}

\section{The Counting Function and Associated Riesz Products}\label{sec:test}

In view of Lemma~\ref{lem:frozen}, it is natural to apply Plancherel's
identity to $g_t$. There is, however, one difficulty in doing so.
Recall that in the usual Fourier analytic approach to the Favard length
problem (see, for instance, Nazarov, Peres and Volberg \cite{NPV2010}
and Bond, {\L}aba and Volberg \cite{BLV2014}), one makes use of the fact
that the Fourier transform of the counting function can be written as
a product of trigonometric polynomials, up to a factor coming from
the projection of a single square. In the definition of $g_t$, we have
summed over squares of \emph{different} side-lengths. Thus, we no
longer have such a product representation at our disposal.

Let us therefore continue to subdivide all the squares up to
the same generation. We will use the stopping time to decide
which \emph{pairs} of squares to count. In doing so we have to
keep track of the direction of the chord joining two squares
even after we have specified a number of the initial letters of
both words. We begin with this question, and then return to
\eqref{eq:rec}.

We recall the product formula for squares of the same generation.
For the Fourier
analytic preliminaries used below, we refer the reader to
Stein and Shakarchi \cite{SS2003}. For a finite
complex measure $\nu$ on $\R$, we write
\[
       \widehat\nu(z):=\int_\R e(-zx)\,d\nu(x),\qquad
       e(x):=\exp(2\pi i x).
\]
Since the choices of digits in the two coordinates are independent,
Definition~\ref{def:count} gives
\[
 \widehat\mu_{k,t}(z)=
 \prod_{i=1}^k\left(\frac{1+e(-4^{-i}z)}2\right)
              \left(\frac{1+e(-4^{-i}tz)}2\right).
\]
In particular, if we let $w_0(x):=1+\cos(2\pi x)=2\cos^2(\pi x)$
and $R_k(x):=\prod_{i=0}^{k-1}w_0(4^ix)$, then
\begin{equation}\label{eq:prefixproduct}
            4^k|\widehat\mu_{k,t}(4^kz)|^2=R_k(z)R_k(tz).
\end{equation}

\subsection{The increase in the second moment}\label{subsec:increment}
Let us first see which pairs of squares account for the increase
in the second moment when we integrate over the whole line.

For the remainder of this section, unless otherwise indicated,
we take $t\in J_+$. Suppressing the dependence upon $t$, write
$\ell=\ell_t$, $F_i=F_{i,t}$ and
\[
 E_i:=\ell^{-1}\int_\R F_i(x)^2\,dx,\qquad
 D_i:=\tfrac12(E_{i+1}-E_i).
\]
In particular, $E_0=1$. Consider a pair of words of length
$i+1$ beginning with the same letter. Removing this letter
multiplies the length of the intersection of the two projected
intervals by four. Since we have four choices for the letter
we removed, the contribution of all such pairs to $E_{i+1}$
is precisely $E_i$. Thus $D_i\ge0$.

For instance, when $i=0$ the increase is twice the length of
the intersection of the two middle intervals in Figure~\ref{fig:two},
divided by $\ell$. In particular,
\begin{equation}\label{eq:first}
             D_0(t)=\frac{\ell-(1-t)}{4\ell}
                   =\frac{t-1/2}{1+t}.
\end{equation}
When $i$ is large we have to consider the intersections of the
projections of the \emph{descendants} of these two squares.
It will be useful to do the same calculation for the Fourier
transform.

Let $a=1/128$ and let $\psi$ be the continuous function which is
one on $[2a,15a]$, vanishes off $[a,16a]$ and is linear on each
of the remaining two intervals. We have chosen $a$ so that the
support is contained in $[0,1/8]$ (see \eqref{eq:low}), and
the interval on which $\psi=1$ so that its dilates by powers
of four cover $(0,\infty)$. Integrating by parts on the intervals of linearity
gives $|\widehat\psi(\xi)|\lesssim(1+|\xi|)^{-2}$. Put
\begin{equation}\label{eq:annuli}
 \begin{split}
 B_i(t)&:=\int_{\R}\psi(x)R_i(x)R_i(tx)\,dx\\
       &=\int_{\R}\psi(y/4^i)|\widehat\mu_{i,t}(y)|^2\,dy .
 \end{split}
\end{equation}
The equality is just \eqref{eq:prefixproduct}. Thus $B_i$ measures
the contribution of an annulus of radius comparable to $4^i$.
In Lemma~\ref{lem:compare} we show that
$\sum_{i=0}^j B_i\approx E_j$.

\begin{lemma}\label{lem:variation}
For some $0<\rho<1$ and all $k\ge0$ we have
\begin{equation}\label{eq:fast}
 \int_{J_+}\big(|D_{k+1}-D_k|+|B_{k+1}-B_k|\big)\,dt
                         \lesssim \rho^k .
\end{equation}
In particular, $D_k$ and $B_k$ converge almost everywhere and in
$L^1(J_+)$, say to $D$ and $B_\infty$, respectively.
\end{lemma}

\begin{proof}
For the counting function we shall use the length of the
intersection of two intervals, and for the annuli the Fourier
transform of the cutoff. Let $\phi(x):=(1-|x|)_+$ and let
\[
         \Psi(u):=\int_\R\psi(x)\cos(2\pi ux)\,dx .
\]

In calculating $E_{k+1}-E_k$ we can discard all pairs
of words beginning with the same letter. Of the remaining
pairs, only those beginning with $(1,0)$ and $(0,1)$, in
either order, need be considered, since $t\ge\ell_t$.

Let $X_k,X_k',Y_k,Y_k'$ be independent copies of
$\sum_{a=1}^k\epsilon_a4^{-a}$, and write $U_k=X_k-X_k'$ and
$V_k=Y_k'-Y_k$. If we take the first letters to be $(1,0)$
and $(0,1)$, respectively, the difference between the left
endpoints of the projected intervals is
$(1+U_k-t(1+V_k))/4$. The length of the intersection of two
intervals of length $h$ whose left endpoints differ by $x$ is
$h\phi(x/h)$. There are $4^{2k}$ ordered pairs with the prescribed
first letters, and reversing the order of the letters gives the
same contribution. Recalling the factor of $1/2$ in the
definition of $D_k$, we obtain
\begin{equation}\label{eq:tent}
 4D_k=\E H_k(t),\qquad
 H_k(t)=4^k\phi\big(4^k[1+U_k-t(1+V_k)]/\ell_t\big).
\end{equation}
Since $1+V_k\ge2/3$, the set of $t$'s on which $H_k$
is non-zero has length $O(4^{-k})$. In particular,
$\int_{J_+}D_k\,dt\lesssim1$ and $\int_{J_+} E_k\,dt\lesssim k+1$.

For $B_{k+1}$ we obtain, on expanding the square in
\eqref{eq:annuli},
\[
 B_{k+1}=4^{-k-1}\!
 \sum_{|\bm w|=|\bm v|=k+1}
         \Psi\big(4^{k+1}(y_{\bm w}-y_{\bm v})\big).
\]
The pairs having the same first letter contribute exactly $B_k$.
The contribution of the two middle squares, in either order
taken together, is
\begin{equation}\label{eq:bandmiddle}
 \frac12\E\widetilde H_k(t),\qquad
 \widetilde H_k(t):=4^k\Psi\big(4^k[1+U_k-t(1+V_k)]\big).
\end{equation}
There is a slight difference here. Since $\Psi$ is no longer
compactly supported, we have to consider the other pairs of
distinct first letters as well.

Let $Z$ and $Z'$ be independent left endpoints of generation $k$,
chosen with multiplicity. For any one of these other pairs the
distance between the two left endpoints, multiplied by four,
has the distribution of
\[
                   z=c+Z-Z'\ge Z+(\ell-Z'),
\]
where $c$ is the difference of the two digits, taken positive.
Indeed $c\ge t\ge\ell$. If $4^{-k}\le u\le1$, the probability
that $Z\le u$ is $O(u)$. To see this, take $4^{-q}\approx u$,
$q\le k$. Since the smallest positive digit is at least $1/2$,
the first $q-O(1)$ letters must all be $(0,0)$.
The same estimate holds for $\ell-Z'$ by reflection. Hence
$\mathbb P(z\le u)\lesssim u^2$, and summing over dyadic intervals
gives
\[
  4^k\E|\Psi(4^kz)|\lesssim
  4^k\E(1+4^kz)^{-2}\lesssim (k+1)4^{-k}.
\]

Consider $H_k$ in \eqref{eq:tent} as a function of $t$. The centre
of the tent is the slope
\[
       \tau_k=\frac{A_k}{B'_k},\qquad A_k=1+U_k,\quad B'_k=1+V_k.
\]
Here the prime distinguishes the denominator from the integral
$B_k$. Notice that $1/2\le\tau_k\le2$. What happens to the
distribution of these slopes if we prescribe the first $p$ digits
of each of the four Cantor coordinates? Write $\mathcal F_p$ for
the information given by these digits. We take the four strings to be
infinite, truncating them at the indicated generation. We claim that for some $0<\rho_0<1$,
\begin{equation}\label{eq:cond}
 \int_{J_+}\E\left(
  |\E(H_l-H_k\mid\mathcal F_p)|
  +|\E(\widetilde H_k\mid\mathcal F_p)|
              \right)\,dt\lesssim \rho_0^{k-p},\qquad l\ge k\ge p.
\end{equation}
We have put the absolute value \emph{inside} the average over
the initial words. We will need precisely this order in
Section~\ref{subsec:pairs}.

Put $\delta=4^{-k}$. In $H_k$ replace $\ell_t$ by
$\ell_{\tau_k}$. This costs $O(\delta)$ in $L^1(J_+)$ even with
all the digits prescribed. Indeed, on either support
$|t-\tau_k|\lesssim\delta$, and $\phi$ is Lipschitz.
After this change both functions are defined on the whole line
and have the form
\[
 M_k(t)=\delta^{-1}K_{\tau_k}\big(B'_k(t-\tau_k)/\delta\big),
 \qquad K_z(x)=\phi(x/\ell_z)\quad\text{or}\quad K_z(x)=\Psi(x).
\]
We use $\ell_z=(1+z)/3$ also for $1<z\le2$. The two kernels
have integrals $\ell_z$ and zero, respectively, since $\psi(0)=0$. Both are
$O((1+|x|)^{-2})$ and their derivatives have bounded $L^1$
norms, uniformly in $z$. For $\Psi'$ this follows by integrating
by parts twice on the intervals of smoothness of $x\psi(x)$.

Take a Schwartz function $\chi$ whose Fourier transform is smooth,
one on $[-1,1]$ and supported in $[-2,2]$. Write
$\chi_R(t)=R\chi(Rt)$ and $\Delta_R f=(\chi_{2R}-\chi_R)*f$.
The estimate which we need on an angular frequency annulus is
\begin{equation}\label{eq:angular-chord}
  \E\|\Delta_R\E(M_k\mid\mathcal F_p)\|_1
       \lesssim (R/4^p)^{-\epsilon},\qquad R\ge4^p,
\end{equation}
where $\epsilon>0$ is absolute and the norm is on $\R$.

Let us first see how this gives \eqref{eq:cond}. Take
$R_0=4^{(k+p)/2}$. Convolving $M_k$ with $\chi_{R_0}$, we
may replace it before convolution by a point mass at $\tau_k$
of the same total mass, at a cost of at most
\[
 C\int_{\R}\min(1,R_0\delta |x|)(1+|x|)^{-2}\,dx
       \lesssim (R_0\delta)^{1/2}
\]
in $L^1$. This follows by translating $\chi_{R_0}$ and using
$\|\chi_{R_0}'\|_1\lesssim R_0$. For the second kernel the point
mass vanishes. For the first its mass is $\ell_{\tau_k}/B'_k$.
At any generation $l\ge k$ both this mass and the location change
by $O(\delta)$, giving an additional error $O(R_0\delta)$.
These bounds persist under conditional expectation. Summing
\eqref{eq:angular-chord} for $R=2^jR_0$, $j\ge0$, gives
\eqref{eq:cond} since $\chi_R$ is an approximate identity.

To prove \eqref{eq:angular-chord}, divide each of the four
strings at generation $h$, where
\[
       V=4^h\approx 4^p(R/4^p)^{2/3},\qquad W=R/V .
\]
We round $h$ down, so $h\ge p$, $W\approx(R/4^p)^{1/3}$ and
$V\gtrsim W^2$. For bounded $W$ the estimate follows from the uniform
$L^1$ bound for $M_k$. Suppose therefore that $W$ is large.
Put $d=\log_4(8/3)$. Then $3d>2$, since $4^{2-3d}=27/32$.
Fix $0<\eta<1$ so small that $3d(1-\eta)>2$. If
$R\delta>W^\eta$, the mean zero of $\chi_{2R}-\chi_R$ and
$\|M_k'\|_1\lesssim\delta^{-1}$ give a bound of
$O((R\delta)^{-1})$ in \eqref{eq:angular-chord}, as desired.
We may thus assume that
\[
              4^{k-h}=W/(R\delta)\ge W^{1-\eta}.
\]
In particular $h\le k$. By the triangle inequality and the tower
property we may condition on $\mathcal F_h$ in place of
$\mathcal F_p$ on the left hand side of \eqref{eq:angular-chord}.

The advantage of doing so is that $\tau_k$ now lies within $C/V$
of $\tau_h$. Outside an interval about $\tau_h$ of twice this
radius, the $L^1$ norm after convolution with $\chi_{2R}-\chi_R$
is $O(V\delta+W^{-1})$. Indeed, either the original kernel is
evaluated at distance at least $C/(2V)$ from $\tau_k$, or the
convolution translates by at least $C/(2V)$. Use the decay of
$K_z$ in the first case and of $\chi$ in the second. Notice
that $V\delta\le W^{\eta-1}$.

On the remaining interval we use Cauchy--Schwarz and Plancherel.
Write $b=B'_h$, $z=\tau_h$ and $q=k-h$. Conditional on the first
$h$ digits we have, with fresh independent differences $U_q,V_q$,
\[
       \tau_k=z+\frac{U_q-zV_q}{bV}+O(V^{-2}).
\]
For $\Phi_q(\xi)=\E e(\xi U_q)$ it follows, when $|\xi|\approx R$,
that
\begin{align*}
 \E(\widehat M_k(\xi)\mid\mathcal F_h)
 &=\frac{e(-\xi z)}b\widehat K_z(\delta\xi/b)
        \Phi_q(\xi/(bV))\Phi_q(z\xi/(bV))\\
 &\quad+O(V^{-1}+R/V^2).
\end{align*}
Indeed, the exact transform has the factor
$(B'_k)^{-1}\widehat K_{\tau_k}(\delta\xi/B'_k)$.
Replacing $B'_k,\tau_k$ by $b,z$ in this factor costs $O(V^{-1})$
uniformly in $\xi$. To see this, the two transforms
$\widehat K_z(u)$ are
$\ell_z\sinc^2(\pi\ell_z u)$ and
$(\psi(u)+\psi(-u))/2$, respectively, where $\sinc x=\sin(x)/x$
and $\sinc 0=1$. Both are uniformly Lipschitz under dilations
by factors near one. The remaining error comes from the phase.
The differences are symmetric, so that the two signs in the
linear part of the phase are immaterial.

The error contributes at most
$O(W^{1/2}(V^{-1}+R/V^2))=O(W^{-1/2})$ to the local $L^1$
norm. For the main term, change variables to $w=\xi/(bV)$.
Since $2/3\le b\le4/3$, the square of the resulting bound,
averaged in the first $h$ digits, is at most a constant times
\begin{equation}\label{eq:two-squares}
       \int_{|w|\approx W}|\Phi_q(w)|^2\,\E|\Phi_q(\tau_hw)|^2\,dw .
\end{equation}
Here we have used the factor $O(1/V)$ coming from the length
of the interval on which we applied Cauchy--Schwarz.

Put $U=\min(W,4^q)$. We need two elementary consequences of
the identity $(1/4)^2+(1/2)^2+(1/4)^2=3/8$. They are
\begin{align}
 \mathbb P(\tau_h\in I)&\lesssim W^{-d}
              &&(|I|\le C/W),\label{eq:strip}\\
 \sum_{|a|\le CW}\sup_{[a,a+1]}|\Phi_q|^2
              &\lesssim W U^{-d} &&(a\in\Z).\label{eq:unit}
\end{align}
In the first estimate truncate the two differences at depth
$j\le h$ with $4^j\approx W$. The possible values in either
coordinate are $4^{-j}$-separated. For a fixed value of one
coordinate only a bounded number of values of the other can
give a ratio in $I$, allowing also for the tails. If the two
prefixes have masses $p_1,p_2$, use
$2p_1p_2\le p_1^2+p_2^2$ and sum. Distinct difference strings
give distinct sums, so the sum of the squared masses in either
coordinate is $(3/8)^j$. This proves \eqref{eq:strip}.
For \eqref{eq:unit} take $4^j\approx U$ with $j\le q$.
Over a period of length $4^j$ the integrals of $|\Phi_j|^2$
and $|\Phi_j'|^2$ are $O(4^j(3/8)^j)$ by orthogonality,
since the positions of the atoms are bounded. The remaining
factor in $\Phi_q(w)=\Phi_j(w)\Phi_{q-j}(4^{-j}w)$ and its
derivative are bounded. Apply the one-dimensional $H^1$
supremum estimate on each unit interval and sum over
$O(W/U)$ periods.

For fixed $|w|\approx W$, the probability that $\tau_h w$
belongs to any given unit interval is $O(W^{-d})$. It follows
from \eqref{eq:unit}, applied twice, that \eqref{eq:two-squares}
is bounded by a constant times
\[
     W^{-d}(W U^{-d})^2\le W^{2-d-2d(1-\eta)},
\]
where we used $U\ge W^{1-\eta}$. The exponent
is negative by our choice of $\eta$. Taking square roots gives
\eqref{eq:angular-chord}, and hence \eqref{eq:cond}.
Finally take $p=0$ and $l=k+1$ there. In view of
\eqref{eq:tent}, \eqref{eq:bandmiddle} and the bound for the
other pairs of first letters, this gives \eqref{eq:fast}.
The convergence assertions follow by summing the absolute
differences.
\end{proof}

We record two consequences of Lemma~\ref{lem:variation}. For
$B^*:=\sup_i B_i$, we have $B^*\in L^1(J_+)$ and
\begin{equation}\label{eq:tailvariation}
 \int_{J_+}\sup_{i\ge m}\big(|B_i-B_\infty|+|D_i-D|\big)\,dt
                       \lesssim \rho^m.
\end{equation}
Moreover, taking $\beta>1$ so close to one that $\beta\rho<1$,
we have
\begin{equation}\label{eq:var}
  V(t):=\sum_{k=0}^\infty (k+1)^2\beta^{k+1}
                    |D_{k+1}(t)-D_k(t)|\in L^1(J_+).
\end{equation}
The extra factor of $(k+1)^2$ will be convenient when we
consider directions close to $1/2$ in Section~\ref{sec:near}.

\subsection{The descendants of two squares}\label{subsec:pairs}
Fix two distinct squares of the same generation. How much
would we change the integral of the product of their counting
functions if we were to follow both squares for only $r$
further generations? We will have occasion to choose the
pairs \emph{after} we know the direction of projection.

Let $F_{\bm w,h}$ count the descendants of $\bm w$ a further
$h$ generations down. Thus for $|\bm w|=j$ we have
$F_{\bm w,h}(x)=F_h(4^j(x-y_{\bm w}))$. Write
\[
 C_h(\bm w,\bm v):=\ell^{-1}\int_\R F_{\bm w,h}F_{\bm v,h}.
\]
By Cauchy--Schwarz,
$C_h(\bm w,\bm v)\le4^{-j}E_h$ for $|\bm w|=|\bm v|=j$.
The integral vanishes unless $I_{\bm w}$ meets $I_{\bm v}$.

\begin{lemma}\label{lem:inc}
For $j\ge1$ and $h\ge r\ge1$ we have
\begin{equation}\label{eq:inc}
 \int_{J_+}\sum_{\substack{|\bm w|=|\bm v|=j\\\bm w\ne\bm v}}
     |C_h(\bm w,\bm v)-C_r(\bm w,\bm v)|\,dt
                     \lesssim j\rho_0^r .
\end{equation}
\end{lemma}

\begin{proof}
Group the ordered pairs according to the length $d<j$ of
their longest common initial word. Of the next two letters
only $10,01$ and $01,10$ need be considered. Fix the first
order, writing $10$ for $(1,0)$ and $01$ for $(0,1)$. There
are $p=j-d-1$ letters left in each word. In the notation of
\eqref{eq:tent} these specify the first $p$ digits of the four
Cantor coordinates.

Each pair has $4^{2h}$ ordered pairs of descendants and the
length of a single projected interval at this depth is
$\ell4^{-j-h}$. The common initial word cancels in taking the
difference of the two left endpoints. Consequently
\[
 C_h(\bm w,\bm v)
 =4^{2h}4^{-j-h}4^{-(p+h)}
       \E(H_{p+h}\mid\mathcal F_p)
 =4^{-j-p}\E(H_{p+h}\mid\mathcal F_p),
\]
where the conditional expectation is evaluated on the four
specified strings. There are $4^d$ choices of the common
initial word and $4^{2p}$ choices of the two strings of letters
following the separation. Since $4^d4^{2p}4^{-j-p}=1/4$,
the sum of the absolute differences for this order and this
$d$ is precisely
\[
       \tfrac14\E\big|\E(H_{p+h}-H_{p+r}\mid\mathcal F_p)\big|.
\]
Integrate in $t$, apply \eqref{eq:cond} and sum over the two
orders and the $j$ choices of $d$.
\end{proof}

The exclusion of the diagonal in \eqref{eq:inc} is essential.
Indeed, $\sum_{|\bm w|=j}C_h(\bm w,\bm w)=E_h$.

\subsection{Applying the stopping time}\label{subsec:applystop}
Which of the two squares of a pair should we stop first?
The point is that up to the first mark of \emph{either} square
we have a bound for the number of neighbours of both parents.

\begin{proposition}\label{prop:stop}
There is an integer $r\approx\log(N+2)$ and a non-negative
function $Z_N$ with $\int_{J_+} Z_N\,dt\lesssim1$ such that
for almost every $t\in J_+$ with $D(t)>0$ we have
\begin{equation}\label{eq:stop}
         NL_N(t)\lesssim 1+\frac{E_{r+1}(t)}{D(t)}+Z_N(t).
\end{equation}
\end{proposition}

\begin{proof}
Put $n=N+r+1$. For the moment we keep $r\ge1$ arbitrary.
Extend the words of $\Omega_N$ by $r+1$ independent letters.
Of course the probabilities $S_d(K)$ for $d\le N$ are unchanged.
For $1\le m\le N$ and $2\le K\le N$, consider two words of
length $n$ whose longest common initial word has length
$d<m$. Retain the pair if this initial word has yet to
encounter a mark. We count ordered pairs. Let $A$ denote their
contribution to $E_n$, so each pair contributes the length of
the intersection of the two projected intervals divided by $\ell$.

Fix a common initial word of length $d$. The contribution of its
descendants which separate at the next letter is
$4^{-d}(E_{n-d}-E_{n-d-1})$. Since there are $4^d S_d(K)$
choices of this initial word, we have
\begin{equation}\label{eq:firstcount}
                 A=2\sum_{d=0}^{m-1}S_d(K)D_{n-d-1}.
\end{equation}

Now stop both words at generation $j$, where $j$ is the
smaller of $m$ and the two first marking times. Since $j>d$,
the two words $\bm w,\bm v$ at which we stop are distinct.
Conversely, consider any two distinct words of length $j\le m$
neither of which has a marked proper ancestor. If $j<m$,
require in addition that at least one of them be marked.
Call the collection of these ordered pairs $\mathcal A_j$.
\emph{Every} pair of descendants of such a pair is counted in
\eqref{eq:firstcount} and is stopped at generation $j$. Thus
\begin{equation}\label{eq:secondcount}
           A=\sum_{j=1}^m\sum_{(\bm w,\bm v)\in\mathcal A_j}
                           C_{n-j}(\bm w,\bm v).
\end{equation}
There is no double counting when both words are first marked
at the same generation.

Let us replace $n-j$ by $r+1$ in \eqref{eq:secondcount}.
For $j<m$ we can take the first member of the pair to be
in $\mathscr P_j$, at a cost of a factor of two. Fix this
member. If the two intervals intersect, the projections of
their parents intersect also. These are intervals of equal
length and hence the projection of the second parent contains
at least one endpoint of that of the first. Since the first
parent is unmarked, fewer than $2K$ parent intervals contain
either specified endpoint. Each parent has four children.
This gives $O(K)$ choices of the second member, and the same
argument works at $j=m$, where the first member can be any
word with no marked proper ancestor.

By the estimate preceding Lemma~\ref{lem:inc}, the modified
sum is therefore at most a constant times
\[
    K E_{r+1}\left(\sum_{j=1}^{m-1}4^{-j}\#\mathscr P_j
                           +S_{m-1}(K)\right)=K E_{r+1}.
\]
Notice how the probability of a \emph{first} mark enters
this calculation.

To account for the two replacements, put
\begin{align*}
 \frac{Z_N}N={}&2N\sup_{k\ge r+1}|D_k-D|\\
 &+\sum_{j=1}^N\sum_{\substack{|\bm w|=|\bm v|=j\\\bm w\ne\bm v}}
   |C_{n-j}(\bm w,\bm v)-C_{r+1}(\bm w,\bm v)|.
\end{align*}
By \eqref{eq:tailvariation} and Lemma~\ref{lem:inc},
$\int_{J_+}Z_N\,dt\lesssim N^2\rho^r+N^3\rho_0^r$.
Take $r$ to be a sufficiently large multiple of $\log(N+2)$,
rounded up. Neither $K$ nor $m$ occurs in $Z_N$.
Since $n-d-1\ge r+1$ in \eqref{eq:firstcount}, the two counts
give
\[
          2D\sum_{d=0}^{m-1}S_d(K)
                    \lesssim K E_{r+1}+Z_N/N .
\]
For $Z_N\le N$ and $D>0$, apply Lemma~\ref{lem:rec} with $H$
a sufficiently large constant times $1+E_{r+1}/D$, recalling
that $E_{r+1}\ge1$. For $Z_N>N$ use $L_N\le1$.
\end{proof}

\section{Averaging the Riesz Products}\label{sec:angular}

In integrating \eqref{eq:stop} we have to compare a second
moment involving only the first $r+1$ generations with a quantity
$D$ obtained by letting the generation tend to infinity.
Let us phrase the question in terms of the $B_i$ of \eqref{eq:annuli}.
If we know $\int_E B_i(t)\,dt$ for some set of directions $E$,
what can we say about $\int_E B_{i+s+k}(t)\,dt$ for arbitrarily
large $k$?

We begin by leaving out $s$ factors of each of the two Riesz
products in the latter integral. More precisely, let
\begin{equation}\label{eq:gap-product}
          P_{i,s,k}(x):=R_i(x)R_k(4^{i+s}x).
\end{equation}
Thus $R_{i+s+k}(x)=P_{i,s,k}(x)R_s(4^ix)$. We will refer to the
$s$ positions $i,\ldots,i+s-1$ as the \emph{gap}.

To begin with, fix $i,s$ and a measurable set $E\subset J_+$.
Put $y=4^ix$ and
\[
  \omega_i(y)=\psi(y/4^i)|\widehat\mu_{i,t}(y)|^2,\qquad
  d\nu_0=\ind_E(t)\omega_i(y)\,dy\,dt.
\]
We suppress the dependence of $\omega_i$ upon $t$. By
\eqref{eq:annuli}, $\int\omega_i(y)\,dy=B_i(t)$. Inserting the
last $k$ factors in each coordinate we obtain the measure
\begin{align*}
 d\nu&=R_k(4^s y)R_k(4^s ty)\,d\nu_0\\
     &=\ind_E(t)\psi(x)P_{i,s,k}(x)P_{i,s,k}(tx)\,dx\,dt.
\end{align*}
The object of this section is to compare integrals with respect
to $\nu$ and $\nu_0$. The reason for making this comparison is
the identity
\begin{equation}\label{eq:restore-identity}
                 \int_E B_{i+s+k}(t)\,dt
                   =\int R_s(y)R_s(ty)\,d\nu .
\end{equation}

There is already an instructive use of averaging in the proof of
Nazarov, Peres and Volberg \cite{NPV2010}. In estimating
the contribution of a set of bad frequencies, they enlarge the
set of slopes to $[0,1]$ and make the change of variables
$u=y+ty$, $v=y-ty$ to separate the two products. Here we wish to
retain the integral over $E$ in the main term, although we have
very little information concerning $E$.

\subsection{Inserting the factors in both coordinates}
To compare the masses of $\nu$ and $\nu_0$ it suffices to
take $G\equiv1$ in the following lemma. In order to put back the
factors in the gap we will need to make the same comparison
after multiplying both measures by $G(y,ty)$.
For a trigonometric polynomial $G$ of period one in each of its
variables we denote by $\|G\|_{\mathcal A}$ the sum of the absolute
values of its Fourier coefficients.

\begin{lemma}\label{lem:transfer}
Suppose $s\ge1$ and $G(y,z)$ has degree at most $4^s/8$ in each
variable. Then, uniformly in $E$, $i$ and $k$,
\begin{equation}\label{eq:transfer}
 \left|\int G(y,ty)\,(d\nu-d\nu_0)\right|
              \lesssim k4^{-s}\|G\|_{\mathcal A}.
\end{equation}
\end{lemma}

\begin{proof}
Let us first estimate the integral of a single exponential.
For $T\ge1$ and $\max(|u|,|v|)\gtrsim T$, we have
\begin{equation}\label{eq:onewave}
 \int_{J_+}\left|\int_\R\psi(x)e(ux+vtx)\,dx\right|\,dt
         =\int_{J_+}|\widehat\psi(-u-vt)|\,dt\lesssim\frac1T .
\end{equation}
Indeed, if $|v|\ge |u|/2$ we make the change of variables
$z=u+vt$ and use $\widehat\psi\in L^1(\R)$. Otherwise,
$|u+vt|\ge |u|/2$ and we use the decay of $\widehat\psi$.

Take $G(y,z)=e(my+nz)$ and return to the original variable $x$.
Suppose we have put back $j$ of the last $k$ factors in each
coordinate, beginning with the smallest frequency. The product
which multiplies $\psi(x)$ is now
\[
       e(4^imx+4^intx)P_{i,s,j}(x)P_{i,s,j}(tx).
\]
Each $R_l$ has non-negative Fourier coefficients with sum
$R_l(0)=2^l$, and degree $(4^l-1)/3$. Thus, on writing the above
expression as a sum of exponentials $e(ux+vtx)$, the coefficients
sum to $4^{i+j}$. Moreover, if $T=4^{i+s+j}$, then
\[
 \max(|u|,|v|)\le\frac{4^{i+s}}8+\frac{4^i-1}3
                  +4^{i+s}\frac{4^j-1}3\le\frac T3.
\]
In passing from $j$ to $j+1$ we multiply by
$(1+\cos(2\pi Tx))(1+\cos(2\pi Ttx))$. Upon subtracting the
preceding product, at least one of the two frequencies in each
term has absolute value at least $2T/3$. By \eqref{eq:onewave},
the integral changes by at most a constant times
\[
                     \frac{4^{i+j}}{4^{i+s+j}}=4^{-s}.
\]
In particular, the number of factors which we had retained
\emph{before} the gap has disappeared from the estimate.
Adding over $0\le j<k$ and over the terms of $G$ gives
\eqref{eq:transfer}.
\end{proof}

Notice that \eqref{eq:transfer} does not apply to the very
product we wish to integrate in \eqref{eq:restore-identity}.
Even the last factor $1+\cos(2\pi4^{s-1}y)$ has degree greater
than $4^s/8$. In taking logarithms we can afford to omit a few
factors, provided none of them is too close to zero.
For this latter purpose we must consider \emph{all} the factors,
including the last one.

\subsection{Inserting the factors in one coordinate}
Suppose, for instance, that we wish to estimate the measure
of the set on which $|\cos(\pi4^{s-1}y)|$ is small. This
condition involves $y$ alone. We may therefore leave the
product $R_k(4^s y)$ where it is and ask how much we lose in
replacing $R_k(4^s ty)$ by its mean.

\begin{lemma}\label{lem:onecoord}
Let $Y=y$ or $Y=ty$. For any trigonometric polynomial $G$ of
period one, we have
\begin{equation}\label{eq:transfer-one}
 \left|\int G(Y)\,d\nu-\int G(Y)R_k(4^sY)\,d\nu_0\right|
              \lesssim k(k+1)4^{-s}\|G\|_{\mathcal A}.
\end{equation}
In particular, there is no restriction on the degree of $G$.
\end{lemma}

\begin{proof}
Write $(X,X')=(x,tx)$ or $(tx,x)$, according as $Y=y$ or $ty$.
We first claim that, if $T\ge1$ and $|v|\ge T/3$, then
\begin{equation}\label{eq:free}
 \left|\int_E\int_\R\psi(x)e(uX+vX')R_l(TX)\,dx\,dt\right|
                   \lesssim \frac{l+1}T ,
                         \qquad u\in\R .
\end{equation}
When $l=0$ this follows from \eqref{eq:onewave}. For $l\ge1$
let $W=4^{l-1}T$ be the largest frequency of a factor of
$R_l(TX)$. Expanding this factor gives three integrals with
$l-1$ in place of $l$, with respective frequencies and coefficients
\[
            u,\quad u+W,\quad u-W,\qquad
            1,\quad\tfrac12,\quad\tfrac12 .
\]
For any one of these frequencies of absolute value at least
$W/2$, expand the remaining $l-1$ factors as well. Their
frequencies have absolute value less than $W/3$, so that by
\eqref{eq:onewave} the corresponding integral is
$O(2^{l-1}/W)=O(1/T)$.

If $|u|\ge W/2$ this disposes of the first integral. If
$|u|<W/2$ it disposes of both the second and the third.
In either case the sum of the coefficients of the remaining
terms is at most one. Consequently each step costs us only
$O(1/T)$, proving \eqref{eq:free} by induction.

Now take $G(Y)=e(mY)$. As in the proof of
Lemma~\ref{lem:transfer}, put back the factors in $X'$ one at
a time. At the $j$-th step, with $T=4^{i+s+j}$, the difference
which we must integrate against $\psi(x)$ is
\[
 e(4^imX)P_{i,s,j}(X)P_{i,s,j}(X')R_{k-j}(TX)\cos(2\pi TX').
\]
Expand the two partial products and the cosine. Each resulting
frequency in $X'$ has absolute value at least $2T/3$, independently
of $m$. Thus \eqref{eq:free} gives, for this step, a bound of
\[
          O\left(4^{i+j}\frac{k-j+1}{T}\right)
                           =O\big((k-j+1)4^{-s}\big).
\]
Summing as before proves the lemma.
\end{proof}

Observe that in \eqref{eq:transfer-one} we have lost a factor
of $k+1$ in removing the restriction on the degree of $G$.
For our purposes $k=O(s)$, as we will see in
Section~\ref{sec:logselect}.

\section{The Construction of a Set of Frequencies}\label{sec:logselect}

Suppose we knew that $\nu$ and $\nu_0$ had precisely the same
mass. How far would this take us? In view of \eqref{eq:restore-identity}
we would still have to estimate $R_s(y)R_s(ty)$ from below on
a set carrying a fixed proportion of the mass of $\nu$.

Recall from Section~\ref{subsec:outline} that a lower bound of
$4^{-s}$ would just cancel the gain we made in averaging. The
object of this section is to construct a set of frequencies on
which we do better by a factor of $\exp(u\sqrt{s})$, for some
$u>0$. For the time being we leave aside the directions close
to $1/2$.

\subsection{The second moment on annuli}\label{sec:bands}
Let us first see how the $B_i$ enter into the estimate of
the quotient $E_{r+1}/D$ in \eqref{eq:stop}.

\begin{lemma}\label{lem:compare}
For $t\in J_+$ and $j\ge1$ we have
\[
       \sum_{i=0}^{j-1} B_i(t)\lesssim E_j(t)
          \lesssim 1+\sum_{i=0}^j B_i(t).
\]
In particular, $D(t)\approx B_\infty(t)$ for almost every $t\in J_+$.
\end{lemma}

\begin{proof}
Write $U=4^j$. By Definition~\ref{def:count},
$F_j=U\mu_{j,t}*\ind_{[0,\ell/U]}$, and so by Plancherel
\[
 E_j=\ell\int_\R |\widehat\mu_{j,t}(y)|^2\sinc^2(\pi\ell y/U)\,dy .
\]
For $i\le j$ we may replace $\widehat\mu_{i,t}$ by
$\widehat\mu_{j,t}$ in the last integral of \eqref{eq:annuli},
up to a constant in the estimate. Indeed, separating the first
$i$ letters gives
\begin{equation}\label{eq:low}
 |\widehat\mu_{j,t}(y)|=|\widehat\mu_{i,t}(y)|
              |\widehat\mu_{j-i,t}(4^{-i}y)|
       \approx|\widehat\mu_{i,t}(y)|,\qquad |y|\le4^i/8 .
\end{equation}
To see this, recall that $\mu_{j-i,t}$ is a probability measure
supported on $[0,\ell]$. For $|u|\le1/8$, the real part of its
Fourier transform at $u$ is bounded below by a positive constant.
The dilates of $\operatorname{supp}\psi$ have bounded overlap and the squared
sinc is bounded below on $|y|\le U/8$. This gives the first
inequality, even if we include $i=j$.

In the other direction, expanding the square in the definition
of $E_j$ gives
\[
 E_j=U\iint\phi\big(U(x-x')/\ell\big)
                    \,d\mu_{j,t}(x)\,d\mu_{j,t}(x').
\]
Recall that $\psi=1$ on $[2a,15a]$. Since
$\phi(z/\ell)\lesssim\sinc^2(2\pi az)$ and the Fourier
transform of the latter function is bounded and supported in
$[-2a,2a]$, Fourier inversion gives
\[
 E_j\lesssim\int_{|y|\le 2aU}|\widehat\mu_{j,t}(y)|^2\,dy
       \lesssim 1+\sum_{i=0}^j B_i(t).
\]
For the last inequality use evenness, the trivial bound on
$[0,2a]$, and cover $[2a,2aU]$ by the intervals on which
$\psi(y/4^i)=1$. Finally, divide by $j$ and let $j$ tend to
infinity. Since $E_j=1+2\sum_{i<j}D_i$, the last assertion follows
from Lemma~\ref{lem:variation} by taking arithmetic means.
\end{proof}

\subsection{Choosing the beginning of the gap}\label{sec:restore}
Fix $0<b<1/2$ and write $J_b=[1/2+b,1]$. In this section the
implicit constants may depend upon $b$. If we could show that
$1/B_\infty$ is integrable on $J_b$, we would still have to
account for $E_{r+1}$ in \eqref{eq:stop}. The directions in
which $B_\infty$ is small might well be those in which $E_{r+1}$
is large. In view of Lemma~\ref{lem:compare} it is natural to
try to estimate $B_i/B_\infty$. However, we are free to start
the gap in \eqref{eq:gap-product} at \emph{any} generation.
In particular we may choose $i$ for which
\[
                 B_i(t)\ge \tfrac12 B^*(t)\ge \tfrac12 B_0.
\]
The following proposition will be applied on a set $E$ of
directions for which we have made the same choice of $i$.
Notice that for the proposition itself it suffices to assume
$B_i\ge B_0/2$.

\begin{proposition}\label{prop:restore}
There exist constants $u,v>0$ such that the following holds
for all sufficiently large integers $s$. Let $i\ge0$ and let
$E\subset J_b$ be a measurable set on which $B_i\ge B_0/2$.
Put $M=\int_E B_i(t)\,dt$. If $M\ge s^4 4^{-s}$, then
\begin{equation}\label{eq:restore}
 \int_E B_{i+s+k}(t)\,dt\ge v4^{-s}\exp(u\sqrt{s})M
                  \qquad\text{for all integers }k\ge0.
\end{equation}
\end{proposition}

Let us first see why we may restrict ourselves to $k\le Ls$,
where $L$ is a sufficiently large fixed integer. In fact, if
$k>Ls$, it follows from \eqref{eq:tailvariation} that the
integral on the left changes by at most $O(\rho^{Ls})$ when
we replace $k$ by $Ls$. Take $L$ so that $\rho^L\le 4^{-2}$.
Then $\rho^{Ls}\le 4^{-2s}=o(4^{-s}M)$, by our assumption on
$M$. Thus it suffices to prove \eqref{eq:restore} for $k\le Ls$
and decrease $v$ if necessary.

Take $\nu$ and $\nu_0$ as in Section~\ref{sec:angular}. Since
$\nu_0(\R^2)=M$, setting $G=1$ in \eqref{eq:transfer} gives
\[
                  \nu(\R^2)=M+O(s4^{-s})=(1+o(1))M.
\]
It remains to put back the $s$ factors in each coordinate in
\eqref{eq:restore-identity}.

We record here an observation which will allow us to work with
the measure $\omega_i(y)\,dy$ for each $t\in E$ separately.
The expansion of $|\widehat\mu_{i,t}|^2$ consists of exponentials
whose frequencies are differences of two left endpoints, and
whose coefficients are non-negative and sum to one. Consequently
\begin{equation}\label{eq:omegadecay}
 |\widehat\omega_i(\xi)|\lesssim
    4^{-i}(|\xi|-\ell_t)^{-2}\qquad (|\xi|>\ell_t).
\end{equation}
Indeed, we need only translate $4^i\widehat\psi(4^i\cdot)$ by
each of these differences and use the decay of $\widehat\psi$.
For $|\xi|\ge2$ the right hand side is $O(B_i|\xi|^{-2})$,
since $B_i\ge B_0/2$. What happens at the first frequency in
the second coordinate? Here we use
\[
                       t-\ell_t=(2t-1)/3\ge2b/3.
\]
Thus, for $\alpha=1,t$, we have
$|\widehat\omega_i(\alpha n)|\lesssim_b B_i/n^2$ for $n\in\Z\setminus\{0\}$.
In particular, for any non-negative trigonometric polynomial
$G$ of period one,
\begin{equation}\label{eq:positive}
        \int_\R G(\alpha y)\omega_i(y)\,dy
                     \lesssim_b B_i\int_0^1 G(x)\,dx .
\end{equation}
This follows on expanding $G$, since each Fourier coefficient
is bounded in absolute value by its constant coefficient.

\subsection{The logarithms of the omitted factors}\label{subsec:paired}
How large should we expect the product in
\eqref{eq:restore-identity} to be? Let $f(x)=\log|2\cos(\pi x)|$.
Taking logarithms in the identity
$|\sin(2\pi x)|=2|\sin(\pi x)\cos(\pi x)|$ and integrating
over a period, we see that $\int_0^1 f(x)\,dx=0$. Now
\begin{equation}\label{eq:truegap}
 R_s(y)R_s(ty)=4^{-s}\exp\left(2\sum_{a=0}^{s-1}
                        (f(4^ay)+f(4^aty))\right).
\end{equation}
At a zero we interpret the right hand side as zero. Thus,
in order to gain the factor $\exp(u\sqrt s)$ in
\eqref{eq:restore}, it would suffice to find a set of
$\nu$-measure comparable to $M$ on which the sum in
\eqref{eq:truegap} is at least $u\sqrt{s}/2$.

There are two difficulties in applying \eqref{eq:transfer}
directly to this sum. To begin with, the Fourier series of $f$
is not absolutely convergent. Even if we truncate this series,
the terms corresponding to the last few values of $a$ will
have frequencies which are too large. We therefore consider
the trigonometric polynomial
\[
                 f_P(x):=\sum_{m=1}^P
                 \frac{(-1)^{m-1}}{m}\cos(2\pi mx)
\]
and let
\[
    Z(y,t):=\sum_{a=0}^{q-1}\big(f_P(4^ay)+f_P(4^aty)\big),
                          \qquad q=s-H .
\]
We take $P$ to be a fixed integral power of $s$ with $s^5=o(P)$
and choose $H=O(\log s)$ so that $sP=o(4^H)$. The first
condition will be used in estimating the remainder in the
Fourier series of $f$. The second allows us to apply
\eqref{eq:transfer} even to $Z^4$, since $4P4^{q-1}=o(4^s)$,
and to separate the frequencies in \eqref{eq:closemode} below.

\begin{lemma}\label{lem:mom}
Uniformly in $i\ge0$ and $t\in J_b$ with $B_i(t)\ge B_0/2$,
for all sufficiently large $s$ we have
\begin{align}
 \left|\int Z \omega_i\,dy\right|&\lesssim B_i, &
 \int Z^2 \omega_i\,dy&\approx s B_i, &
 \int Z^4 \omega_i\,dy&\approx s^2 B_i .\label{eq:moment}
\end{align}
\end{lemma}

\begin{proof}
The first estimate follows immediately from the bound for
$\widehat\omega_i(\alpha n)$ preceding \eqref{eq:positive}.
Indeed the term with indices $a,m$ contributes at most a
constant times $B_i4^{-2a}m^{-3}$ in either coordinate.

For the two remaining moments, write
\[
       S_q(y):=\sum_{a=0}^{q-1}f_P(4^ay)
                 =\sum_{n\ge1}c_n\cos(2\pi ny),
       \qquad Z(y,t)=S_q(y)+S_q(ty).
\]

Then $\sum|c_n|\lesssim s\log s$ and
\begin{equation}\label{eq:coeff}
  c_{4^j}=1-\sum_{\substack{1\le h\le j\\4^h\le P}}4^{-h}
       \in[2/3,1]\quad(0\le j<q),\qquad
  |c_{4^h m}|\le \frac4{3m}\quad(4\nmid m).
\end{equation}
To see the second inequality, write $4^h m$ with $4\nmid m$.
The possible multipliers in $f_P$ are $m,4m,\ldots,4^h m$,
subject to the two cutoffs. Summing their reciprocals gives the
bound. For $0\le j<q$ the multiplier $1$ at frequency $4^j$
occurs with positive sign and all the others have negative sign.

Let us first estimate the fourth moment. One way of doing
so would be to fix $m$ in the definition of $f_P$ and estimate
the $L^4$ norm of the lacunary sum over $a$. On summing in $m$
we would lose a factor of $\sum_{m\le P}1/m$. Notice, however,
that the same frequency can occur for several choices of $m$.
For instance, the term of frequency $4^j$ in
\eqref{eq:coeff} receives a contribution from every
$m=4^h\le P$ with $0\le h\le j$, provided $j<q$.

Let us collect all the frequencies divisible by $4^h$ but
not by $4^{h+1}$. That is, let
\[
 V_h(y):=\sum_{\substack{m\ge1\\4\nmid m}}
             c_{4^h m}\cos(2\pi 4^hmy),
 \qquad U_h:=\sum_{k>h} V_k .
\]
Since $P4^{q-1}<4^s$, only $0\le h<s$ need be considered.
In the following calculation all norms are taken on $[0,1]$.

We claim that $\|V_h\|_4\lesssim1$, independently of $h$
and $P$. Indeed, by \eqref{eq:coeff} the part of the sum for
which $2^l\le m<2^{l+1}$ has $L^\infty$ norm $O(1)$ and,
by orthogonality, $L^2$ norm $O(2^{-l/2})$. Its $L^4$ norm is
therefore $O(2^{-l/4})$, which we may sum over $l\ge0$.

The reason for collecting the terms in this manner becomes
apparent upon expanding $(U_h+V_h)^4$. The term which would
give us trouble is $4U_h^3V_h$. But every frequency
occurring in $U_h^3$ is divisible by $4^{h+1}$, and no frequency
occurring in $V_h$ is divisible by $4^{h+1}$. Thus
$\int_0^1 U_h^3V_h=0$. Writing $A=\|U_h\|_4$ and $B=\|V_h\|_4$
and applying H\"older's inequality to the remaining terms, we have
\begin{align*}
 \|U_h+V_h\|_4^4
 &\le A^4+6A^2B^2+4AB^3+B^4\\
 &\le (A^2+4B^2)^2 .
\end{align*}
Here $4AB^3\le2A^2B^2+2B^4$. Taking square roots and adding the
groups in decreasing order of $h$ gives
\begin{equation}\label{eq:fourth-block}
        \|S_q\|_4^2\le 4\sum_h\|V_h\|_4^2\lesssim s .
\end{equation}
Applying \eqref{eq:positive} to $S_q^4$, first with $\alpha=1$
and then with $\alpha=t$, gives
\[
 \int |Z|^4\omega_i\,dy\lesssim B_i\int_0^1 S_q^4\lesssim s^2B_i.
\]

We turn to the lower bound for the second moment. In view of
\eqref{eq:coeff} it is natural to integrate $S_q(y)$ against
$T_j(y)=\cos(2\pi4^j y)$. We would like to know how much of
this integral can be cancelled by the corresponding term
coming from $S_q(ty)$. To this end write
\[
 I(\xi)=\int_\R\omega_i(y)\cos(2\pi\xi y)\,dy,\qquad
 A_j(\alpha)=\sum_{n\ge1}c_n\big(I(\alpha n-4^j)+I(\alpha n+4^j)\big).
\]
Then $I(0)=B_i$, $|I|\le B_i$ and
\[
                  2\int \omega_i ZT_j\,dy=A_j(1)+A_j(t).
\]
Take $H\le j<q$. By \eqref{eq:omegadecay} and
$\sum|c_n|\lesssim s\log s$, all the terms in either sum for
which the argument of $I$ has absolute value greater than $s$
contribute $O(B_i(\log s)/s)$ in total. Thus for $\alpha=1,t$
we need only consider the $n$ for which
\begin{equation}\label{eq:closemode}
                  c_n\ne0,\qquad |\alpha n-4^j|\le s .
\end{equation}
We claim that there is at most one such $n$ for each choice of
$\alpha$. Indeed, $n=4^am$ for some $m\le P$, whence
\[
                  4^a\ge\frac{4^j-s}P\ge\frac{4^H}{2P}.
\]
Two distinct such integers differ by at least the smaller of
the two powers of four. But \eqref{eq:closemode} confines them
to an interval of length at most $4s$, and $sP=o(4^H)$.

For $\alpha=1$ the term which remains is $c_{4^j}B_i$. For
$\alpha=t$, any $n$ satisfying \eqref{eq:closemode} lies
strictly between $4^j/2$ and $2\cdot4^j$, since
$2t4^j-4^j\ge2b4^j>s$. If $n\ne4^j$, write $n=4^hm$ with
$4\nmid m$. Then $h<j$ and $m>2$. By \eqref{eq:coeff},
\[
                     |c_n|\le 4/9<2/3\le c_{4^j}.
\]
Thus in this case, or if there is no such $n$, we obtain
$\int\omega_i ZT_j\,dy\gtrsim B_i$.

There remains the possibility that $n=4^j$ in \emph{both}
coordinates. Up to an error of $o(B_i)$, we now have
\[
 2\int \omega_i ZT_j\,dy
   =c_{4^j}\int \omega_i(y)\big(1+\cos(2\pi(1-t)4^jy)\big)\,dy .
\]
We certainly have a non-negative integrand. But if the cosine
is close to $-1$, we may have lost almost the whole of the
term we were trying to estimate. In this event the cosine
corresponding to $j+1$ is close to $1$. More precisely,
\[
              \min_{\theta\in\R}\big(2+\cos\theta+\cos4\theta\big)>0,
\]
by periodicity, since the two cosines cannot both equal $-1$.

Let us therefore take the integers $H,\ldots,q-1$ in consecutive
pairs, discarding the last integer if necessary. If at least
one member of a pair falls under the first case we already
have the desired lower bound, since the other contributes
at least $-o(B_i)$. If both fall under the second case, apply
the last inequality with $\theta=2\pi(1-t)4^jy$. In either case
\[
                  \int\omega_i Z(T_j+T_{j+1})\,dy\gtrsim B_i .
\]
There are $\approx s$ pairs. Let $T$ be the sum of all the
corresponding $T_j$. We have proved that
$\int\omega_i ZT\,dy\gtrsim sB_i$. By \eqref{eq:positive}
and orthogonality, $\int \omega_i T^2\,dy\lesssim sB_i$.
Applying Cauchy--Schwarz gives
$\int Z^2\omega_i\,dy\gtrsim s B_i$. Finally, since
\[
 sB_i\lesssim\int Z^2\omega_i\,dy
 \le B_i^{1/2}\left(\int Z^4\omega_i\,dy\right)^{1/2}
 \lesssim sB_i,
\]
we have the two remaining inequalities in \eqref{eq:moment} as well.
\end{proof}

\begin{remark}
At $t=1/2$ the frequency $n=2\cdot4^j$ has coefficient approaching
$-2/3$ as $s\to\infty$ for $H\le j<q$. In fact, away from the
zeros, the duplication formula gives
\[
  \sum_{a=0}^{s-1}\big(f(4^a y)+f(4^a y/2)\big)
    =\log\left|\frac{\sin(\pi4^s y/2)}{\sin(\pi y/2)}\right|.
\]
This is the logarithmic form of the geometric sum in
Remark~\ref{rem:complement}. At $t=1$, on the other hand, the
two sums agree term by term.
\end{remark}

\subsection{Recovering the factors in the gap}
We proved Lemma~\ref{lem:mom} one direction at a time. We now
average in $t$, first to pass from $\nu_0$ to $\nu$ and then to
estimate how much we lose near the zeros of the cosines.

\begin{proof}[Completion of the proof of Proposition~\ref{prop:restore}]
Let $W=Z/\sqrt{s}$. We first integrate \eqref{eq:moment} over
$E$ and replace $\nu_0$ by $\nu$. In applying \eqref{eq:transfer}
to $W^p$, $p=1,2,4$, we regard $y$ and $ty$ as independent
variables. The degree in either variable is at most
$4P4^{q-1}=o(4^s)$ and the sum of the absolute values of the
Fourier coefficients is at most
\[
                \left(\frac{2q}{\sqrt{s}}\sum_{m=1}^P\frac1m\right)^p
                    \lesssim(\sqrt{s}\log s)^p.
\]
Recall that $k\le Ls$. Hence
\[
        \left|\int W^p\,d\nu-\int W^p\,d\nu_0\right|
                 \lesssim s^3(\log s)^4 4^{-s}=o(M).
\]
Here we used $M\ge s^4 4^{-s}$ to absorb the loss of
$s^3(\log s)^4$ in the fourth moment. By Lemma~\ref{lem:mom},
\[
       \left|\int W\,d\nu\right|=o(M),\qquad
       \int W^2\,d\nu\gtrsim M,\qquad \int W^4\,d\nu\lesssim M .
\]

If we only wanted $|W|$ to be large, the last two estimates
would suffice. However, in \eqref{eq:truegap} the sign of $W$
matters. By H\"older's inequality,
\[
 M\lesssim\int W^2\,d\nu
 \le\left(\int |W|\,d\nu\right)^{2/3}
              \left(\int W^4\,d\nu\right)^{1/3}.
\]
Thus $\int |W|\,d\nu\gtrsim M$ and, by the first moment estimate,
the same is true of $\int W_+\,d\nu$. Since $\nu(\R^2)\approx M$,
we may take $u>0$ sufficiently small that
$\int_{\{W>u\}}W\,d\nu\gtrsim M$. Applying Cauchy--Schwarz and
using $\int W^2\,d\nu\lesssim M$ we obtain
\begin{equation}\label{eq:pos}
                           \nu\{W>u\}\gtrsim M .
\end{equation}

It remains to account for two omissions. We have truncated the
Fourier series of $f$ and left out the last $H$ terms in each
coordinate. For both purposes we need to keep away from the
zeros of the cosines. Let $d$ be the least integer such that
$2^d\ge s^2$ and put $n=4^d$. Choose $\epsilon$ so that
\begin{equation}\label{eq:eps}
                n\epsilon=o(1),\qquad s/(P\epsilon)=o(1).
\end{equation}
Such a choice is possible since $n\approx s^4$ and $s^5=o(P)$.
In particular $\log(1/\epsilon)=O(\log s)$.

How much of the set in \eqref{eq:pos} do we lose on requiring
that $|\cos(\pi4^aY)|>2\epsilon$ for $0\le a<s$ and $Y=y,ty$?
Consider the trigonometric polynomial
\[
           G(x)=\frac4{n^2}
                   \left(\sum_{j=1}^n(-1)^j\cos(2\pi jx)\right)^2.
\]
At a half integer the terms of the sum are all one. More generally,
if $|\cos(\pi x)|\le2\epsilon$, then
\[
       |(-e(x))^j-1|\le j|1+e(x)|\le4n\epsilon=o(1).
\]
Thus $G\ge1$ on this set for large $s$. On the other hand,
$\|G\|_{\mathcal A}\le4$ and $\int_0^1G=2/n$ by orthogonality.

Fix $a$ and $Y$. We apply Lemma~\ref{lem:onecoord} to obtain
\begin{equation}\label{eq:zeros}
       \int G(4^aY)\,d\nu
       =\int G(4^aY)R_k(4^sY)\,d\nu_0+O(s^2 4^{-s}).
\end{equation}
By \eqref{eq:positive}, the last integral is at most a constant
times $M$ times the mean of $G(4^a x)R_k(4^s x)$. In order to
estimate this mean, bound each of the first $\min(d,k)$ factors
of $R_k$ by two. Every non-zero frequency of the remaining
product is a multiple of $4^{s+d}$, whereas
\[
                   \deg G(4^a\cdot)\le 2\cdot4^a n<4^{s+d}.
\]
Since the remaining product has mean one, the mean in question
is at most $2^d(2/n)=2^{1-d}$. We chose $2^d\ge s^2$ so that we
can sum \eqref{eq:zeros} over all $2s$ choices of $a$ and $Y$
at a total cost of
\[
                   O(M/s+s^3 4^{-s})=o(M).
\]

Finally, taking real parts in the expansion of $\log(1+e(x))$
and summing the tail by parts, we have
\[
              |f(x)-f_P(x)|\lesssim\frac1{P|\cos(\pi x)|}
\]
away from the zeros. Indeed, the partial sums of $(-e(x))^m$
are bounded by $2/|1+e(x)|$, and the identity for the series
follows by first approaching the unit circle radially. On the
part of $\{W>u\}$ which we have retained, \eqref{eq:eps} therefore
bounds the total error from truncating the series by $o(1)$.
Each of the last $H$ terms in either coordinate is bounded
below by $\log(4\epsilon)$. Consequently
\[
 \sum_{a=0}^{s-1}\big(f(4^ay)+f(4^aty)\big)
       \ge u\sqrt{s}-O\big((\log s)^2\big)\ge\tfrac12u\sqrt{s}.
\]
We have obtained this inequality on a set of $\nu$-measure
$\gtrsim M$. Substituting in \eqref{eq:truegap} and recalling
\eqref{eq:restore-identity} proves \eqref{eq:restore} for $k\le Ls$.
The observation following the statement of the proposition
completes the proof.
\end{proof}

\section{Averaging the lengths of the projections}\label{sec:close}

It remains to integrate \eqref{eq:stop}. For directions bounded
away from $1/2$, Proposition~\ref{prop:restore} will allow us to
estimate the integral of $E_{r+1}/D$ by a constant times $r+1$.
Near $1/2$ we will have to consider separately the intervals
$(1/2+a,1/2+2a]$, with $a$ decreasing dyadically. There are
$O(\log(N+2))$ such intervals to consider and $r$ itself is of
this order.

Why do we not lose \emph{two} logarithms? Writing
$E_{r+1}/D=1/D+2\sum_{j=0}^r D_j/D$, we will see that it is
only the first term which costs us a constant on each interval.
The integral of each of the quotients $D_j/D$ is $O(a)$.

\subsection{Directions away from the interval projection}
Let us return to the question posed in
Section~\ref{subsec:outline}. How large can $B^*(t)$ be in
comparison with $B_\infty(t)$? We will prove somewhat more
than \eqref{eq:outline-ratio}. As before, $0<b<1/2$ is fixed.
We disregard the null set on which the limit fails to exist
or the supremum is infinite, and take the quotient to be
infinite wherever $B_\infty$ vanishes.

\begin{theorem}\label{th:reciprocal}
Put $X=B^*/B_\infty$ on $J_b$. There exist $u,c_b>0$ such
that for every sufficiently large integer $s$,
\[
 \big|\{t\in J_b:X(t)>4^s\exp(-u\sqrt{s}/2)\}\big|
       \lesssim_b s^5 4^{-s}.
\]
Moreover,
\[
       \int_{J_b} X\exp\!\big(c_b\sqrt{\log(2+X)}\big)\,dt<\infty.
\]
In particular $\int_{J_b}X\log^p(2+X)\,dt<\infty$ for every fixed $p\ge0$.
\end{theorem}
\begin{proof}
Let $u,v$ be as in Proposition~\ref{prop:restore} and take
$L$ as in its proof, so that $\rho^L\le4^{-2}$. Put $T_s=4^s\exp(-u\sqrt{s}/2)$
and let $\mathcal E=\{t\in J_b:X>T_s\}$. We may ignore the null
set where \eqref{eq:fast} does not give convergence or $B^*$ is infinite.

For each $t\in\mathcal E$ there is an $i$ for which
$B_i(t)\ge B^*(t)/2$. There is, of course, no reason for the
same $i$ to work for every $t$. How many choices of $i$ do we
have to consider? If $T_s\ge4$, then $B_\infty(t)\le B^*(t)/4$,
so that $|B_i(t)-B_\infty(t)|\ge B_0/4$. Thus by
\eqref{eq:tailvariation} the measure of the set of $t\in\mathcal E$ for
which we can take $i>Ls$ is at most
\[
 \frac4{B_0}\int_{J_+}\sup_{i>Ls}|B_i-B_\infty|\,dt
                         \lesssim\rho^{Ls}\le4^{-2s}.
\]

Fix one of the remaining integers $0\le i\le Ls$ and let
$E=\mathcal E\cap\{B_i\ge B^*/2\}$. Suppose that
$M=\int_E B_i(t)\,dt\ge s^4 4^{-s}$. We may now apply
Proposition~\ref{prop:restore} and let $k$ tend to infinity in
\eqref{eq:restore}. By the $L^1$ convergence of the $B_j$ and
the definition of $E$, we have
\[
 v4^{-s}\exp(u\sqrt{s})M\le\int_E B_\infty\,dt
 \le 2T_s^{-1}M ,
\]
which would imply $v\exp(u\sqrt{s}/2)\le2$. Consequently, for
$s$ sufficiently large, $M<s^4 4^{-s}$. Since $B_i\ge B_0/2$
on $E$, we have $|E|\le2s^4 4^{-s}/B_0$. Summing over the
at most $Ls+1$ choices of $i$ gives the
first assertion. In particular, $B_\infty>0$ almost everywhere
on $J_b$.

For large $s$, the thresholds $T_s$ increase to infinity and
$\log(2+T_{s+1})\le4s$. With $c_b=u/8$, we have
\begin{align*}
 \int_{\{T_s<X\le T_{s+1}\}}
          X\exp\!\big(c_b\sqrt{\log(2+X)}\big)\,dt
 &\lesssim_b T_{s+1}\exp(2c_b\sqrt{s})s^5 4^{-s}\\
 &\lesssim_b s^5\exp(-u\sqrt{s}/4).
\end{align*}
The sum converges. The contribution from bounded $X$ is finite
since $J_b$ has finite length. Every fixed power of $\log(2+X)$
is absorbed by the exponential.
\end{proof}

\subsection{Directions near the interval projection}\label{sec:near}
In the proof of Lemma~\ref{lem:mom} we used the fact that
$t\ge1/2+b$ to exclude the frequency $2\cdot4^j$ in
\eqref{eq:closemode}. At $t=1/2$ this is precisely the frequency
which cancels $4^j$. Let us go back to the two middle squares
in Figure~\ref{fig:two}. By \eqref{eq:first}, their projections
overlap in an interval of length $\ell D_0$, where
\[
                   D_0=\frac{t-1/2}{1+t}.
\]
In particular, on $I_a:=(1/2+a,1/2+2a]$ we have $D_0\approx a$.
If each $D_j$, including its limit, were comparable to $a$ on
$I_a$, then $E_{r+1}/D$ would be of order $1/a+r+1$. We show
that this argument gives the correct upper bound after averaging.

\begin{lemma}\label{lem:near}
There is a $b>0$ such that $D>0$ almost everywhere on
$(1/2,1/2+b]$ and
\[
              \int_{I_a}\frac{E_{r+1}}{D}\,dt\lesssim 1+(r+1)a
                  \qquad (0<2a\le b,\ r\ge0).
\]
\end{lemma}

\begin{proof}
Let us dilate the projected initial square to $[0,1]$, and
write $u_j(x)=F_{j,t}(\ell_t x)$ and
$g_j(x)=\int_\R u_j(y)u_j(y+x)\,dy$. Then $g_j(0)=E_j$ and
$g_0(x)=\phi(x)=(1-|x|)_+$. The four digits in this normalization
are
\[
           \mathcal D=(0,1+z,2-z,3),\qquad
                        z=\frac{2t-1}{1+t}=2D_0 .
\]
We count the digits with multiplicity. Since
$u_{j+1}(x)=\sum_{c\in\mathcal D} u_j(4x-c)$, we obtain
\[
 g_{j+1}=\mathcal T g_j,\qquad
 \mathcal T g(x)=\tfrac14\sum_{c,c'\in\mathcal D}g(4x-c+c').
\]
At the origin the four diagonal terms give $E_j$. Of the
remaining terms only the two middle digits, in either order,
can contribute. Thus $4D_j=g_j(1-2z)$.

When $z=0$ the projected intervals partition $[0,1]$ at
every generation, up to endpoints, so $\mathcal T\phi=\phi$.
How much does $\mathcal T\phi$ change when $t\in I_a$?
For $|x|\ge3/4$ only the two extreme digits can contribute
and their difference has not changed. For $|x|<3/4$ we have
$\phi(x)\ge1/4$ and the Lipschitz estimate gives an error of
$O(a)$. Consequently $(1-Ca)\phi\le\mathcal T\phi\le(1+Ca)\phi$.
Iterating and evaluating at $1-2z$, where $\phi(1-2z)=4D_0$,
gives, upon increasing $C$ and taking $a$ sufficiently small,
\begin{equation}\label{eq:tentbounds}
             e^{-Cak}D_0\le D_k\le e^{Cak}D_0 .
\end{equation}

Suppose we wish to estimate $D_j/D_m$ for $m\ge j$. If
$m\le 1/a$, \eqref{eq:tentbounds} gives $D_j/D_m\lesssim1$.
For $j>1/a$ we can of course start with $D_j/D_j=1$.
It remains to estimate the successive differences of these
quotients. For $k\ge j$ and
$k+1>1/a$, \eqref{eq:tentbounds} gives
\begin{align*}
 \left|\frac{D_j}{D_{k+1}}-\frac{D_j}{D_k}\right|
    &=\frac{D_j|D_{k+1}-D_k|}{D_kD_{k+1}}\\
    &\lesssim \frac{e^{3Ca(k+1)}}a |D_{k+1}-D_k|\\
    &\le a(k+1)^2\beta^{k+1}|D_{k+1}-D_k| ,
\end{align*}
where $\beta$ is as in \eqref{eq:var} and we have chosen $b$
small enough that $e^{3Cb}\le\beta$. It follows by summation
that
\[
               \frac{D_j(t)}{D_m(t)}\lesssim 1+aV(t)
                         \qquad (t\in I_a,\ 0\le j\le m).
\]
Take $j=0$ and let $m$ tend to infinity. Since $D_0>0$ and
$V\in L^1(J_+)$, we obtain $D>0$ almost everywhere on $I_a$.
Taking dyadic values of $a$ gives the first assertion.

Letting $m$ tend to infinity for each $j$ and recalling that
$D_0\approx a$, we obtain
\[
             \frac{E_{r+1}}D
             =\frac1D+2\sum_{j=0}^r\frac{D_j}D
             \lesssim (1/a+r+1)(1+aV).
\]
The integral of the last factor over $I_a$ is $O(a)$, proving
the lemma.
\end{proof}

\subsection{Conclusion of the proof}
When can we stop summing over the intervals $I_a$ of Lemma~\ref{lem:near}?
Since $L_N\le1$, an interval of length $1/N$ contributes at most
one to $N\int_{J_+} L_N(t)\,dt$.

\begin{proof}[Proof of Proposition~\ref{prop:chart}]
Fix $b$ as in Lemma~\ref{lem:near} and $r$ as in
Proposition~\ref{prop:stop}. On $J_b$ Lemma~\ref{lem:compare} and
Theorem~\ref{th:reciprocal} imply $D>0$ almost everywhere and
\[
 \int_{J_b}\frac{E_{r+1}}{D}\,dt
 \lesssim (r+2)\int_{J_b}\frac{B^*}{B_\infty}\,dt\lesssim_b r+2.
\]
On $[1/2,1/2+b]$ take $a_j=b2^{-j}$ for
$1\le j\le h:=\lceil\log_2 N\rceil$. The intervals $I_{a_j}$ are
pairwise disjoint. By Lemma~\ref{lem:near},
\[
 \sum_{j=1}^h\int_{I_{a_j}}\frac{E_{r+1}}D\,dt
    \lesssim\sum_{j=1}^h\big(1+(r+1)a_j\big)
    \le h+(r+1)b.
\]
The uncovered interval has length at most $b/N$. On this interval
use $L_N\le1$ and on the remaining intervals integrate
\eqref{eq:stop}. Since $\int_{J_+}Z_N\,dt\lesssim1$, we obtain
\[
       N\int_{J_+}L_N(t)\,dt\lesssim 1+h+r\lesssim\log(N+2),
\]
which proves \eqref{eq:chartaverage} and completes the proof of
Theorem~\ref{th:log}.
\end{proof}

\section{An Angular Estimate Independent of the Number of Factors}\label{sec:uniform}

In the proof of Lemma~\ref{lem:transfer} we paid $O(4^{-s})$
for each of the $k$ pairs of factors. Could
we have let $k$ tend to infinity with $s$ fixed? For a smooth
cutoff one can indeed obtain an estimate independent of $k$.
Since \eqref{eq:tailvariation} allowed us to take $k=O(s)$ in
the proof of Theorem~\ref{th:log}, we have postponed the proof
until now. We give it in the somewhat greater generality suggested
by the considerations in the \hyperref[sec:diary]{Collaboration Diary}.

\subsection{A modification of the Riesz product}\label{subsec:modification}
Let us return to the product in \eqref{eq:prefixproduct}.
One of the advantages of working with $R_k$ in Salem's argument
is that all its Fourier coefficients are non-negative, and its
constant coefficient is one. On the other hand, $R_k(0)=2^k$.
How much freedom do we have to decrease the value of the
product at the origin while preserving these two properties?
For earlier treatments of the contribution of the origin see
Nazarov, Peres and Volberg \cite{NPV2010},
Bond and Volberg \cite{BV2012},
Bond, {\L}aba and Volberg \cite{BLV2014}
and Marshall \cite{MARSHALL2026b}.

For each $0\le b\le 1$, let
\[
            w_b(x):=1+(1-b)\cos(2\pi x).
\]
Thus $w_b(0)=2-b$, whereas the constant Fourier coefficient is
still one. Both $w_b$ and its Fourier coefficients are non-negative.

\begin{lemma}\label{lem:interval}
Suppose that $P(x)=\prod_{i\ge0}w_{b_i}(4^ix)$, where $0\le b_i\le1$
and $b_i=1$ for all sufficiently large $i$. Then $\int_0^1P(x)\,dx=1$,
and for any interval $I$ of length $\delta\le1$,
\[
                       \int_I P(x)\,dx\le2\sqrt\delta.
\]
Moreover, the image of $P(x)\,dx$ on $\R/\Z$ under $x\mapsto 4^hx$,
$h\in\mathbb N\cup\{0\}$, has density $\prod_{i\ge h}w_{b_i}(4^{i-h}x)$.
\end{lemma}
\begin{proof}
For $h=1$, the last assertion follows by making a change of variables
on each of the four intervals of length $1/4$ comprising $[0,1]$, and
observing that
\[
              \frac14\sum_{i=0}^3 w_b((x+i)/4)=1.
\]
Iterating this calculation proves the assertion for arbitrary $h$,
and hence also the first assertion. Finally, if $4^{-h-1}<\delta\le
4^{-h}$, we bound the first $h$ factors by $2^h$ and integrate the
remaining product over a period of length $4^{-h}$. This gives the
upper bound $2^h4^{-h}\le2\sqrt\delta$.
\end{proof}

We call $w_0$ the canonical factor.

\begin{remark}\label{rem:complement}
There is a geometric interpretation of the passage from $w_0$ to
$w_b$. Let us return to the direction $t=1/2$ in
Example~\ref{ex:two}. As observed by Bateman and Volberg
\cite{BV2010a}, the projection in this direction allows us to recover the
word indexing each square. Indeed, on multiplying the projected
digit by two we obtain the bijection
\[
       (\epsilon,\eta)\longmapsto 2\epsilon+\eta
       \quad\hbox{from }\{0,1\}^2\hbox{ onto }\{0,1,2,3\}.
\]
Fix $d\ge1$, put $\Lambda=\{0,\ldots,d-1\}$ and, for $H\subseteq\Lambda$,
let
\[
 A_H:=\left\{\sum_{j\in H}\epsilon_j4^j:
                          \epsilon_j\in\{0,1\}\right\},
 \qquad A_\varnothing=\{0\}.
\]
In particular, $4^d$ times the set of left endpoints at generation
$d$ in the construction of $C_d$ is $A_\Lambda$. The bijection
above, applied at each position, gives
\[
              A_\Lambda\oplus 2A_\Lambda=\{0,\ldots,4^d-1\},
\]
where $\oplus$ indicates that each sum has a unique representation.
Thus the two sets form a complementing pair modulo $4^d$ in the
terminology of Lagarias and Wang \cite{LW1996}.
Here we even have equality as sets of integers. For complementing
pairs on a finite interval see Long \cite{LONG1967}.

Let us write out the corresponding polynomial identity, as in the
passage from tilings to polynomials in the work of {\L}aba and Zhai
\cite{LZ2010}.
If $M_H(X):=\sum_{u\in A_H}X^u$, then
\[
 M_H(X)=\prod_{j\in H}(1+X^{4^j}),\qquad
 M_\Lambda(X)M_\Lambda(X^2)=\sum_{u=0}^{4^d-1}X^u.
\]
Since $|1+e(x)|^2=2w_0(x)$, it follows that
\[
 R_d(x)R_d(2x)=\frac1{4^d}
                  \left|\sum_{u=0}^{4^d-1}e(ux)\right|^2.
\]
Suppose now that we keep only the positions belonging to $H$.
Writing $H^c=\Lambda\setminus H$, we have
\[
 A_H\oplus\big(A_{H^c}\oplus 2A_\Lambda\big)=\{0,\ldots,4^d-1\}.
\]
This is the finite version of grouping the summands of an additive
system. See de Bruijn \cite{DEBRUIJN1956} and Nathanson
\cite{NATHANSON2014}.

To obtain intermediate coefficients, we average over choices of
the retained positions. Given $0\le b_j\le1$, include $j$ in $H$
with probability $1-b_j$, independently for each $j\in\Lambda$.
For each choice of $H$,
\[
 \frac{1}{\#A_H}\left|\sum_{u\in A_H}e(ux)\right|^2
       =\prod_{j\in H}\frac{|1+e(4^jx)|^2}{2}
       =\prod_{j\in H}w_0(4^jx).
\]
Taking expectations and using independence, we obtain
\begin{align*}
 \E_H\frac{1}{\#A_H}\left|\sum_{u\in A_H}e(ux)\right|^2
   &=\prod_{j\in\Lambda}\big(b_j+(1-b_j)w_0(4^jx)\big)\\
   &=\prod_{j\in\Lambda}w_{b_j}(4^jx).
\end{align*}
For instance, to obtain $P_{i,s,k}$ take $d=i+s+k$ and omit
exactly the positions $i,\ldots,i+s-1$. More generally let
$P(x)=\prod_{j\in\Lambda}w_{b_j}(4^jx)$.

Taking two independent copies $H,H'$ of this random set gives
\[
 P(x)P(tx)=\E_{H,H'}\frac{1}{\#A_H\,\#A_{H'}}
 \left|\sum_{u\in A_H}\sum_{v\in A_{H'}}e\big((u+tv)x\big)\right|^2.
\]
This identity holds for every $t$, even if several pairs $(u,v)$
give the same value of $u+tv$. At $t=1/2$, the map
$(u,v)\mapsto 2u+v$ is injective. Moreover, the retained digits
and the omitted digits give a complementing pair,
\[
 (2A_H\oplus A_{H'})\oplus(2A_{H^c}\oplus A_{(H')^c})
                  =\{0,\ldots,4^d-1\}.
\]
At $t=1/2$ even the product of the two full blocks can therefore
be written as a single squared geometric sum. We encountered the
same cancellation in taking logarithms in
Section~\ref{sec:logselect}.
\end{remark}

\subsection{The Fourier coefficients of the Riesz products}
The sum of the Fourier coefficients of $R_k$ is $2^k$. How
large can the sum be if we restrict the frequencies to a given
interval? For convenience, we consider the slightly more general
class of products
\begin{equation}\label{eq:gap}
 P(x):=\prod_{j\ge0}\big(1+r_j\cos(2\pi S4^jx)\big),
 \qquad S=4^\tau,\quad \tau\in\Z_{\ge0},\quad 0\le r_j\le1,
\end{equation}
where $r_j=0$ for all sufficiently large $j$. We write
$P(x)=\sum_n c_P(n)e(Snx)$. We remark that an integer $n$ has at most
one finite representation of the form
\[
 n=\sum_j\epsilon_j4^j,\qquad \epsilon_j\in\{-1,0,1\}.
\]
Indeed, if two such representations differed, the contribution of the
largest digit at which they differed would exceed that of all the
preceding digits combined, since $2\sum_{j<l}4^j<4^l$. Hence,
$c_P(n)=\prod_{\epsilon_j\ne0}(r_j/2)$ whenever $n$ has such a
representation, and $c_P(n)=0$ otherwise. In particular, $P$ is
non-negative, $1$-periodic and has mean one.

For any interval $I$ of length $U\ge1$, we have
\begin{equation}\label{eq:digitcounts}
 \sum_{n\in I}c_P(n)\lesssim U^{1/2},\qquad
 \sum_{n\in I}c_P(n)^2\lesssim U^\gamma,\qquad
 \gamma:=\log_4(3/2)<1/3.
\end{equation}
To see this, we choose $l$ so that $4^l\approx U$. Since
$|\sum_{j<l}\epsilon_j4^j|\le4^l/3$, there are only $O(1)$ possible
values of the multiple of $4^l$ contributed by the remaining digits.
For each of these choices, summing over the first $l$ digits gives at
most $\prod_{j<l}(1+r_j)\le2^l$ and
$\prod_{j<l}(1+r_j^2/2)\le(3/2)^l$, respectively.

For the canonical product we can read off the factor $3/2$
from the digit sets of Remark~\ref{rem:complement}. Let
$\Lambda=\{0,\ldots,l-1\}$ and $A=A_\Lambda$. Since
$R_l(x)=2^{-l}|\sum_{u\in A}e(ux)|^2$, we have
\[
 \int_0^1 R_l(x)^2\,dx
   =4^{-l}\#\{(u,v,u',v')\in A^4:u+v=u'+v'\}
   =4^{-l}6^l.
\]
Indeed, there are no carries in adding two such base-four integers.
At each position the sums $0,1,2$ occur with multiplicities $1,2,1$,
respectively, giving $1^2+2^2+1^2=6$ choices. This is the additive
energy calculation for the binary cube in Kane and Tao
\cite{KT2017}.

As in Section~\ref{sec:angular}, we include an exponential factor
in the statement of the estimate.

\begin{proposition}\label{prop:mix}
Suppose $P_1,P_2$ are as in \eqref{eq:gap}, with common $S$, and let
$a,b\in\R$ with $|b|\le S/3$. For a smooth function $h(t,x)$ supported
in a fixed compact rectangle in $(0,\infty)^2$, let
\begin{align*}
 F(t)&:=\int h(t,x)e((a+bt)x)P_1(x)P_2(tx)\,dx,\\
 F_0(t)&:=\int h(t,x)e((a+bt)x)P_1(x)\,dx.
\end{align*}
Then
\begin{equation}\label{eq:transverse-sharp-gap}
 \|F-F_0\|_{L^1(dt)}\lesssim \frac{\log(2+S)}{S}.
\end{equation}
The implicit constant depends only on the rectangle and finitely many
derivative bounds for $h$. In particular, it is independent of $a,b$
and the number of factors in either product.
\end{proposition}

\subsection{The contribution of a single factor}
Let us see what happens when we introduce the factors of $P_2$ one
at a time, beginning with the lowest frequency. Writing $r_p$ for the
coefficient of $\cos(2\pi S4^py)$ in the $p$th factor of $P_2$, we let
\[
 D_W(y):=r_p\cos(2\pi Wy)
       \prod_{i<p}\big(1+r_i\cos(2\pi S4^iy)\big),\qquad W=S4^p.
\]
By telescoping, $P_2-1=\sum_W D_W$, where $W$ runs through
$S,4S,16S,\ldots$. Thus $F-F_0=\sum_W F_W$, where
\[
 F_W(t):=\int h(t,x)e((a+bt)x)P_1(x)D_W(tx)\,dx.
\]
Subtracting the preceding product removes all the low frequencies,
even after multiplication by $e(by)$. Indeed, writing
$D_W(y)=\sum_m c_W(m)e(Smy)$, we have
\begin{equation}\label{eq:angular-band}
 \frac W3\le |b+Sm|\le\frac{5W}3\qquad(c_W(m)\ne0),
\end{equation}
since the sum of the frequencies preceding $W$ is less than $W/3$
and $|b|\le S/3$.

We first claim that $\|F_W\|_1\lesssim S^{-1}$. To see this, we expand
both products and fix $v:=b+Sm$ as in \eqref{eq:angular-band}. Writing
$c_1(n):=c_{P_1}(n)$, two integrations by parts in $x$ give, for a fixed
interval $J'$ containing the support of $h$ in the $t$ variable,
\begin{align*}
 \int_\R\left|\int h(t,x)e((a+vt)x)P_1(x)\,dx\right|dt
 &\lesssim\sum_n c_1(n)\int_{J'}(1+|a+Sn+vt|)^{-2}\,dt\\
 &=\frac1{|v|}\int_\R\frac{1}{(1+|u|)^2}
       \sum_{n:\,a+Sn\in u-vJ'}c_1(n)\,du\\
 &\lesssim\frac1W\left(\frac WS\right)^{1/2}.
\end{align*}
Here we have applied \eqref{eq:digitcounts} on an interval of length
$O(W/S)$. The sum of the coefficients $c_W(m)$ is at most
$2^p=(W/S)^{1/2}$, giving the claim.

The difficulty is that we have obtained the \emph{same}
estimate for every $W$. For instance, taking $P_2(y)=R_k(Sy)$
and summing, we obtain $O(k/S)$. To obtain a bound independent
of $k$ we will take advantage of the cancellation between
the terms we have just estimated separately.

\begin{lemma}\label{lem:tail}
With the above notation, we have
\[
 \|F_W\|_1\lesssim W^{-\delta},\qquad \delta:=(1-3\gamma)/4>0.
\]
\end{lemma}

\begin{proof}[Proof of Proposition~\ref{prop:mix} assuming Lemma~\ref{lem:tail}]
The two bounds agree at $W=S^{1/\delta}$. There are only
$O(\log(2+S))$ powers of four between $S$ and $S^{1/\delta}$,
and beyond this point Lemma~\ref{lem:tail} gives a geometric sum.
Thus
\[
 \|F-F_0\|_1\lesssim
 \sum_{W\le S^{1/\delta}}\frac1S+
 \sum_{W>S^{1/\delta}}W^{-\delta}
 \lesssim\frac{\log(2+S)}S.\qedhere
\]
\end{proof}

\subsection{Taking the Fourier transform in the slope variable}
In estimating $\|F_W\|_1$ we integrated in $t$ separately for
each $m$. Let us now keep these terms together and see where
the Fourier transform of $F_W$ can be large.

\begin{proof}[Proof of Lemma~\ref{lem:tail}]
By making the change of variables $y=tx$, we see that $F_W(t)\,dt$
is the image under $(x,y)\mapsto y/x$ of the measure
\[
 H(x,y)e(ax+by)P_1(x)D_W(y)\,dx\,dy,\qquad H(x,y):=x^{-1}h(y/x,x).
\]
We may assume that $W$ is sufficiently large, by the first estimate
for $\|F_W\|_1$.

For fixed $x$ in the support of the amplitude, the exponential
$e((b+Sm)tx)$ has frequency $(b+Sm)x$ in $t$, of absolute value
comparable to $W$ by \eqref{eq:angular-band}. At these frequencies
the error in the phase upon linearizing $y/x$ on a square of side
length $V^{-1}$ is $O(W/V^2)$. We take $l=\lfloor(\log_4 W)/2\rfloor$ and $V:=4^l\approx\sqrt W$ so
that this error is bounded and the subdivision agrees with the
scales in the products. We write
\[
 P_1(x)=B_1(x)T_1(Vx),\qquad D_W(y)=B_2(y)T_2(Vy),
\]
where $B_1$ and $B_2$ contain the factors of frequencies less than
$V$. Thus $T_1$ and $T_2$ are $1$-periodic. The last factor of
$T_2(v)$ is $r_p\cos(2\pi(W/V)v)$, without the constant term.
In particular, the Fourier coefficients
$d_\alpha(n)$ of $T_\alpha$, $\alpha=1,2$, are non-negative and
satisfy \eqref{eq:digitcounts}. Indeed, inserting the missing constant
term can only increase the coefficients. By the same argument as in
\eqref{eq:angular-band}, we have
\begin{equation}\label{eq:angular-band-scaled}
 |n+b/V|\approx W/V\approx V\quad(d_2(n)\ne0),\qquad
 \sum_n d_2(n)\lesssim V^{1/2}.
\end{equation}

\smallskip\noindent\emph{The contribution of the factors below $V$.}
We introduce a smooth partition of unity in each variable using integer
translates of a non-negative function supported on $[-2,2]$ in the
rescaled coordinates
\[
 u:=Vx-i,\qquad v:=Vy-j,\qquad x_i:=i/V,\qquad y_j:=j/V.
\]
We consider only those squares meeting the support of $H$, so that
their centres lie in a fixed compact subset of the positive quadrant.

We claim that we can choose $p_i$ so that $B_1(x_i+u/V)$ and its first
two derivatives with respect to $u$ are $O(Vp_i)$ on $|u|\le2$, where
\begin{equation}\label{eq:angular-local-mass}
 \sum_i p_i\lesssim1,\qquad \sum_i p_i^2\lesssim V^{-1+\gamma}.
\end{equation}
Indeed, let $f(u):=1+r\cos(2\pi d(x_i+u/V))$ be any one of the factors
of $B_1(x_i+u/V)$. By the mean value theorem, for every
$x\in[x_i,x_i+1/V]$ we have
\[
 |f(u)|+|f'(u)|+\tfrac12|f''(u)|
 \le 1+r\cos(2\pi d x)+C d/V.
\]
The expression on the left is submultiplicative by the product rule.
On multiplying the right-hand sides and factoring out
$\prod_{d<V}(1+Cd/V)$, we are left with a Riesz product
$\widetilde B_1$ in which each $r$ has been replaced by
$r/(1+Cd/V)$. Since the $d$ run over powers of four, the factor we
have taken out is bounded by an absolute constant. Averaging over
$x\in[x_i,x_i+1/V]$ now gives the desired derivative bounds with
\[
 p_i:=\int_{x_i}^{x_i+1/V}\widetilde B_1(x)\,dx.
\]
In particular, \eqref{eq:angular-local-mass} follows from the mean-one
property, the Cauchy--Schwarz inequality and the fact that
$\int_0^1\widetilde B_1^2\le(3/2)^l=V^\gamma$. We define $q_j$ analogously
for $B_2$.

\smallskip\noindent\emph{The contribution of the remaining factors.}
On a single square we divide the measure by $p_iq_j$ and obtain,
up to a constant of modulus one,
\[
 e((au+bv)/V)T_1(u)T_2(v)H_{ij}(u,v)\,du\,dv.
\]
Here we have used the periodicity of $T_1$ and $T_2$. The Jacobian
$V^{-2}$ cancels the two factors of $V$ in our derivative estimates
above. Consequently, $H_{ij}$ is supported on $[-2,2]^2$ and
$\partial_u^r\partial_v^{r'}H_{ij}$ is uniformly bounded for
$0\le r,r'\le2$.

Writing $s_{ij}:=y_j/x_i$, let $\rho_{ij}$ denote the density of
the image of this measure under the mapping
\[
 (u,v)\mapsto V(t-s_{ij})=\frac{v-s_{ij}u}{x_i+u/V}.
\]
For each fixed $u$ this is an affine change of variable in $v$
with derivative bounded above and bounded away from zero. In
particular, the density exists. We will show that for each $i$,
\begin{equation}\label{eq:angular-H-sum}
                 \sum_j\|\rho_{ij}\|_2^2\lesssim V^{2\gamma}.
\end{equation}
To see why this suffices, observe that each $\rho_{ij}$ is supported
in a fixed bounded interval and that rescaling the slope variable
preserves the $L^1$ norm of the density. Hence, by Cauchy--Schwarz and
\eqref{eq:angular-local-mass}, we would have
\begin{align*}
 \|F_W\|_1&\le\sum_i p_i\sum_j q_j\|\rho_{ij}\|_1\\
 &\lesssim\sum_i p_i\left(\sum_j q_j^2\right)^{1/2}
                   \left(\sum_j\|\rho_{ij}\|_2^2\right)^{1/2}\\
 &\lesssim V^{(3\gamma-1)/2}\lesssim W^{-\delta}.
\end{align*}

It remains to prove \eqref{eq:angular-H-sum}. By definition,
\[
 \widehat\rho_{ij}(\eta)=
 \iint H_{ij}(u,v)T_1(u)T_2(v)
 e\left(\frac{au+bv}{V}-\eta\frac{v-s_{ij}u}{x_i+u/V}\right)\,du\,dv.
\]
Suppose first that $|\eta|$ lies outside $[cV,CV]$, where $c$ is
sufficiently small and $C$ sufficiently large. Expanding only $T_2(v)$,
we see from \eqref{eq:angular-band-scaled} that the coefficient of
$v$ in each resulting phase satisfies
\[
 \left|n+\frac bV-\frac{\eta}{x_i+u/V}\right|\gtrsim V+|\eta|.
\]
Integrating by parts twice in $v$ and using the fact that $T_1$ is
non-negative and has mean one, we obtain
\[
 |\widehat\rho_{ij}(\eta)|\lesssim V^{1/2}(V+|\eta|)^{-2}.
\]
The integral of the square of this bound is $O(V^{-2})$, and there
are only $O(V)$ choices of $j$.

Now suppose that $cV\le|\eta|\le CV$. We write
\[
 \frac{v-s_{ij}u}{x_i+u/V}=\frac{v-s_{ij}u}{x_i}+O(V^{-1}),
\]
where the error satisfies the same estimate upon taking any fixed
number of derivatives. Since $|\eta|\lesssim V$, we can absorb the
exponential corresponding to the error into $H_{ij}$ without affecting
the uniformity of our derivative bounds. Let
\[
 \beta_\alpha(w):=\sum_n d_\alpha(n)(1+|n-w|)^{-2}.
\]
Expanding both $T_1$ and $T_2$ and integrating by parts up to twice
in each variable, we have
\[
 |\widehat\rho_{ij}(\eta)|\lesssim
 \beta_1(-s_{ij}z-a/V)\,\beta_2(z-b/V),\qquad z:=\eta/x_i.
\]
For any interval $I$ of length $O(V)$, the Cauchy--Schwarz inequality
and \eqref{eq:digitcounts} give
\begin{equation}\label{eq:angular-envelope}
 \sum_{r\in I\cap\Z}\sup_{[r,r+1]}\beta_\alpha^2
 \lesssim \sum_{k\in\Z}\frac{\sum_{r\in I\cap\Z}d_\alpha(r+k)^2}{(1+|k|)^2}
 \lesssim V^\gamma.
\end{equation}

Fix $i$ and $\eta$ in the range under consideration. As $j$ varies,
$z=\eta/x_i$ stays fixed, so the second factor $\beta_2(z-b/V)$
is independent of $j$. In the first factor, increasing $j$ by one
changes the argument by $-z/(Vx_i)$. Thus the points
$-s_{ij}z-a/V$ lie in an interval of length $O(V)$ and are
separated by at least $|z|/(Vx_i)\gtrsim1$. By
\eqref{eq:angular-envelope} we have
\[
 \sum_j\beta_1(-s_{ij}z-a/V)^2\lesssim V^\gamma.
\]
Applying \eqref{eq:angular-envelope} a second time, we obtain
\[
 \sum_j\int_{cV\le|\eta|\le CV}|\widehat\rho_{ij}(\eta)|^2\,d\eta
 \lesssim V^\gamma\int_{|z|\lesssim V}\beta_2(z-b/V)^2\,dz
 \lesssim V^{2\gamma}.
\]
Combining the two ranges of $\eta$ and applying Plancherel's
identity gives \eqref{eq:angular-H-sum}, completing the proof.
\end{proof}

\subsection{Two applications of the angular estimate}
Let us return to the two comparisons of Section~\ref{sec:angular},
beginning this time with the one involving a single coordinate.
For a $1$-periodic function $G$ with absolutely convergent Fourier
series, let $\|G\|_{\mathcal A}:=\sum_n|\widehat G(n)|$. Every
$1$-periodic Lipschitz function belongs to this Wiener algebra.
Indeed, by Cauchy--Schwarz and Plancherel applied to the weak
derivative of $G$, we have
\[
 \|G\|_{\mathcal A}\le\|G\|_\infty+
 \left(\sum_{n\ne0}n^{-2}\right)^{1/2}
 \left(\sum_{n\ne0}n^2|\widehat G(n)|^2\right)^{1/2}
 \lesssim\|G\|_\infty+\operatorname{Lip}(G).
\]
Moreover, $\|G(4^i\cdot)\|_{\mathcal A}=\|G\|_{\mathcal A}$ for every
integer $i\ge0$, since we have simply multiplied each frequency by $4^i$.

Since Proposition~\ref{prop:mix} is uniform in $a$, we may take
$b=0$ and apply the estimate to each term in the Fourier expansion
of $G(x)$. We obtain
\begin{equation}\label{eq:angular-wiener}
 \left\|\int h(t,x)G(x)P_1(x)\big(P_2(tx)-1\big)\,dx\right\|_{L^1(dt)}
 \lesssim \frac{\log(2+S)}{S}\|G\|_{\mathcal A}.
\end{equation}
The absolute convergence of the series justifies summing under the
integral. Indeed, the substitution $y=tx$ and periodicity give
$\iint |h(t,x)|P_1(x)(P_2(tx)+1)\,dx\,dt\lesssim1$.
To test in the other coordinate, we make the change of variables
$y=tx$ and use the reciprocal slope $1/t$. All
Jacobians are smooth and bounded on the fixed compact chart. If our
original weight is independent of $t$, we first insert a smooth cutoff
which is identically one on our interval of slopes. In particular,
we may now restrict the $L^1$ estimates to any measurable subset of
this interval.

For our second application, suppose that $J=[1/4,1]$ and
$|a|,|b|\le S/3$. Upon expanding $P_1$ in $F_0$, we see that
$|Sn+a+bt|\ge S|n|/3$ whenever $n\ne0$ and $t\in J$. Thus, integrating
by parts twice in $x$, the total contribution of these terms is
$O(S^{-2})$. It follows from \eqref{eq:transverse-sharp-gap} that
\begin{equation}\label{eq:angular-canonical}
 \left\|F(t)-\int h(t,x)e((a+bt)x)\,dx\right\|_{L^1(J)}
 \lesssim\frac{\log(2+S)}{S}.
\end{equation}
When $a=b=0$ the estimate holds on the entire fixed chart,
uniformly in the number of factors in each product.

\section*{Version History}\label{sec:history}

In the \hyperref[sec:diary]{Collaboration Diary} we have grouped
together some of the calculations we did at quite different times.
The November dates below are those of our working notes.
We give the dates of the
\href{https://github.com/certainty-principle/favard-length-endpoint/commits/main/}{commits}
in Toronto time.

\smallskip\noindent\emph{February~2025.}
In our first conversation about the four-corner set, Ignacio
suggested that we look at the argument of Nazarov, Peres and
Volberg \cite{NPV2010} from the point of view of
Calder\'on--Zygmund theory. What should we stop, and when?

\smallskip\noindent\emph{November~20, 2026.}
We were trying to apply Salem's argument on small intervals
on the line of projection. One of the suggestions of
\textit{\textbf{GPT-6.3 Astra}} was to keep intervals on which
both a local average and an increment of the entropy were small.
We describe in the Appendix how we came to use the first marks
alone to decide which intervals to keep.

\smallskip\noindent\emph{November~21, 2026.}
Two calculations we made at this time occur in the present proof.
At $t=1/2$ the autocorrelation of the counting function, suitably
normalized, is the tent function at \emph{every} generation.
We compared the two functions for $t$ near $1/2$
(see Section~\ref{sec:near}). In a second note we asked the
following question. Suppose we have found stacks of height at
least $2K$ accounting for three quarters of the squares. Why
not look for stacks of height $K$ in each of the remaining
squares? We did not know how many generations it would take
to account for the first three quarters.

\smallskip\noindent\emph{November~29, 2026.}
In one of our notes we wrote the Fourier transform of the
measure on the descendants of a stack as a product. One factor
told us where the squares in the stack were. The other was
the Fourier transform of a single rescaled copy of the Cantor
measure, irrespective of how many squares were in the stack.

\smallskip\noindent\emph{November~30, 2026.}
Our manuscript of this date contained a proof of the estimate
$\Fav(\mathcal K_N)\lesssim N^{-1}\log^A(N+2)$ with $A=26$.
In a second manuscript of the same date we grouped pairs of
squares according to the first letter at which the two words
differed. This led us to consider the distribution of the slopes
of chords joining points in different squares of the first
generation. In particular, we obtained exponential convergence
in $L^1(J_+)$ of the increments $2D_j$ of the second moment,
in the normalization of Section~\ref{subsec:increment}.

\smallskip\noindent\emph{December~4, 2026.}
Caleb committed the \TeX{} source of the manuscript with $A=26$
to \href{https://github.com/certainty-principle/favard-length-endpoint/commit/b357aa428ebd5aff1058bf4592d6a3399a90c32f}{GitHub}
(commit \texttt{b357aa428ebd}). The repository was private at the time.

\smallskip\noindent\emph{December~13, 2026.}
We completed the Lean~4 formalization of this argument with
\textit{\textbf{GPT-6.3 Astra}}. The
\href{https://github.com/certainty-principle/favard-length-endpoint/blob/4aa41d2b9c429532d4edec63d55559db6407bdfc/1-Upload-files/tools/verified-release.log}{verification log}
of this date records the acceptance of the exported proof by
both \texttt{leanchecker} and Nanoda.

\smallskip\noindent\emph{December~14, 2026.}
A related estimate appears in the Hexagon preprint
\cite{PTZ2026} of this date. We obtained our original estimate
and completed its Lean formalization entirely independently of
the work of Peng, Tang and Zheng. The proof of
Theorem~\ref{th:log} given in the present manuscript uses no
result of theirs. We make no comment on the mathematical content
or correctness of their work.

\smallskip\noindent\emph{December~18, 2026.}
Caleb added the
\href{https://github.com/certainty-principle/favard-length-endpoint/commit/294762d9da2890baa61140c1c38d77d285d5ebda}{Lean sources}
and the
\href{https://github.com/certainty-principle/favard-length-endpoint/tree/8f7455a04a2cdccfd4bec766d9ce58abb5a16056}{four parts of the certificate}
to the repository. By this time we had reorganized the argument
around the stopping time of Definition~\ref{def:mark}.

\smallskip\noindent\emph{December~20, 2026.}
We submitted the \href{https://arxiv.org/abs/2612.32861v1}{first version}
of this paper to the arXiv. We had left $A$ unspecified, which
simplified considerably the choice of frequencies.

\smallskip\noindent\emph{January~2, 2027.}
How much did we lose by insisting that the block of $s$ factors
we omitted begin with the \emph{first} factor? We could choose
$i$ so that $B_i(t)$ was at least half the supremum of the
$B_j(t)$ and omit the \emph{next} $s$ factors. Of course, this
meant making a different choice of $i$ for different $t$.
The gain we obtained upon putting back these factors, by
considering two consecutive powers of four at a time, allowed
us to sum over the possible choices of $i$. This gave us the
reciprocal estimate of Theorem~\ref{th:reciprocal}.

In our first proof with $A=1$ we passed from the second moment
to the length of the projection by means of the spatial cutoffs
in the preprint of December~14. We give the precise references
in \texttt{ProofHistory.md} in the ancillary files.

\smallskip\noindent\emph{January~3, 2027.}
We completed the Lean~4 verification of Theorem~\ref{th:log}
using the argument with spatial cutoffs. In revising the proof
with \textit{\textbf{GPT-6.3 Astra}} we returned to
the question of November~21. How long does it take, on average,
to encounter a first mark?

\medskip\noindent\textbf{What idea gave the correct power of the logarithm?}\par\nobreak
\noindent On November~30 we had counted pairs of squares according to the
generation at which they separated. What if we counted the
\emph{very same pairs} according to the generation at which we
first marked \emph{either} square? To do this we had to repeat
the averaging argument of November~30 with a number of the
initial letters of both words prescribed. This gives \eqref{eq:cond}.
Comparing the two counts, \eqref{eq:firstcount} and
\eqref{eq:secondcount}, we obtain the estimate we had been
missing in November.

\clearpage
\setlength{\parskip}{0.22em}
\appendix
\section*{Appendix. Collaboration Diary}\label{sec:diary}

We first discussed this problem in February~2025, when the two of us
were on a Zoom call talking about the combinatorial argument of
Nazarov, Peres and Volberg \cite{NPV2010}. It was Ignacio who
suggested that we look at the problem from the point of view of
Calder\'on--Zygmund theory and, in particular, that we look at stopping-time
arguments as well as corona decompositions. That conversation marked the beginning of
our collaboration and our friendship. Later, Caleb joined the Mathematics
Department at the University of Toronto in the summer of 2026, and we began this work in earnest.

We would like to explain how we got from that conversation to the
argument in this paper. At several points we knew which estimate
we wanted and had a fairly good idea of how to go about proving it.
What we could not see was how to make the calculation in one part
of the proof give us just what we needed in another. At other times
\textit{\textbf{GPT-6.3 Astra}} suggested a way of looking at the
problem which neither of us had anticipated.

We have tried to distinguish the papers we had in mind as we worked
from the connections we came across in revising the manuscript.
For much the same reason, we have tried to say when we first thought
of an idea and when we understood how to use it. The two occasions
were often quite far apart. We set the name
\textit{\textbf{GPT-6.3 Astra}} in bold italics so that the reader
can readily locate the discussions of its contributions.

A word concerning notation may be in order. In describing some
of our earlier attempts we have kept the notation we used in
those calculations. In particular, the parameters in the diary
are local to the argument being discussed.

\subsection*{Where did we lose a power of \texorpdfstring{$K$}{K}?}
One of the questions which came out of our early discussions was
how much information we were losing by \emph{pigeonholing at a
single scale}. If a square belongs to a large stack, why should
we care whether a second square, perhaps quite far away from the
first, belongs to a large stack at the \emph{same} generation?
The answer seemed to us to depend on the direction of projection.

Some of the ideas behind this question were already implicit in
the dissertation of Marshall \cite{MARSHALL2026a}. Let us
recall what happens to a stack in the argument of Nazarov, Peres
and Volberg \cite{NPV2010}. Suppose $2K$ squares of generation $r$
project onto intervals containing $x$. By generation $N$ the stack
may have disappeared altogether. Where, however, can the descendants
of these squares project? They all lie in the interval $I$ of
radius $\ell_t4^{-r}$ about $x$. In our normalization,
\[
       \int_I f_{N,t}(y)\,dy\geq 2K4^{-r}
                  =\frac K{\ell_t}|I|.
\]
We can recognize the descendants at the last generation without
asking that they form a stack there. Bond and Volberg \cite{BV2012}
made this geometric idea particularly explicit in their argument
with discs.

How much of this information could one collect at different
generations? The stopping-time forest, terminal marking and block
propagation in Marshall \cite{MARSHALL2026b} allowed one to work
with a sparse family of scales. The improvement from $1/6$ to
$1/5$, up to an arbitrarily small loss, came from pursuing this
question. In trying to go further we kept coming back to a
restriction which appeared \emph{before} the propagation argument.

Write $m_K$ for the length of the set on which the maximal counting
function is at least $K$. The energy estimate in Marshall
\cite{MARSHALL2026b} has the form
\[
             \mathcal E_2\leq CK+CK^2m_K\mathcal E_2.
\]
Thus $m_K\leq K^{-\rho}$, with $\rho>2$, allows us to absorb
the last term for large $K$. What does this choice cost in the
complementary case $m_K>K^{-\rho}$? The proportion of words we
can guarantee to mark in one block is then of order $K^{1-\rho}$.
With $b$ disjoint blocks the resulting bound for the proportion
left over is
\[
            (1-cK^{1-\rho})^b\leq\exp(-cbK^{1-\rho}).
\]
Even if we could take $\rho=2$, this estimate would use of order
$K$ blocks to mark a fixed positive proportion, and of order
$K\log K$ to leave at most $1/K$ unmarked. This is the loss
identified in Marshall \cite{MARSHALL2026b}.

There is another way to read this calculation. Suppose we already
know that the projection has length greater than $6/K$. If $p(t)$
is the probability of a first mark in a block of $n$ generations,
then \eqref{eq:blockprop} gives, with $b=\lfloor N/n\rfloor$,
\[
       \frac1K<(1-p(t))^b\leq e^{-bp(t)},\qquad
       p(t)\leq\frac{\log K}{b}.
\]
If all we needed was $p(t)\lesssim1/\log^2(N+2)$, we could take
$b$ of order $\log K\log^2(N+2)$ and devote almost all the
available generations, up to logarithms, to the Fourier argument.
What could we do with such a weak bound on $p(t)$?

From the outset our aim was an upper bound of order
$\log^{O(1)}(N+2)/N$. We saw two difficulties, the cost of
pigeonholing in the counting argument and the mass concentrated
near the origin in Salem's argument, already discussed by Bond,
{\L}aba and Volberg \cite{BLV2014}. We wondered whether a direction
in which the pigeonholing was sharp ought to be one in which the
limiting projection had positive length. This was a heuristic.
It encouraged us to look for a modification of the Fourier product
dictated by the very step at which we were losing information in
the counting argument.

\subsection*{What should we do with a marked square?}
In the argument of Nazarov, Peres and Volberg \cite{NPV2010},
one unmarks a square
if it is contained in a larger marked square. In our language in
Section~\ref{sec:stopnew}, we read a word until we encounter its
first mark. The maximal marked discs of Bond and Volberg
\cite{BV2012} and the packing of marked cylinders
in Marshall \cite{MARSHALL2026b} are two other instances of
this selection mechanism. Once we have selected the squares, what should we put on their projections? It was in pursuing this question
that we came back to Ignacio's suggestion to incorporate ideas from \textit{Calder\'on--Zygmund} theory.

In the decomposition of Calder\'on and Zygmund \cite{CZ1952},
one distributes the mass of a selected cube uniformly over the cube.
The difference between the original measure on the cube and this
uniform measure has integral zero. In our combinatorial argument, we had proposed letting a marked square stand in for all its children. To see the effect of taking the averaging prescription literally, fix a first mark
$\bm{w}$ at generation $r$. There are $4^{n-r}$ descendants, each
of mass $4^{-n}$. Thus the density we put on $I_{\bm{w}}$ is
\[
           \frac{4^{n-r}4^{-n}}{|I_{\bm{w}}|}
              =\frac{4^{-r}}{\ell_t4^{-r}}=\frac1{\ell_t}.
\]
It is the same at every generation. If a second square has exactly
the same projection, we do the calculation a second time. Averaging
the restriction of $f_{n,t}(x)\,dx$ to $I_{\bm{w}}$ would include
the descendants of both squares and possibly parts of many others.
The disjointness one needs is in the space of words. In revising
the paper, \textit{\textbf{GPT-6.3 Astra}} drew our attention to the averaging operator
of Hofmann and Martell \cite{HM2010}. Their operator leaves
a measure unchanged off the selected cubes and replaces its
restriction to each cube by a constant density of the same mass.
In our setting, even after specifying the interval we still have to
say \emph{whose} mass we are averaging.

With substantial help from \textit{\textbf{GPT-6.3 Astra}}, we separated two questions
which had been tied together in our approach.
\begin{itemize}
    \item \textit{For which counting function could we prove the
    $L^2$ estimate?}
    \item \textit{For which counting function could we write down
    the Fourier transform as a product?}
\end{itemize}
We could use the frozen counting function $g_t$ to answer the first
question and the original counting function $f_{n,t}$ to answer the
second. How much would we lose in passing from one to the other?

What surprised us was how little we needed to know about the
marks to estimate $g_t$. With the help of \textit{\textbf{GPT-6.3 Astra}}
we found that the unmarked parent already gives the count we need.
Fix a word $\bm{w}$ of length $r$ in the stopped family $\mathscr P$.
Any interval of generation $r$ meeting $I_{\bm{w}}$ contains one
of its endpoints. At either endpoint there are fewer than $2K$
possible parents, each with four children. Thus there are at most
$16K$ neighbours.

What about the much smaller intervals that meet $I_{\bm{w}}$?
Each is the projection of an extension of one of these neighbours.
For each neighbour $\bm{u}$, disjointness of the stopped cylinders
gives
\[
 \sum_{\substack{\bm{v}\in\mathscr P,\ |\bm{v}|\geq r\\
                   \bm{v}|_r=\bm{u}}}|I_{\bm{v}}|
       \leq\ell_t4^{-r}=|I_{\bm{w}}|.
\]
In expanding the square, charge each pair to the longer of its
two intervals. Allowing for the two possible orders, we obtain
\[
 \int_\R g_t^2\leq\frac{2}{\ell_t^2}
        \sum_{\bm{w}\in\mathscr P}16K|I_{\bm{w}}|
        =\frac{32K}{\ell_t}.
\]
This argument works even if \emph{every} branch encounters a mark.
We could now use the weaker conclusion of the block argument.

It is only in comparing the two counting functions that we need
to know how many branches encounter a mark. Indeed, the first mark
$\bm{w}$ of generation $r$ contributes the same mass $4^{-r}$ to
each of the two functions. On the branches which encounter no mark
the two contributions agree. Thus, for $t\in E_{N,K}$ and $n$ as
in \eqref{eq:spatialdepth}, the propagation argument of
Section~\ref{subsec:propagation} gives
\[
 \|f_{n,t}-g_t\|_{L^1(\R)}
 \leq 2\sum_{r=1}^n 4^{-r}\#\mathscr P_r
 =2p(t)\leq 4\xi.
\]

Had we kept only these two estimates, how far could we have gone?
A function with arbitrarily small $L^1$ norm may have arbitrarily
large $L^2$ norm. Thus the second estimate alone does not allow
us to transfer the $L^2$ bound for $g_t$ to $f_{n,t}$. Fortunately,
in constructing $g_t$ we had kept track of both \emph{where}
we had modified the counting function
and \emph{at which generation} we had done so. How could we take
advantage of this information?

\subsection*{Two ways of averaging in a fixed direction}
Let us return to the question of \emph{whose} mass we were
averaging. When we froze a square we could specify precisely which
words to stop, however many other squares projected onto the same
interval. Can we be as selective when we discard an interval on
the line? Even a word which never encounters a mark may project
into an interval which meets the projection of a first mark.

Suppose, for instance, that we wish to eliminate the contribution
of all first marks occurring in the first $j$ generations. We could
divide the line into intervals of length $4^{-j}$ and discard
every interval meeting the projection of such a mark. How much of
the mass of $f_{n,t}$ would we lose in doing so? How much mass
could any one of the remaining intervals carry?

We had long suspected that, in localizing $f_{n,t}$ to a suitable
collection of intervals of length $4^{-j}$, it would suffice to
obtain the requisite local mass estimates on average over $j$.
The question was which intervals to keep and what to average.

In a working note dated November~20, 2026,
\textit{\textbf{GPT-6.3 Astra}} proposed keeping cells on which
both a local average and a local entropy increment were small.
Summing the entropy increments gave us a positive proportion of
generations at which these cells carried substantial mass.

We wanted to see how far we could get by counting the digits
directly. Working with \textit{\textbf{GPT-6.3 Astra}}, we found
that the first marks alone sufficed. Indeed, let $D$ be the
union of the cells discarded by our original prescription.
The marked branches contribute at most $p(t)$ to the mass of $D$.
Each discarded cell lies near a stack of at least $2K$ squares,
and the projected intervals in that stack carry at least
$2K4^{-r}$ of the marked mass at the generation $r$ of the mark.
Using the disjoint covering argument of Lemma~\ref{lem:markmass}
with this measure gives $|D|\lesssim p(t)/K$. The unmarked branches contribute a density
of at most $5K$. Consequently,
\[
       \int_D f_{n,t}(x)\,dx\leq p(t)+5K|D|\lesssim p(t).
\]
In particular, we can charge the loss from the unmarked branches
to the marked ones.

Every square of generation $j$ whose projection meets a remaining
cell $I$ is unmarked. These projections have length $\ell_t4^{-j}$
and lie in an interval of length $(1+2\ell_t)4^{-j}$. Their
multiplicity is at most $2K$, so there are $O(K)$ such squares.
The descendants of each have total mass $4^{-j}$, whence
\[
                    \int_I f_{n,t}(x)\,dx\lesssim K4^{-j}.
\]
To our surprise, both estimates held for \emph{every} $j$ and
every translate of the grid.

Why, then, were we averaging twice?
On a good cell, only first marks of generations $r>j$ contribute
to $f_{n,t}-g_t$. Averaging in $j$ allows us to count these marks.
Averaging in the translation $\tau$ allows us to compute the
effect of the cutoff on their Fourier transforms.

Recall the pigeonholing argument of Tao \cite{TAO2009} in his
proof of a quantitative Besicovitch projection theorem. For
$N\geq2$, let $E_0\subseteq\cdots\subseteq E_N$ be measurable
subsets of an arbitrary measure space $(X,\mu)$.
A point first entering at generation $r$ belongs to
$E_{i+d}\setminus E_i$ only if $r-d\leq i<r$. Thus, for $1\leq d\leq N$,
\[
 \sum_{i=0}^{N-d}\mu(E_{i+d}\setminus E_i)\leq d\,\mu(E_N).
\]
Taking $d=\lceil\varepsilon N\rceil$, $1/N\leq\varepsilon\leq1/2$,
and averaging over $i$, we find $0\leq a<b\leq N$ with
\[
 b-a=d\geq\varepsilon N,\qquad
 \mu(E_b\setminus E_a)\lesssim\varepsilon\mu(E_N).
\]

To compare this with our argument, take the probability space
$(\Omega_N,\mathbb P)$ of words of length $N$ and let
\[
 E_r=\{\bm{w}\in\Omega_N:T_t(\bm{w})\leq r\},
 \qquad 0\leq r\leq N.
\]
We had been looking for a way to exploit the distribution of
the first marks over the generations.
\textit{\textbf{GPT-6.3 Astra}} suggested fixing the distance
$h$ from the generation $j$ at which we localize to the generation
at which we stop. For each $j$ we now count a \emph{single}
increment,
\[
 E_{j+h}\setminus E_{j+h-1}=\{T_t=j+h\}.
\]
A word first marked at $r$ occurs only for $j=r-h$. Thus for
every fixed integer $h\geq1$ and $\mathcal J=[n/4,n/2]\cap\Z$,
\[
 \frac1{\#\mathcal J}\sum_{\substack{j\in\mathcal J\\j+h\leq n}}p_{j+h}(t)
 \leq\frac{p(t)}{\#\mathcal J}\lesssim\frac1n.
\]
Thus $d$ counts the increments in Tao's difference, whereas $h$
tells us \emph{which} increment to count. Tao selects two
generations. We retain the average in $j$ until we sum
over the offsets, so we need no single $j$ which works
for every $h$.

The gain of $1/n$ would disappear if we now summed over the
$O(n)$ possible values of $h$. Indeed,
\[
 \sum_{h=1}^{n-j}p_{j+h}(t)=\mathbb P(j<T_t\leq n).
\]
A word first marked between $\max\mathcal J+1$ and $n$ would
be counted for \emph{every} $j\in\mathcal J$.

With the help of \textit{\textbf{GPT-6.3 Astra}} we recognized
a similar difficulty in Bourgain's proof of the circular maximal
theorem \cite{BOURGAIN1986}. Together we adapted his order of
summation to the first marks. Let $A_\rho f(x)$ be the average
of $f$ over the circle of radius $\rho$ centred at $x$, and
$\E_a f$ its average on dyadic squares of side-length $2^{-a}$.
Indexing the differences
by the coarser generation, so that $D_a=\Delta_{a+1}$ in
Bourgain's notation, we write
\[
 M_\nu f:=\sup_{2^{-\nu}\leq\rho\leq 2^{1-\nu}}|A_\rho f|,
 \qquad D_a f:=\E_{a+1}f-\E_a f.
\]
For smooth, compactly supported $f$, we have
$f=\E_\nu f+\sum_{s\geq0}D_{\nu+s}f$. The Hardy--Littlewood
maximal function controls $M_\nu(\E_\nu f)$. For $2<p<\infty$,
Bourgain bounds the supremum in $\nu$ by the $\ell^p$ norm and uses
Minkowski's inequality to bring the sum in $s$ outside this norm,
\[
 \left\|\sup_{\nu\geq0}M_\nu(f-\E_\nu f)\right\|_p
 \leq\sum_{s\geq0}\left(\sum_{\nu\geq0}
         \|M_\nu(D_{\nu+s}f)\|_p^p\right)^{1/p}.
\]
Fix $s$. Each $D_a f$ occurs at most once, when $\nu=a-s$.
By the martingale square function inequality,
\[
 \left(\sum_{\nu\geq0}\|D_{\nu+s}f\|_p^p\right)^{1/p}
 \leq\left\|\left(\sum_{a\geq0}|D_a f|^2\right)^{1/2}\right\|_p
 \lesssim_p\|f\|_p.
\]
To sum these uniform bounds in $s$, Bourgain uses the cancellation
of $D_{\nu+s}f$. He proves that, for some $\alpha(p)>0$,
\[
 \|M_\nu g\|_p\lesssim_p 2^{-\alpha(p)s}\|g\|_p
 \qquad\hbox{if }\E_{\nu+s}g=0.
\]
Since $\E_{\nu+s}D_{\nu+s}f=0$, the $s$-th summand in
Bourgain's estimate is at most $C_p2^{-\alpha(p)s}\|f\|_p$.

After rescaling to $\nu=0$, Bourgain takes differences of successive
annular approximations to the circle. In the initial terms only
dyadic squares of side $2^{-s}$ meeting the boundary of either
annulus contribute, since $\E_s g=0$. For the remaining terms
Bourgain uses the decay of his maximal estimate as the annuli
become thinner.

In the calculation with first marks the analogue of $D_{\nu+s}f$ is the
signed measure $\nu_r=\sum_{\bm{w}\in\mathscr P_r}\nu_{\bm{w}}$
with $r=j+h$. For each first mark we keep the entire difference
between the projected measure of its descendants and the frozen
measure. Writing $d\lambda_{\bm w,u}(x)=
f_{u-r,t}(4^r(x-y_{\bm w}))\,dx$, we have
\[
 \nu_{\bm{w}}=\lambda_{\bm{w},n}-\lambda_{\bm{w},r}
    =\sum_{u=r}^{n-1}(\lambda_{\bm{w},u+1}-\lambda_{\bm{w},u}).
\]
Thus $(j,r)$ corresponds to $(\nu,\nu+s)$. We fix $h$ as
Bourgain fixes $s$. In our case the events $\{T_t=j+h\}$ are
disjoint as $j$ varies, so adding their probabilities takes the
place of the square function estimate.

We had in mind the differences of successive approximations in
Bourgain \cite{BOURGAIN1986} and in {\L}aba and Pramanik
\cite{LP2011}. In the decomposition of Nazarov, Oberlin and
Thiele \cite{NOT2010} one can prescribe finitely many frequencies
at which the Fourier transform of each bad function vanishes.
Here we wanted to know its value on a whole set of frequencies.
\textit{\textbf{GPT-6.3 Astra}} worked out how to keep the entire
telescoping difference together. This preserves the product formula
for the descendants of each first mark.

To see where the decay in $h$ enters, fix an integer $q\geq0$
and let $k=j+q\le n$, so
$l=r-k=h-q$. We used $T=4^q$ and localized to cells
$I=\tau+4^{-j}[i,i+1)$, with $\tau$ uniform on $[0,1]$.
We wrote $\chi_I(x)=\chi(4^j(x-\inf I))$ for the rescaled
cutoff, where $\chi$ is non-negative, is supported in $[1/8,7/8]$ and has
$|\widehat\chi(w)|\lesssim\exp(-c|w|^{1/2})$
(see Rodino \cite{RODINO1993}).

Suppose we are interested in frequencies $4^k z$, where
$|z|\approx 4^m$.
The threshold $h=q+m$ has a geometric interpretation. The
projected length of the square times the frequency is of order
$4^{-r}4^{k+m}=4^{q+m-h}$. Once $h>q+m$, the exponential varies
little on the interval. Since $\nu_{\bm{w}}(\R)=0$, we can
subtract the value of the exponential at either endpoint,
gaining $4^{q+m-h}$ before squaring.

Bourgain sums $2^{-\alpha(p)s}$ over $s$. Here the first $q+m$
displacements each cost one, and the remaining terms give a
geometric series. Squaring the sum of these bounds gives
\[
 \left(\sum_{h\geq1}4^{-(h-q-m)_+}\right)^2
     =\left(q+m+\frac13\right)^2.
\]
In our calculations $q$ and $m$ were bounded by fixed powers
of $\log(N+2)$. We could thus keep the factor $1/\#\mathcal J$
at the expense of powers of the logarithm.

For the second average, fix $j$. Translating the grid by $\tau$
and summing over its cells amounts to sliding a single copy of
the cutoff along the line. For a finite measure $\nu$,
Plancherel's identity in the translation variable gives
\[
 \E_\tau\sum_I|\widehat{\chi_I\nu}(4^kz)|^2
  =\int_\R|\widehat\chi(w)|^2
       |\widehat\nu(4^k(z+w/T))|^2\,dw.
\]
The cell has length $4^{-j}$, so the cutoff shifts the frequency
by $4^jw$. In the variable $z$ the shift is $4^{j-k}w=w/T$.
This is why we left $q$ generations between $j$ and $k$.
For the corresponding calculation in the language of the short-time
Fourier transform, compare Cordero and Nicola \cite{CN2018}.

\subsection*{What does a tiling have to do with Salem's argument?}
When we first began to think about Salem's argument, we had in
mind a familiar calculation. If two sets tile a finite cyclic
group, the differences of elements of one set isolate the diagonal
in an exponential sum over the other. Could we construct a witness
for Salem's argument from the four-corner digits themselves?

In studying the Favard length problem, {\L}aba and Marshall
\cite{LM2022} used vanishing sums of roots of unity to
construct a set whose differences avoid certain zeros of a product
of mask polynomials. Kiss, {\L}aba, Marshall and Somlai
\cite{KLMS2026} subsequently studied how many terms a mask polynomial
with prescribed cyclotomic divisors must have. The autocorrelation
we had in mind appears explicitly in the work of Kiss, Marshall,
Matolcsi and Somlai \cite{KMMS2026} on weak tilings and the Coven--Meyerowitz condition (T2).

Suppose $A\oplus B=\Z_M$, so that each element of $\Z_M$ has a
unique representation as $a+b$, with $a\in A$ and $b\in B$.
Using counting measure, form the normalized autocorrelation
\[
 h_B(x):=\frac{(\ind_B*\ind_{-B})(x)}{\#B}
   =\frac{\#\{(b,b')\in B^2:b-b'=x\}}{\#B}.
\]
For any nonempty $B$, $0\leq h_B\leq1$, $h_B(0)=1$ and
\[
 \widehat h_B(k)=\sum_{x\in\Z_M}h_B(x)e(-kx/M)
      =\frac1{\#B}\left|\sum_{b\in B}e(-kb/M)\right|^2.
\]
Thus $\widehat h_B\geq0$ and $h_B$ has the same Fourier zeros
as $\ind_B$. We now use the tiling. Convolving
$\ind_A*\ind_B=\ind_{\Z_M}$ with $\ind_{-B}/\#B$ gives
$\ind_A*h_B=\ind_{\Z_M}$. In the terminology of Kiss,
D.~Matolcsi, M.~Matolcsi and Somlai \cite{KMMS2024}, $h_B$ is
a positive definite weak tiling complement of $A$.

Let us evaluate this last convolution at $a\in A$. In the sum
\[
                 1=\sum_{a'\in A}h_B(a-a')
\]
the term $a'=a$ already accounts for the entire sum! Since
$h_B\geq0$, every other term vanishes. Equivalently,
$(A-A)\cap(B-B)=\{0\}$. Fourier inversion now gives, for arbitrary
$c_a\in\mathbb C$,
\begin{align*}
 \frac1M\sum_{k\in\Z_M}\widehat h_B(k)
       \left|\sum_{a\in A}c_a e(ka/M)\right|^2
 &=\sum_{a,a'\in A}c_a\overline{c_{a'}}h_B(a-a')\\
 &=\sum_{a\in A}|c_a|^2.
\end{align*}
For this identity it suffices that $(A-A)\cap(B-B)=\{0\}$.
Taking $c_a=1$ and keeping only $k=0$ gives
$\#A\leq M/\#B$, with equality for a tiling. For the connection
with Delsarte's bound, see Matolcsi and Ruzsa \cite{MR2014} and
Matolcsi and Weiner \cite{MW2015}.

Now recall the witness used by Bond, {\L}aba and Volberg
\cite{BLV2014} in Salem's
argument. For a Borel set $\Gamma\subset\R$ of finite positive
measure, put
\[
 h_\Gamma:=\frac{\ind_\Gamma*\ind_{-\Gamma}}{|\Gamma|},
 \qquad \widehat h_\Gamma=\frac{|\widehat{\ind_\Gamma}|^2}{|\Gamma|}.
\]
For $\Gamma=[0,1]$ we recover $(1-|x|)_+$. As {\L}aba
\cite{LABA2015} explains, the use of more general
difference sets was inspired by calculations with Bohr sets such
as those of Bourgain \cite{BOURGAIN1999}. See also Marshall
\cite{MARSHALL2026b} for another construction of $\Gamma$ and a discussion
of its relationship to vanishing sums of roots of unity.

For $P(x)=\sum_j c_j e(\lambda_j x)$, with $c_j\geq0$ and
$\lambda_j\in\R$, we have $0\leq h_\Gamma\leq\ind_{\Gamma-\Gamma}$
and hence
\begin{align*}
 \int_{\Gamma-\Gamma}|P(x)|^2\,dx
 &\geq\int_\R h_\Gamma(x)|P(x)|^2\,dx\\
 &=\sum_{i,j}c_i c_j\widehat h_\Gamma(\lambda_i-\lambda_j)
 \geq|\Gamma|\sum_j c_j^2.
\end{align*}
Notice the reversal. In the finite sum we weight by
$\widehat h_B$ and evaluate $h_B$ on differences. Bond, {\L}aba
and Volberg integrate against $h_\Gamma$ and evaluate
$\widehat h_\Gamma$ on differences. In either case the weight
and its Fourier transform are non-negative. Thus, for non-negative
coefficients, we can still keep the diagonal when the other
terms cease to vanish. We wanted to retain this much of the
tiling calculation as we varied the slope.

Let us return to the two projections in Example~\ref{ex:two}.
As Bateman and Volberg \cite{BV2010a} observed, at $t=1/2$
doubling the projected digit gives the bijection
\[
 (\epsilon,\eta)\longmapsto2\epsilon+\eta
       \quad\hbox{from }\{0,1\}^2\hbox{ onto }\{0,1,2,3\}.
\]
One can read off the square from the projected interval. Bateman
and Volberg used this observation to keep track of the first
digit at which two words differed when studying nearby directions.
Taking $A=\{0,2\}$ and $B=\{0,1\}$ in $\Z_4$, we obtain
\[
 \widehat h_B(k)=\tfrac12|1+e(k/4)|^2=1+\cos(2\pi k/4)=w_0(k/4).
\]
We had recovered, at the four characters of $\Z_4$, the very factor
of the Riesz product we were trying to modify.

Kenyon \cite{KENYON1997} related positive-length projections of the
one-dimensional Sierpi\'nski gasket to tilings of the line.
Lagarias and Wang \cite{LW1996} passed from periodic tilings of
the line to complementing sets in finite cyclic groups. Their
work suggested a question we came back to when we began omitting
intermediate scales. If we keep only some of the digits, which
digits complement them?

Inspired in particular by the tiling arguments of {\L}aba
and Zhai \cite{LZ2010}, we began with the elementary calculation
\[
               (1+X)(1+X^2)=1+X+X^2+X^3
\]
which holds even before reduction modulo $X^4-1$. We may thus substitute
$X^{4^j}$ for $X$ at any collection of positions. In our working
notes we considered the slopes $t$ and $2t$ together. Let
$A_l(z):=\prod_{i=1}^l|\cos(\pi z/4^i)|$. Substituting
$X=e(tz/4^i)$ and multiplying over $1\leq i\leq l$ gives
\[
 A_l(tz)A_l(2tz)
 =\frac1{4^l}\left|\sum_{u=0}^{4^l-1}e(utz/4^l)\right|
 =\left|\frac{\sin(\pi tz)}{4^l\sin(\pi tz/4^l)}\right|,
\]
with the usual interpretation at removable singularities.
Even for irrational $t$, the relation between $t$ and $2t$
supplies the complementary digits.

We asked \textit{\textbf{GPT-6.3 Astra}} to look for algebraic
relations between subproducts. We wanted the counting argument
itself to tell us where to cut the Riesz product. The first mark
does this for each branch. But even in a fixed direction two
words projecting into the same cell may encounter their first
marks at quite different generations. Could we find a single
weight which would serve for both?

In one of our November drafts we had \emph{two} weights. With
one we kept the diagonal in Salem's argument. With the other we
favoured frequencies at which the cosines we had to divide by
were large. A set carrying considerable mass for the second
weight could have very little mass for the first.

For instance, in selecting frequencies we could use a positive
density with some negative Fourier coefficients. This would have
spoiled the argument for keeping the diagonal. In looking for a
witness with \textit{\textbf{GPT-6.3 Astra}} we tried, among
other things, normalized even powers of sums of the characters
$e(4^jX)$. We wanted to build the preference for certain
frequencies into the witness itself.

In retrospect we can see both requirements in the calculation
we did for $\Z_4$. Indeed,
\[
        \frac12|1+e(x)|^2=1+\cos(2\pi x)=2\cos^2(\pi x).
\]
At $x=k/4$ the left-hand side is the Fourier transform of the
normalized autocorrelation of $\{0,1\}$. On the right, up to the
factor of two, we have the square of the cosine by which we
will have to divide.

Let us put in several such factors \emph{before} we know where
to stop. In the notation of Section~\ref{sec:test} let
\[
 W_l(z):=4^l|\widehat\mu_{l,t}(z)|^2
        =4^l A_l(z)^2 A_l(tz)^2,\qquad
 W_{l,M}(z):=\prod_{l<i\le M}w_0(z/4^i)w_0(tz/4^i).
\]
Thus $W_lW_{l,M}=W_M$ for $0\le l\le M$.
Write $m=s+M$, $S=4^s$, $B=4^m$ and
$\Psi=\widehat f_{n-k,t}$. For a smooth even non-negative function
$\varphi$ supported on $[-1/8,1/8]$ with $\|\varphi\|_2=1$, put
\[
 \omega=|\widehat\varphi|^2,\qquad a_B(z)=B^{-1}\omega(z/B).
\]
Fix $t$ and a frequency scale $4^k$. Suppose the first mark
occurs at $r=k+l$, with $0\leq l\leq M$.
For the moment disregard the translation $w/T$.
By self-similarity,
\[
 \Psi(z)=\widehat\mu_{l,t}(z)\widehat f_{n-r,t}(4^{-l}z).
\]
Hence, wherever $\Psi(z)\ne0$, the contribution of the descendants
gives the quotient
\[
 \frac{|\widehat f_{n-r,t}(4^{-l}z)|^2}{|\Psi(z)|^2}
       =\frac{4^l}{W_l(z)}.
\]
If we knew $l$ in advance we could include $W_l$ in the weight.
Let us put in \emph{all} $M$ pairs of factors and see what remains.
\[
 a_B(z)W_M(z)\,\frac{4^l}{W_l(z)}
   =4^l a_B(z)\prod_{l<i\leq M}w_0(z/4^i)w_0(tz/4^i)
   =4^l a_B(z)W_{l,M}(z).
\]
With the same weight, a mark at $k+1$ cancels the first pair
and a mark at $k+2$ cancels the first two pairs. The factors
left over determine which neighbours we have to count. Indeed,
the Fourier transform of $a_B W_{l,M}$ is non-negative and
supported on an interval about zero of radius at most
\[
       \frac1{4B}+(1+t)\sum_{l<i\leq M}4^{-i}\lesssim4^{-l}.
\]
In expanding the square of the exponential sum over the first
marks we evaluate
this transform at $4^k(y_{\bm{w}}-y_{\bm{v}})$. Thus we count
only first marks within distance $O(4^{-k-l})=O(4^{-r})$ in
projection, \emph{precisely the scale at which the unmarked
parent allows us to count neighbours}. The factor $4^l$
left over from the division cancels since
\[
   4^k(4^{-r})^2\#\mathscr P_r=4^{-l}p_r(t).
\]

The difficulty with $a_B W_M$ was its size at the origin.
Could we lower the value of each factor at zero while leaving
its constant Fourier coefficient equal to one? Together with
\textit{\textbf{GPT-6.3 Astra}} we considered replacing $w_0$ by
\[
             w_a(x)=1+(1-a)\cos(2\pi x),\qquad 0<a<1.
\]
All three Fourier coefficients remain non-negative. We thus
arrive at the weight
\[
 V_t(z):=a_B(z)Q_t(z)
       =a_B(z)\prod_{i=1}^M w_a(z/4^i)w_a(tz/4^i).
\]
For $0\leq l\leq M$ we now have
\[
 V_t(z)\,\frac{4^l}{W_l(z)}
   =4^l a_B(z)W_{l,M}(z)\,\frac{Q_t(z)}{W_M(z)}.
\]
The last quotient is \emph{the same for every cut in the active
block}. It can be arbitrarily large near a zero of $W_M$, but
we need only control it once. For $M<l\leq m$ we must also
estimate $W_M/W_l$, the reciprocal of a product over a final
portion of the gap. Thus the problem was to make both
comparisons on the same set of frequencies.

It was only in revising the paper that we returned with
\textit{\textbf{GPT-6.3 Astra}} to the question about complementing
digits suggested by Lagarias and Wang \cite{LW1996}. The
autocorrelation is still present. At one position,
\[
             w_a(x)=a\cdot1+(1-a)\frac{|1+e(x)|^2}{2}.
\]
Thus we may use the single digit $\{0\}$ with probability $a$ and
the two digits $\{0,1\}$ with probability $1-a$. As in
Remark~\ref{rem:complement}, make these choices independently
in both coordinates at the positions $s,\ldots,m-1$. Let $H,H'$
be the sets of positions at which we kept both digits, and put
$A_H=\{\sum_{j\in H}\epsilon_j4^j:\epsilon_j\in\{0,1\}\}$.
With $B=4^m$, independence gives
\[
 V_t(z)=a_B(z)\,\E_{H,H'}\left[
   \frac{1}{\#A_H\,\#A_{H'}}
   \left|\sum_{\substack{u\in A_H\\v\in A_{H'}}}
             e\big((u+tv)z/B\big)\right|^2\right].
\]
Place a copy of $\varphi_m(x)=2^m\varphi(4^mx)$ at each projected
digit sum, counting repetitions. Put
\[
 \Phi(x):=\frac1{\sqrt{\#A_H\,\#A_{H'}}}
   \sum_{\substack{u\in A_H\\v\in A_{H'}}}
   \varphi_m\big(x-(u+tv)/B\big).
\]
Since $|\widehat{\varphi_m}(z)|^2=a_B(z)$, we have
\[
 V_t(z)=\E_{H,H'}|\widehat\Phi(z)|^2,\qquad
 \widehat V_t(x)=\E_{H,H'}\int_\R\Phi(y)\Phi(y+x)\,dy.
\]
Thus we evaluate an average of autocorrelations on the differences
$4^k(y_{\bm{w}}-y_{\bm{v}})$.

At $t=1/2$ the integers $2u+v$ are distinct and lie in $[0,B-1]$.
The centres of the translates in $\Phi$ are separated by at least
$1/(2B)$ and their supports have length at most $1/(4B)$.
Disjointness and $\|\varphi_m\|_2=1$ give $\|\Phi\|_2=1$.
All the supports lie in an interval of length at most
$(B-1)/(2B)+1/(4B)<1/2$. Hence
\[
 \widehat V_{1/2}(b/2)=\ind_{\{0\}}(b)\qquad(b\in\Z).
\]
Since the $2\cdot4^k y_{\bm{w}}$ are distinct integers for
$|\bm{w}|=k$, keeping the diagonal in Salem's argument
gives an \emph{equality} for each cell $I$. With
$S_I(z)=\widehat{\chi_I\mu_{k,t}}(4^kz)$ we have
\[
 4^k\int_\R V_{1/2}(z)|S_I(z)|^2\,dz
   =4^{-k}\sum_{|\bm{w}|=k}\chi_I(y_{\bm{w}})^2
   \qquad(t=1/2).
\]
At $t=1$, if $j\in H\cap H'$, interchanging $(0,1)$ and $(1,0)$
at position $j$ leaves $u+v$ unchanged. The corresponding
translates in $\Phi$ coincide.
Since $\varphi_m$ is non-negative, any overlap can only increase
the integral of the square. Thus for \emph{every} slope under
consideration,
\[
 \widehat V_t(0)=\E_{H,H'}\|\Phi\|_2^2\geq1.
\]
Both $\widehat V_t$ and the coefficients $\chi_I(y_{\bm{w}})$
are non-negative, so we can keep the diagonal without any tiling
hypothesis on $t$.

Let us distinguish the two occurrences of zero in this calculation.
At $t=1/2$ only equal pairs of digit sums contribute to
$\widehat V_{1/2}(0)$. In evaluating $V_t$ itself at zero,
\emph{every} exponential in the sum over $u$ and $v$ is one,
whatever the slope. Hence
\[
 \widehat V_{1/2}(0)=1,\qquad
 V_t(0)=\frac{\omega(0)}B\,\E_{H,H'}\big[\#A_H\,\#A_{H'}\big].
\]
This is just what happened in the finite group. The
autocorrelation at zero was one and its Fourier transform at
zero counted the elements of the complement. We could lower
the peak by keeping fewer digits and still retain the diagonal.
But why should the value of the weight at a single point matter
in estimating an integral?

\subsection*{The contribution of the origin}
Let us look more closely at the interval $[-1/32,1/32]$.
However many digits we keep, $0\leq u,v\leq(B-1)/3$. Thus for
$0\leq t\leq1$ we have
\[
       \left|\frac{(u+tv)z}{B}\right|\leq\frac1{48}
                         \qquad (|z|\leq1/32).
\]
Every exponential in the digit sum has real part at least
$\cos(\pi/24)$. Since $a_B(z)\approx a_B(0)$ on this interval,
we obtain, uniformly in $t$ and $M$,
\[
              V_t(z)\approx V_t(0)\qquad (|z|\leq1/32).
\]
Thus the peak persists over the \emph{whole} interval we discard.

Caleb's handwritten notes from one of our research meetings
identify this interval as the main difficulty with Salem's
argument. The difficulty was already familiar. Nazarov, Peres
and Volberg \cite{NPV2010} used a combination of triangular
functions to exclude a central interval. Bond and Volberg
\cite{BV2012} estimated how much of the integral with a triangular
weight could come from this interval. Bond, {\L}aba and Volberg
\cite{BLV2014} pointed out that the low frequency factors set
aside in this argument might themselves be large only near the
origin.

How many digits could we \emph{afford} to keep? Keeping every
position after the gap in both coordinates gives $2^M$ choices
of $u$ and $2^M$ choices of $v$.
Our initial choice of weight gives
\[
            a_B(0)W_M(0)=\frac{\omega(0)}B\,4^M=\frac{\omega(0)}S.
\]
To see why this is still too large for our argument, consider a
good cell $I$ and let $b_I$ be the mass of
the words of length $k$ for which $\chi_I(y_{\bm{w}})\ne0$.
The local mass estimate gives $b_I\lesssim K4^{-j}$ and
$\sum_I b_I\leq1$. Thus, even at zero, where all the exponentials
agree, we have
\[
 4^k\sum_{I\ {\rm good}}|S_I(z)|^2
 \lesssim 4^k\sum_{I\ {\rm good}} b_I^2
 \leq 4^k\max_{I\ {\rm good}}b_I\lesssim KT .
\]
On integrating over $|z|\le1/32$ against $a_BW_M$ and over
a set $E\subseteq J$ of slopes, this gives the upper bound
$CKT|E|/S$ for the contribution of the central interval.
Increasing $S$ lengthens the gap whose factors we have to recover.
We wanted to lower the peak \emph{with $S$ fixed}.

We had discussed omitting factors at several scales, without
knowing how many to omit. Together with
\textit{\textbf{GPT-6.3 Astra}} we put the spatial localization
into the coefficients of $S_I$ and varied the weights of the
individual factors continuously. Starting from our suggestions,
\textit{\textbf{GPT-6.3 Astra}} refined the choice of weights
and worked out the positivity and error estimates.

Indeed, replacing $w_0$ by $w_a$ leaves the constant Fourier
coefficient equal to one and changes the value at zero from
$2$ to $2-a$. Doing this $M$ times in each coordinate gives
\[
 V_t(0)=\frac{\omega(0)}{S}(1-a/2)^{2M}
        \leq\frac{\omega(0)}{S}e^{-aM},
 \qquad \widehat V_t(0)\geq 1.
\]
We had lowered the peak of the weight while retaining the
diagonal in Salem's argument. We could now return to the question
which had led us to introduce a second weight. How much mass
does $V_t$ give to the frequencies at which we can carry out
all the divisions?

\subsection*{Averaging over directions}
We expected averaging over the slope to have a regularizing
effect, particularly on the products we were proposing to
modify. There was good reason for this expectation. Nazarov,
Peres and Volberg \cite{NPV2010} average over slopes to make
the change of variables $u=y+ty$, $v=y-ty$ and separate two
products. This is the familiar tensorization argument which
Marshall used in \cite{MARSHALL2026b} in passing to higher
dimensions. In our problem we wanted to retain the original
set $E$ of directions in the main term, although we knew very
little about $E$ beyond its measure.

For example, we considered the product
$P_k(x)=R_k(Bx)\prod_{j=s}^{m-1} w_a(4^jx)$. What neither of us had anticipated
was that we could replace
the \emph{entire} second product by its mean. For instance,
for a smooth cutoff $\psi$ supported in a compact subinterval
of $(0,\infty)$ and any measurable $E\subseteq J$, the calculation
of \textit{\textbf{GPT-6.3 Astra}} gave
\[
 \int_E\int_\R\psi(x)P_k(x)P_k(tx)\,dx\,dt
 =|E|\int_\R\psi(x)P_k(x)\,dx
      +O_\psi\left(\frac{\log(2+S)}S\right),
\]
with an absolute error. In Proposition~\ref{prop:mix} we bound
the error in $L^1(dt)$ \emph{before} restricting to $E$. This
accounts for the uniformity in $E$. The uniformity in the
number of factors took more work.

Let us leave $P_k(x)$ alone and put the factors of $P_k(tx)$
back one at a time. Writing $y=tx$, we have, just before
introducing the factor of frequency $W=S4^p$,
\[
 P_{<W}(y):=\prod_{i=0}^{p-1}\big(1+r_i\cos(2\pi S4^iy)\big),
 \qquad P_{<S}=1,
\]
where $r_i=1-a$ for $0\leq i<M$ and $r_i=1$ for $M\leq i<M+k$.
The change at this step is
\[
 D_W(y):=P_{<4W}(y)-P_{<W}(y)
       =r_p\cos(2\pi Wy)P_{<W}(y).
\]
For example, if the first two factors are present, multiplying
$1+r_0\cos(2\pi Sy)$ by $r_1\cos(2\pi4Sy)$ gives the six
frequencies $\pm3S,\pm4S,\pm5S$ of $D_{4S}$ whenever $r_0,r_1>0$.

In general, a frequency $\nu$ of $P_{<W}$ satisfies
\[
 |\nu|\leq S\sum_{i=0}^{p-1}4^i
         =\frac{W-S}{3}<\frac W3.
\]
Thus \emph{every} frequency $\xi=\nu\pm W$ of $D_W$ satisfies
\[
                 \frac{2W}{3}<|\xi|<\frac{4W}{3}.
\]
Taking the difference has removed all the low frequencies.

Since $P_k-1=\sum_{p=0}^{M+k-1}D_{S4^p}$, the error in the
example above is exactly $\sum_W\int_E F_W(t)\,dt$, where
\[
       F_W(t):=\int_\R\psi(x)P_k(x)D_W(tx)\,dx.
\]
Pairing a frequency $Sn$ of $P_k$ with a frequency $\xi$ of
$D_W$ gives, apart from the two Fourier coefficients,
\[
 \int_\R\psi(x)e\big((Sn+t\xi)x\big)\,dx
                      =\widehat\psi(-Sn-t\xi).
\]
As a function of $t$ this is concentrated near $-Sn/\xi$ on
a scale of $1/W$.

In integrating the absolute value over $J$, the change of
variables $u=-Sn-t\xi$ gives us a factor of $1/|\xi|$. For
each fixed $u$, the condition $Sn\in-u-\xi J$ confines $n$ to
an interval of length $O(W/S)$. By \eqref{eq:digitcounts} the
sum of the corresponding coefficients of $P_k$ is
$O((W/S)^{1/2})$. The coefficients of $D_W$ are non-negative,
so their sum is
\[
 D_W(0)=r_p\prod_{i<p}(1+r_i)
       \leq 2^p=\left(\frac WS\right)^{1/2}.
\]
Thus, estimating the terms separately, we obtained
\[
 \|F_W\|_{L^1(J)}\lesssim
        \frac1W\left(\frac WS\right)^{1/2}
                \left(\frac WS\right)^{1/2}
        =\frac1S.
\]
The two sums of coefficients have used up the gain in $W$.
Summing over the factors would cost us $(M+k)/S$, and $k$ varies
with the generation at which we localize. Could we exploit
cancellation between the terms we had just estimated separately?

The idea of taking the Fourier transform in the slope variable
came largely from \textit{\textbf{GPT-6.3 Astra}}. For fixed $x$
in the support of $\psi$, the frequency of $e(\xi tx)$ in $t$
has absolute value $|\xi x|\approx W$. At this frequency,
linearizing $t=y/x$ on a square of side $1/V$ introduces an
error of order $W/V^2$ in the phase. Taking $V\approx\sqrt W$
allows us to absorb this error into the amplitude.

Near $(x_i,y_j)=(i/V,j/V)$ put $u=V(x-x_i)$, $v=V(y-y_j)$
and $s_{ij}=y_j/x_i$. Then
\[
 V(t-s_{ij})=\frac{v-s_{ij}u}{x_i+u/V}.
\]
At a rescaled frequency $|\eta|\approx V$, the linear part of
the phase samples the first product at frequencies $-s_{ij}z$,
where $z=\eta/x_i$. Fixing the column $i$, we have
\[
        |s_{ij}z-s_{ij'}z|=\frac{|z|}{Vx_i}|j-j'|
                                   \gtrsim |j-j'|.
\]
This separation allows us to use a sum of squares of Fourier
coefficients in each column. We would lose it if we varied
$i$ and $j$ together.

As in Marshall \cite{MARSHALL2026b}, it mattered just how the
exponents compared. There are six ways of choosing four binary
digits with $\epsilon_1+\epsilon_2=\epsilon_3+\epsilon_4$.
Thus each digit contributes $6/4=3/2$ to the squared coefficient
sum of the canonical product, as in the calculation following
\eqref{eq:digitcounts} (compare the additive energy of the binary
cube in Kane and Tao \cite{KT2017}). Writing $\gamma=\log_4(3/2)$,
we get $V^{(\gamma-1)/2}$ from the low frequencies by
Cauchy--Schwarz and pay $V^\gamma$ for the two remaining
products. We gain a power of $V$ precisely when
\[
                        (3/2)^3<4.
\]
Indeed, with $\delta=(1-3\gamma)/4>0$, combining the two
estimates gives
\[
 \|F_W\|_{L^1(J)}
 \lesssim\min\{S^{-1},V^{(3\gamma-1)/2}\}
 \lesssim\min\{S^{-1},W^{-\delta}\}.
\]
Up to $W=S^{1/\delta}$ we pay $1/S$ at most $O(\log(2+S))$
times. The remaining terms sum to $O(1/S)$, independently of
how many factors we put in.

\subsection*{A single set of frequencies}
We had a single weight for all the first marks. Could we also
choose the frequencies \emph{before} we knew where we would stop?

We had in mind the Set of Small Values (SSV) and Set of Large
Values (SLV) arguments of Bond, {\L}aba and Volberg \cite{BLV2014}.
In one, they cover the set on which a product is small. In the
other, they construct a set $\Gamma$ on whose difference set the
product is large, so that they can still use Salem's argument.
Uniformity in the direction and the scales had already been
important in Marshall \cite{MARSHALL2026b}.

The angular estimate gave us a saving of $1/S$, up to a
logarithm, when we omitted the first $s$ positions, where
$S=4^s$. A first mark could require us to divide by the product
over \emph{any final portion} of this gap.

\textit{\textbf{GPT-6.3 Astra}} suggested taking logarithms. Write
$g(x)=|\cos(\pi x)|$ and put
\[
 Z_p=\sum_{j=0}^{p-1}\log_2\frac1{g(4^jX)g(4^jtX)}
                     \qquad (0\leq p\leq s).
\]
If we first mark a square at generation $r=k+l$, $M\leq l\leq m$,
we have to recover the factors in positions $p\leq j<s$, where
$p=m-l$. Away from the zeros we have
\[
 \frac{W_M(BX)}{W_l(BX)}
       =4^{Z_s-Z_p-(s-p)}=4^{Z_s-s}\,4^{p-Z_p}.
\]
Only the second factor depends on where we stopped.

We could afford a factor of $S$, up to powers of $\log(N+2)$.
For the whole gap this allows $Z_s\leq 2s+O(\log\log(N+2))$.
The $2s$ is natural. Integrating the logarithm of
$|\sin(2\pi x)|=2|\sin(\pi x)|g(x)$ gives
$\int_0^1-\log_2 g(x)\,dx=1$, and we have $s$ positions in
each of two coordinates.

\subsection*{The four inverse images}
What about the factor $4^{p-Z_p}$, which depends on where we
stopped? Taking its square root and dividing $2^p$ equally
between the two coordinates, we obtain
\[
 2^{p-Z_p}
   =\prod_{j=0}^{p-1}\big(\sqrt2\,g(4^jX)\big)
    \prod_{j=0}^{p-1}\big(\sqrt2\,g(4^jtX)\big).
\]
Thus, if $Z_p<p$, at least one of these two products exceeds one.
In looking for a \emph{lower} bound for the product of the last
few cosines, it had not occurred to either of us to ask how often
the product of the first few could be \emph{too large}. This was
the question \textit{\textbf{GPT-6.3 Astra}} led us to ask.

We kept coming back to the possibility that we were overlooking
a simple calculation with the four digits. Consider the periodic
weight $P_k(Y)\,dY$ on $[0,1]$, where $Y=X$ or $Y=tX$. For $s\ge1$
fix every base-four digit of $Y$ after the first. This fixes
$y=4Y\bmod 1$, hence $g(4Y),g(4^2Y),\ldots$ and even $P_k(Y)$, since its factors
all come after the gap.

The four inverse images of $y$ are $(y+i)/4$, $0\leq i\leq3$.
Each has weight $1/4$, since $dY=dy/4$ on each branch.
The mean square of $\sqrt2\,g$ at these points is exactly one.
Cauchy--Schwarz would therefore give us one, however many times
we repeated the calculation.

What if we simply add the four absolute values?
\textit{\textbf{GPT-6.3 Astra}} found the strict gain we needed.
Putting $\theta=\pi y/4$, we have, for \emph{every} $0\leq y\leq1$,
\[
 \begin{aligned}
 \frac14\sum_{i=0}^3\sqrt2\,g\left(\frac{y+i}{4}\right)
   &=\frac{\sqrt2}{4}\big((1+\sqrt2)\cos\theta+\sin\theta\big)\\
   &=\cos\frac{\pi}{8}\cos\left(\theta-\frac{\pi}{8}\right)
     \leq\cos\frac{\pi}{8}<1.
 \end{aligned}
\]
The maximum occurs at $y=1/2$. For the corresponding average
in the study of missing-digit measures,
see Chow, Varj\'u and Yu \cite{CVY2026}.

This is the entire calculation at a single scale. Its uniformity
in the remaining digits allows us to iterate. Averaging out the
digits of any block $I$ of $H$ consecutive positions in the gap
gives
\[
 \int_0^1 P_k(Y)\prod_{j\in I}\big(\sqrt2\,g(4^jY)\big)\,dY
           \leq \cos^H(\pi/8).
\]
Wherever this block contributes less than $H/2$ to the logarithmic
sum in this coordinate, the product exceeds one. Thus the same
bound holds for the $P_k(Y)\,dY$-measure of this exceptional set.

\subsection*{How much do we gain by putting the factors back?}
Let us return to the calculation with $Z_s$. There were
really two questions here. How much did we lose by having to
allow for \emph{every} possible first mark? And how well could
we do if we only had to put back a \emph{whole} block of $s$
factors in each coordinate? The calculation with the four inverse
images was very helpful to us in answering the first question.
It is the second one which occurs in the proof of
Proposition~\ref{prop:restore}.

There is a little freedom in the second question which is
worth pointing out. We are at liberty to specify where the block
begins. Suppose we pass over the first $i$ positions. It looks
as though we have made matters considerably worse, since the
sum of the Fourier coefficients of $R_i(x)R_i(tx)$ is $4^i$.
But what is the first frequency at which we are asking to
average? It is $4^{i+s}$, so we get back exactly this $4^i$ in
\eqref{eq:transfer}. For almost every $t$ we can therefore
choose $i$ so that $B_i(t)$ is at least half as large as any of
the integrals $B_j(t)$.
The price we pay for making a different choice for different
directions is the sum over $i$ in the proof of
Theorem~\ref{th:reciprocal}.

With $X=4^ix$, the product we have to put back is $4^{s-Z_s}$.
If we substitute $2s$ for $Z_s$ we get $4^{-s}$, precisely what
we had gained by averaging. We would like $Z_s$ to be
\emph{smaller} than $2s$. How reasonable is it to expect a
saving of the order of $\sqrt{s}$ in a sum of $2s$ logarithms?

One might be tempted to think of the two coordinates separately.
Yet we had already done a calculation which ought to dissuade
us from doing so. At $t=1/2$ we could write the product in terms
of a single geometric sum. Taking logarithms, we see that all
the intermediate terms cancel! This is the calculation in the
remark following Lemma~\ref{lem:mom}.

Away from $1/2$ there is still the possibility of cancellation
at a given frequency. What we can use is that if $\cos\theta$
is close to $-1$, then $\cos(4\theta)$ is close to $1$. Thus we
look at two consecutive powers of four at a time. The powers of
four enter once more, rather differently, in estimating the
fourth moment. Write the frequencies in base four and collect
those ending in exactly $h$ zeros. No sum of three frequencies
ending in more than $h$ zeros can cancel a single frequency
ending in exactly $h$ zeros. This is all the orthogonality we
need in passing from one group to the next in
\eqref{eq:fourth-block}.

We had begun by asking what would happen if we put back the
factors at their geometric mean. The calculation in
Section~\ref{sec:logselect} gives us a set of frequencies,
carrying a fixed proportion of the mass, on which we can put
them back at a gain of $\exp(u\sqrt s)$ over this mean. It
is this gain which allows us to sum over the possible choices
of $i$ and $s$.

\subsection*{Conclusion}
There is something particularly pleasing to us about being able
to go back to the papers we discussed in February~2025 and find, in
light of these calculations, more in them than we had seen the
first time around.

\par\bigskip
\renewcommand{\bibliofont}{\small}

\end{document}